%% file: main.tex
\documentclass[a4paper, notitlepage]{report}
\usepackage[utf8]{inputenc}
\usepackage{amsmath,leftindex, amsfonts, mathtools, amssymb, amsthm, mathdots}
\usepackage[left=3cm, right=3cm, top = 3.5cm, bottom = 3.5cm]{geometry}
\usepackage{tikz-cd}
\usepackage{float}
\usepackage{url}
\usepackage{import}
\usepackage[style=alphabetic, citestyle=alphabetic, maxalphanames=8, maxbibnames=8]{biblatex}
\usepackage{mathrsfs}
\usepackage{xcolor}
\usepackage{hyperref}
\usepackage{stmaryrd}
\usepackage{enumerate}
\usepackage[export]{adjustbox}
\usepackage{array}
\usepackage{diagbox}

\DeclareBibliographyCategory{needsurl}
\renewbibmacro*{url+urldate}{%
  \ifcategory{needsurl}
    {\printfield{url}%
     \iffieldundef{urlyear}
       {}
       {\setunit*{\addspace}%
        \printurldate}}
    {}}
\newcommand{\entryneedsurl}[1]{\addtocategory{needsurl}{#1}}

\AtEveryBibitem{\clearfield{urlyear}}
\DeclareFieldFormat{url}{\newline\mkbibacro{URL}\addcolon\nobreakspace\url{#1}}
\entryneedsurl{Ben}

\AtEveryBibitem{%
  \clearfield{issn}
}

\makeatletter
\renewcommand{\@chapapp}{Lecture}
\makeatother

\theoremstyle{definition}
\newtheorem{theorem}{Theorem}[section]
\newtheorem{definition}{Definition}[section]
\newtheorem{prop}{Proposition}[section]

\newtheorem{remark}{Remark}[section]
\newtheorem{lemma}{Lemma}[section]
\newtheorem{corollary}{Corollary}[section]

\newtheorem{example}{Example}[section]

\numberwithin{equation}{section}

\usepackage{euscript}

\newcommand\CN			{\EuScript{N}}

\newcommand\CP			{\EuScript{P}}

\newcommand\Cb			{\mathbb{C}}

\newcommand\Rb			{\mathbb{R}}

\newcommand\Zb			{\mathbb{Z}}
\newcommand\Kb          {\mathbb{K}}

\usepackage{todonotes}

\newcommand*{\Links}{\ensuremath{\mathsf{Links}}} 
\newcommand*{\Rmod}[1][R]{\ensuremath{#1\mathsf{-mod}}} 
\newcommand*{\SkLa}[1][Z]{\ensuremath{S_{0}^{#1}}}
\newcommand*{\Cob}{\ensuremath{\mathsf{Cob}}}
\newcommand*{\Kob}{\ensuremath{\mathsf{Kob}}}
\newcommand*{\Vect}{\ensuremath{\mathsf{Vect}}_\Kb}
\newcommand*{\Ab}{\ensuremath{\mathsf{Ab}}}
\newcommand*{\ZChain}{\Zb\ensuremath{\mathsf{Chain}}}
\newcommand*\gl		    {\mathfrak{gl}} 
\newcommand*\cp {\Cb \mathrm{P}}
\newcommand*\cpb {\overline{\Cb \mathrm{P}}}
\DeclareMathOperator{\khr}{KhR} 
\DeclareMathOperator{\foam}{\textbf{Foam}} 
\DeclareMathOperator{\ch}{Ch} 
\DeclareMathOperator{\cube}{cube}
\DeclareMathOperator{\height}{height}
\DeclareMathOperator{\res}{res}
\DeclareMathOperator{\Span}{span}
\usepackage{pgfplots}
\pgfplotsset{compat=1.18}
\usepackage{tikz}
\usetikzlibrary{
  arrows,
  arrows.meta,
  backgrounds,
  calc,
  cd,
  decorations.text,
  decorations.markings,
  external,
  fit,
  intersections,
  pgfplots.fillbetween,
  scopes,
  shapes,
  shapes.geometric,
  shapes.misc
}
\pgfdeclarelayer{edgelayer}
\pgfdeclarelayer{nodelayer}
\pgfsetlayers{background,edgelayer,nodelayer,main}
\tikzstyle{none} = [inner sep=3pt,outer sep=0pt]
\tikzstyle{fullblackdot}=[fill=black, draw, shape=circle, scale=0.7]
\tikzstyle{object}=[-, very thick, black]
\tikzstyle{oriented}
=[postaction={decorate},
                   decoration={markings, mark=at position 0.85 with {\arrow{>}}}]

\title{Skein lasagna modules}
\author{STOAT participants}
\date{January 2026 \vskip40pt }

\begin{document}

\begin{titlepage}

\vspace*{0.5cm}

\large

\begin{center}
{\bf\Large 
Skein lasagna modules}

\bigskip

{\Large 
Notes from the second Scottish Talbot On Algebra and Topology\\
\medskip
January 2026}

\vspace{2cm}

\begin{tabular}{cc}
    {\bf Talks by:} & {\bf Notes by:} \\
    Luuk Stehouwer & Julia Bierent\\
    Tomas Mejia Gomez & Matthias Vancraeynest\\
    Ali Ramsey & Juan Ramón Gómez García\\
    Alexis Guérin& Tyler Franke\\ 
    Karim Ritter von Merkl& Maartje Wisse\\ 
    Alex Epelde& Sebastian Halbig \\
    Ayodeji Lindblad& Luuk Stehouwer\\ 
    Livio Ferretti& Max Demirdilek\\
    Soheil Azarpendar& Max-Niklas Steffen\\
    Mira Wattal& Benjamin Morris\\
    Tudor-Ioan Caba& Yicheng Yang\\
    Mateusz Kujawski& Maartje Wisse\\
    Amey Joshi& Dominik Gdesz\\
    Filippos Ilarion Sytilidis& John Huerta\\
    Hanming Liu& Mateusz Kujawski\\
\end{tabular}

\vspace{2cm}

{\bf Introduction by}

Qiuyu Ren and Mike Willis

\vspace{2cm}

{\bf Edited by}

Jennifer Brown, Benjamin Ha\"{i}oun, David Jordan, Patrick Kinnear and Iordanis Romaidis

\end{center}

\end{titlepage}

\pagenumbering{roman}

\tableofcontents

\chapter*{Preface}
\addcontentsline{toc}{chapter}{Preface}
\import{}{Preface.tex}

\chapter*{Introduction}
\addcontentsline{toc}{chapter}{Introduction}
\pagenumbering{arabic}
\import{}{Intro.tex}

\chapter{Khovanov homology review}\label{lec1}
\import{talks/1-1}{1-1.tex}  

\chapter{$\mathfrak{gl}_2$ homology review}\label{lec2}
\import{talks/1-2}{1-2.tex} 

\chapter{Lee homology}\label{lec3}
\import{talks/1-3}{1-3.tex}  

\chapter{The sweeparound move}\label{lec4}
\import{talks/2-1}{2-1.tex} 

\chapter{Skein Lasagna Invariants}\label{lec5}
\import{talks/2-2}{2-2.tex} 

\chapter{Formal properties}\label{lec6}
\import{talks//2-3}{2-3.tex} 

\chapter{Handle attachments}\label{lec7}
\import{talks/3-1}{3-1.tex} 

\chapter{Vanishing Result}\label{lec8}
\import{talks/3-2}{3-2.tex} 

\chapter{Corollaries of the Vanishing Result}\label{lec9}
\import{talks/3-3}{3-3.tex} 

\chapter{The Lee Structure Theorem} \label{lec10}
\import{talks/4-1}{4-1.tex} 

\chapter{The Rasmussen Invariant} \label{lec11}
\import{talks/4-2}{4-2.tex} 

\chapter{The Rasmussen Invariant for 2-handles} \label{lec12}
\import{talks/4-3}{4-3.tex} 

\chapter{Diagrammatic Non-Vanishing} \label{lec13}
\import{talks/5-1}{5-1.tex} 

\chapter{Exotica and $\overline{\mathbb{CP}^2}$} \label{lec14}
\import{talks/5-2}{5-2.tex} 

\chapter{Further Examples} \label{lec15}
\import{talks/5-3}{5-3.tex} 

\printbibliography[heading=bibintoc]

\end{document}

%% file: Preface.tex
These notes are the result of a week-long workshop held in January 2026 on skein lasagna theory, organised around the paper \cite{RW25KhovanovHomologyExotic}.
This 
was
the second edition of the Scottish Talbot On Algebra and Topology (STOAT), following the inaugural workshop in September 2024 on extensions of braided fusion categories \cite{STOAT}.

The aim of STOAT is to provide an intensive, topic-focused setting in which early-career researchers can engage with a contemporary area of mathematics. Workshops of this kind offer an opportunity to study recent developments in some depth, and to bring together participants working in related areas. The experience of the first meeting encouraged us to continue in a similar 
format
for this second edition.

The choice of topic for this workshop was guided by similar considerations
to the first edition of STOAT. 
We sought a subject that could support a week of detailed study, while also connecting to a range of broader themes. We were fortunate that
\cite{RW25KhovanovHomologyExotic} provided an ideal focal point, and we are especially grateful to Qiuyu Ren and Mike Willis for agreeing to serve as mentors and for their guidance in shaping the programme. 
We are also thankful to Melissa Zhang who, while unable to join as an in-person mentor, made important contributions to the syllabus for the week.

The workshop was held at the Crianlarich Youth Hostel, in rural Scotland, where 31 participants from all around the world gathered for the week of 5th to 9th of January. The  beginning of the year saw Europe plunged into a wave of cold weather, and Scotland was no  exception, with temperatures far below and snowfall far higher than seasonal  averages. This caused some travel disruption for participants, although in the end almost all of the participants made it to Crianlarich. An unexpected addition to our mathematical programme was the organisation of work parties to break up the ice on the hostel driveway, to allow us to drive out of  the venue and pick up supplies. The heavy blanketing  of snow surrounding the  hostel certainly created a memorable setting for the week.

As in the first edition of STOAT, the format for the week consisted of participant-led talks following a syllabus prepared in advance by the mentors, with 3 talks per day. These were complemented by introductory and supplementary lectures given by the mentors, as well as informal discussions throughout the week. Volunteer note-takers recorded the main lectures, and their contributions form the basis of the present volume. 

We gratefully acknowledge the support of the Simons Foundation and , without which this workshop would not have been possible. We also thank the Crianlarich Youth Hostel for their hospitality. Our sincere thanks go to all the speakers for their carefully prepared talks, and to the note-takers for their diligent work in producing these notes. Finally, we extend our deep gratitude to Qiuyu and Mike for their continued support before, during, and after the workshop.

\begin{flushright}
Jennifer Brown, Benjamin Ha\"{i}oun, David Jordan, Patrick Kinnear and Iordanis Romaidis
\end{flushright}

%% file: Intro.tex
One of the central themes of research in low-dimensional topology consists of the study of \emph{exotic} behavior in dimension four, that is, of differences between the categories of smooth 4-manifolds and topological 4-manifolds.  The most fundamental such behavior is the existence of \emph{exotic pairs}: smooth 4-manifolds $X_1,X_2$ which are \emph{homeomorphic} $X_1\cong_{C^0}X_2$ but not \emph{diffeomorphic} $X_1\not\cong_{C^\infty} X_2$.

Showing that $X_1,X_2$ form an exotic pair involves two distinct steps.  First, one must show that they are homeomorphic.  Under suitable hypotheses, notably in the simply connected setting, Freedman's work \cite{freedman1982topology} and its extensions reduce this question to algebraic topological data; for manifolds with boundary, boundary data must also be taken into account.  Second, one must show that they are not diffeomorphic, typically by finding a smooth invariant $I$ for which $I(X_1)$ and $I(X_2)$ differ.  Classical tools for this step draw on gauge theory and Floer theory, including Donaldson invariants \cite{donaldson1990polynomial}, Seiberg--Witten invariants \cite{seiberg1994monopoles}, Heegaard Floer invariants \cite{ozsvath2004holomorphic}, and their generalizations.

These lectures explain how the \emph{Khovanov skein lasagna module} $\mathcal{S}_0^2(X)$, constructed by Morrison, Walker, and Wedrich \cite{MWW22}, detects exotic pairs of 4-manifolds through the work of Ren--Willis \cite{RW25KhovanovHomologyExotic}.  A concrete goal is to distinguish Akbulut's exotic pair: the 4-manifolds obtained by attaching a single $(-1)$-framed 2-handle to a 4-ball along the mirror of $5_2$ and the pretzel knot $P(3,-3,-8)$, respectively.  The method also gives further exotic pairs that do not appear to follow directly from existing gauge-theoretic or Floer-theoretic methods.

The construction uses combinatorial link homology together with smooth topology.  Morse theory and general position arguments describe links in $S^3$ by planar diagrams and link cobordisms in $S^3\times I$ by movies of diagrams.  The resulting homology groups and cobordism maps supply the labels and local relations for surfaces embedded in a 4-manifold.  This produces smooth invariants without gauge-theoretic analysis.  A key tool for detecting exotica is the quantum filtration on the closely related \emph{Lee skein lasagna module} $\mathcal{S}_0^{Lee}(X)$.

Unless otherwise stated, the 4-manifolds considered here are smooth, compact, and oriented, and may have boundary.  The lectures recall the required link homology theories and use basic algebraic topology and handle descriptions of 4-manifolds.  They proceed from the construction of the invariants to computational tools, the Lee filtration, and finally exotic-pair detection.

Lectures \ref{lec1}, \ref{lec2}, and \ref{lec3} recall Khovanov homology, its $\mathfrak{gl}_2$-variant, and their Lee deformations.  These theories assign modules to links and linear maps to link cobordisms; the $\mathfrak{gl}_2$-variant resolves the sign ambiguity in the original cobordism maps.  Lecture \ref{lec4} addresses the sweep-around move, a crucial step in passing from diagrams in $\mathbb{R}^3$ to links in abstract 3-spheres.  A link homology theory $Z$ with the required functoriality, monoidal structure, and compatibility with these moves gives a skein lasagna module $\mathcal{S}_0^Z(X)$.  Roughly speaking, its generators are surfaces in $X$ with finitely many input balls removed and with the input links labelled by elements of $Z$; its relations come from the cobordism maps.  Lecture \ref{lec5} gives the precise definition, and Lecture \ref{lec6} develops its formal properties.

Lecture \ref{lec7} introduces the main computational tool, the 2-handlebody formula of Manolescu--Neithalath \cite{MN22}.  For a 4-manifold built by attaching 2-handles to a 4-ball, it expresses $\mathcal{S}_0^2(X)$ in terms of the link homology of cables of the attaching link.  Lecture \ref{lec8} combines this formula with Ng's bounds on Khovanov homology \cite{Ng05} to give smooth embedding criteria forcing $\mathcal{S}_0^2(X)$ to vanish.  Lecture \ref{lec9} gives corollaries and establishes, for 2-handlebodies, a rank inequality comparing the Khovanov module with the associated graded of the Lee module.

Lectures \ref{lec10}, \ref{lec11}, and \ref{lec12} develop the Lee theory.  Over $\mathbb{Q}$, Lee link homology has a basis indexed by orientations, with cobordism maps described by compatible orientations and explicit scalar factors.  Lecture \ref{lec10} uses this structure to describe the underlying vector space and gradings of $\mathcal{S}_0^{Lee}(X)$ for any $X$, without determining its quantum filtration.  This distinction is essential: the filtration contains the smooth information needed for exotic-pair detection.  For knots, the quantum filtration on Lee homology gives rise to Rasmussen's $s$-invariant and its smooth slice genus bound \cite{rasmussen2010khovanov}.  The induced filtration on the Lee skein lasagna module similarly gives \emph{lasagna $s$-invariants}, whose values lie in $\mathbb{Z}\cup\{-\infty\}$ and which bound genera of smooth surfaces in $X$.  Lecture \ref{lec11} develops these properties.  Lecture \ref{lec12} then expresses the lasagna $s$-invariants of 2-handlebodies as limits of suitably normalized $s$-invariants of cables.

The last three lectures apply these tools to nonvanishing and exotic-pair detection.  Lecture \ref{lec13} outlines the main computational theorem.  Write $X_n(K)$ for the 4-manifold obtained by attaching an $n$-framed 2-handle to a 4-ball along a knot $K$.  For sufficiently negative $n$, the theorem gives $s(X_n(K);0)=0$ and computes the part of the Khovanov skein lasagna module in homological degree zero and homology class zero over $\mathbb{Q}$.  If $K$ is positive, then for $n\leq 0$ it also gives $s(X_n(K);1)=s(K)-n$, where $1$ denotes a generator of $H_2(X_n(K))\cong\mathbb{Z}$; for $n<0$, it computes the corresponding Khovanov module in homological degree zero.  These computations and the genus bounds distinguish Akbulut's pair in Lecture \ref{lec14}.  Lecture \ref{lec15} develops further examples, including a family of exotic knot traces arising from satellite constructions.

\begin{flushright}
Qiuyu Ren and Mike Willis
\end{flushright}

%% file: talks/1-1/1-1.tex

\newcommand{\overcross}[1]{
  \vcenter{\hbox{\begin{tikzpicture}[scale=0.6]
    \draw[#1] (0.6,-0.6) -- (-0.6,0.6); 
    \draw[white,line width=5pt] (-0.6,-0.6) -- (0.6,0.6); 
    \draw[#1] (-0.6,-0.6) -- (0.6,0.6); 
  \end{tikzpicture}}}
}

\newcommand{\undercross}[1]{
  \vcenter{\hbox{\begin{tikzpicture}[scale=0.6]
    \draw[#1] (-0.6,-0.6) -- (0.6,0.6);
    \draw[white,line width=3pt] (0.6,-0.6) -- (-0.6,0.6); 
    \draw[#1] (0.6,-0.6) -- (-0.6,0.6);
  \end{tikzpicture}}}
}
\newcommand{\zeroresolution}{
    \vcenter{\hbox{\begin{tikzpicture}[scale=0.6]
    \draw (-0.5,0.6) .. controls (-0.25,0) and (0.25,0) .. (0.5,0.6);
    \draw (-0.5,-0.6) .. controls (-0.25,0) and (0.25,0) .. (0.5,-0.6);
  \end{tikzpicture}}}
  }
\newcommand{\oneresolution}{
    \vcenter{\hbox{\begin{tikzpicture}[scale=0.6]
    \draw (-0.5,0.6) .. controls (-0.1,0.3) and (-0.1,-0.3) .. (-0.5,-0.6);
    \draw (0.5,0.6) .. controls (0.1,0.3) and (0.1,-0.3) .. (0.5,-0.6);
  \end{tikzpicture}}}
  }
\newcommand{\unknot}{ \vcenter{\hbox{\begin{tikzpicture}[scale=0.6]
    \draw (0,0) circle (0.5);
  \end{tikzpicture}}}}

\newcommand{\singlestrand}{
  \vcenter{\hbox{\begin{tikzpicture}[scale=0.6]
    \draw(0,-0.6) -- (0,0.6);
  \end{tikzpicture}}}
}

\newcommand{\reidemeisterone}{
  \vcenter{\hbox{\begin{tikzpicture}[scale=0.6]
    \coordinate (C) at (-0.1,0);
    \coordinate (X) at (-0.1,-0.6);
    \coordinate (Y) at (-0.1,0.6);
    \coordinate (A0) at (0.1,0.1);
    \coordinate (A1) at (0.1,-0.3);
    \coordinate (B) at (0.3,-0.1);
    \draw (A1) [out=180,in=-80] to (C);
    \draw (C) [out=100,in=-90] to (Y);
    \draw[white,line width=3pt] (X) [out=90,in=-100] to (C);
    \draw[white,line width=3pt] (C) [out=80,in=90] to (B);
    \draw[white,line width=3pt] (B) [out=-90,in=0] to (A1);
    \draw(X) [out=90,in=-100] to (C);
    \draw(C) [out=80,in=180] to (A0);
    \draw(A0) [out=0,in=90] to (B);
    \draw(B) [out=-90,in=0] to (A1);
  \end{tikzpicture}}}
}
\newcommand{\reidemeistertwo}{
    \vcenter{\hbox{\begin{tikzpicture}[scale=0.6]
    \draw (-0.5,0.6) .. controls (-0.4,-0.4) and (0.4,-0.4) .. (0.5,0.6);
    \draw[white,line width=3pt] (-0.5,-0.6) .. controls (-0.4,0.4) and (0.4,0.4) .. (0.5,-0.6); 
    \draw (-0.5,-0.6) .. controls (-0.4,0.4) and (0.4,0.4) .. (0.5,-0.6);
  \end{tikzpicture}}}}
\newcommand{\reidemeisterthreeleft}{
    \vcenter{\hbox{\begin{tikzpicture}[scale=0.6]
    \draw(0.6,-0.6) .. controls (-0.3, 0) .. (-0.3,0.6); 
    \draw[white,line width=3pt] (-0.6,-0.6) .. controls (0.3, 0) ..  (0.3,0.6); 
    \draw(-0.6,-0.6) .. controls (0.3, 0) ..  (0.3,0.6); 
    \draw[white,line width=3pt] (-0.6,0.6) .. controls (-0.3,0) and (0.3,0).. (0.6,0.6);
    \draw(-0.6,0.6) .. controls (-0.3,0) and (0.3,0).. (0.6,0.6);
  \end{tikzpicture}}}}
\newcommand{\reidemeisterthreeright}{
    \vcenter{\hbox{\begin{tikzpicture}[scale=0.6]
    \draw(0.6,-0.6) .. controls (0.3, 0) .. (-0.3,0.6); 
    \draw[white,line width=3pt] (-0.6,-0.6) .. controls (-0.3, 0) ..  (0.3,0.6); 
    \draw(-0.6,-0.6) .. controls (-0.3, 0) ..  (0.3,0.6); 
    \draw[white,line width=3pt] (-0.6,0) .. controls (-0.3,-0.6) and (0.3,-0.6).. (0.6,0);
    \draw(-0.6,0) .. controls (-0.3,-0.6) and (0.3,-0.6).. (0.6,0);
  \end{tikzpicture}}}}
\newcommand{\linkthreeundercross}{
    \vcenter{\hbox{\begin{tikzpicture}[scale=1.5]
        \coordinate (T) at (-0.1,0.9);
        \coordinate (L) at (-0.1,-0.9);
        \coordinate (T') at (-0.05,0.7);
        \coordinate (L') at (-0.05,-0.7);
        \coordinate (AL) at (0,0.6);
        \coordinate (AR) at (0.3,0.6);
        \coordinate (BL) at (0,0.2);
        \coordinate (BR) at (0.3,0.2);
        \coordinate (CL) at (0,-0.2);
        \coordinate (CR) at (0.3,-0.2);
        \coordinate (DL) at (0,-0.6);
        \coordinate (DR) at (0.3,-0.6);
        \draw (AL) [out=90, in=0] to (T');
        \draw[oriented] (T') [out=180,in=180] to (L');
        \draw (L') [out=0, in=-90] to (DL);
        \draw (AR) [out=90, in=0] to (T);
        \draw (T)[oriented] [out=180, in=180] to (L);
        \draw (L) [out=0, in=-90] to (DR);
        \draw (AR) [out=-90,in=90] to (BL);
        \draw[white,line width=3pt] (AL) [out=-90, in=90] to (BR);
        \draw (AL) [out=-90, in=90] to (BR);
        \draw (BR) [out=-90, in=90] to (CL);
        \draw [white,line width=3pt] (BL) [out=-90, in=90] to (CR);
        \draw (BL) [out=-90, in=90] to (CR);
        \draw (CR) [out=-90, in=90] to (DL);
        \draw [white,line width=3pt] (CL) [out=-90, in=90] to (DR);
        \draw (CL) [out=-90, in=90] to (DR);
    \end{tikzpicture}}}
}
\newcommand{\torus}{
    \vcenter{\hbox{\begin{tikzpicture}[yscale=cos(70)]
        \draw[double distance=5mm] (0:0.8) arc (0:180:0.8);
        \draw[double distance=5mm] (180:0.8) arc (180:360:0.8);
    \end{tikzpicture}}}
}
\newcommand{\sphere}{
    \vcenter{\hbox{\begin{tikzpicture}
        \draw (0,0) circle(1);
        \draw (0,0) ellipse (1 and .2);
    \end{tikzpicture}}}
}
\newcommand{\tube}[1]{
    \vcenter{\hbox{\begin{tikzpicture}[scale=0.6]
        \draw(-1,1) circle(0.5);
        \draw(1,1) circle(0.5);
        \draw(-1,-1) circle(0.5);
        \draw(1,-1) circle(0.5);
    \ifthenelse{\equal{#1}{u}}{
        \draw[white,line width=4.5pt] (-1,1) .. controls (-0.5,0.375) and (0.5,0.375) .. (1,1);
        \draw (-1.1,1) .. controls (-0.5,0.25) and (0.5,0.25) .. (1.1,1);
        \draw (-0.9,1) .. controls (-0.5,0.5) and (0.5,0.5) .. (0.9,1);
    }{
    \ifthenelse{\equal{#1}{d}}{
        \draw[white,line width=4.5pt] (-1,-1) .. controls (-0.5,-0.375) and (0.5,-0.375) .. (1,-1);
        \draw (-1.1,-1) .. controls (-0.5,-0.25) and (0.5,-0.25) .. (1.1,-1);
        \draw (-0.9,-1) .. controls (-0.5,-0.5) and (0.5,-0.5) .. (0.9,-1);
    }
    {\ifthenelse{\equal{#1}{l}}{
        \draw[white,line width=4.5pt] (-1,1) .. controls (-0.375,0.5) and (-0.375,-0.5) .. (-1,-1);
        \draw (-1,1.1) .. controls (-0.25,0.5) and (-0.25,-0.5) .. (-1,-1.1);
        \draw (-1,0.9) .. controls (-0.5,0.5) and (-0.5,-0.5) .. (-1,-0.9);
    }{
        \draw[white,line width=4.5pt] (1,1) .. controls (0.375,0.5) and (0.375,-0.5) .. (1,-1);
        \draw (1,1.1) .. controls (0.25,0.5) and (0.25,-0.5) .. (1,-1.1);
        \draw (1,0.9) .. controls (0.5,0.5) and (0.5,-0.5) .. (1,-0.9);
    }}}
    \end{tikzpicture}}}
}

\newcommand{\reidequiv}[1]{\begin{array}{cc}
    #1\\
    =
\end{array}}

\textit{Talk by Luuk Stehouwer, notes by Julia Bierent.}
\bigskip

\section{Introduction}

Khovanov homology categorifies the Jones polynomial into a chain complex defined up to homotopy. It has some (not all, but it will be fixed in later talks) functoriality properties with respect to knots.

The Kauffman bracket is a local polynomial invariant of framed links under Reidemeister moves of type II and III. If $L$ is a link diagram, we denote its Kauffman bracket by
\begin{equation*}
    \langle L \rangle \in \Zb[q,q^{-1}].
\end{equation*}
It is subject to the following conventions: let $L_1,L_2$ framed link diagrams,
\begin{align*}
    &\left\langle \undercross{none} \right\rangle= \left\langle \zeroresolution \right\rangle -q \left\langle \oneresolution \right\rangle,\\
    &\left \langle \unknot \right \rangle = q + q^{-1}, \quad \langle \varnothing \rangle = 1,\\
    &\langle L_1 \amalg L_2\rangle=\langle L_1 \rangle \langle L_2 \rangle.
\end{align*}
Now in Khovanov homology, we would like to assign to a link a graded (by the quantum degree $q$) chain complex.

\section{Resolutions}
There are several ways of resolving a single link, which all together form its \emph{cube},
\begin{definition}
    A \emph{complete resolution} of a link $L$ is an element of the \emph{cube of $L$},
    \begin{equation*}
        \cube(L):=\{0,1\}^{\text{nb crossings }(L)}.
    \end{equation*}
\end{definition}
\begin{definition}
    The \emph{height} of a link $L$ is the function
    \begin{equation*}
        \height: \cube(L) \to \Zb,
    \end{equation*}
    assigning to a complete resolution of $L$ its number of level one resolutions.
\end{definition}
Note that from these definitions we can compute the Kauffman bracket
\begin{equation*}
    \langle L \rangle = \sum_{\res\in\cube(L)}(-q)^{\height(\res)}(q+q^{-1})^{\pi_0(\res)},
\end{equation*}
where $\pi_0(\res)$ is the number of circles in the resolution $\res$.
\begin{definition}
    The \emph{quantum dimension} of a $\Zb$-graded vector space $V=\bigoplus_{n\in \Zb} V_n$ is
    \begin{equation*}
        q\dim:=\sum_{n\in \Zb} \dim (V_n)q^n.
    \end{equation*}
\end{definition}
From now on in this section, $V$ will denote the $\Zb$-graded vector space over a field $\Kb$ with quantum dimension equal to $q+q^{-1}$, i.e.,
\begin{equation*}
    V:= \Span \{v_+,v_-\},
\end{equation*}
with grading $|v_+|=1$ and $|v_-|=-1$. Now we can define the Kauffman bracket by
\begin{equation*}
    \langle L \rangle = \sum_{\res\in\cube(L)}(-1)^{\height(\res)}q\dim(V^{\otimes\pi_0(\res)}\{\height(\res)\}),
\end{equation*}
and if 
\begin{equation*}
    \left(\bigoplus_{\substack{\res\in\cube(L)\\ \height(\res)=r}}V^{\otimes\pi_0(\res)}\{r\}\right)_r
\end{equation*}
is a complex of graded vector spaces, then its Euler characteristic is the Kauffman bracket.
\section{Reidemeister moves}
The Kauffman bracket is invariant under Reidemeister moves of type II and III:
\begin{align*}
    \reidemeistertwo &\reidequiv{R2} \zeroresolution,\\
    \reidemeisterthreeleft &\reidequiv{R3} \reidemeisterthreeright.
\end{align*}
but it is not invariant for Reidemeister move of type I:
\begin{equation*}
    \singlestrand \reidequiv{R1}\reidemeisterone,
\end{equation*}
indeed,
\begin{align*}
    \left\langle \reidemeisterone \right\rangle &= \left \langle \quad \singlestrand \quad \right \rangle - q \left\langle\hspace{0.5em} \singlestrand \quad \unknot \right\rangle\\
    &=\left \langle \quad \singlestrand \quad \right \rangle-q(q+q^{-1})\left \langle \quad \singlestrand \quad \right \rangle\\
    &=-q^2\left \langle \quad \singlestrand \quad \right \rangle.
\end{align*}

From now on, we will need to orient links, and we will represent it by arrows as follows,
\begin{equation*}
    \begin{array}{cccc}
        \overcross{oriented}&, &\undercross{oriented}&.\\
        \text{positive crossing} &&\text{negative crossing}&\\
        n_+= \text{number of positive crossings} && n_-= \text{number of negative crossings} &
    \end{array}
\end{equation*}
\section{Building a chain complex}
\begin{definition}
    The (unnormalized) \emph{Jones polynomial} is
    \begin{equation*}
        \widehat{J}(L)=(-1)^{-n_-}q^{n_+-2n_-}\langle L\rangle
    \end{equation*}
\end{definition}
We then want to shift the complex by
\begin{equation*}
    [-n_-]\{n_+-2n_-\},
\end{equation*}
where $[-]$ is a shift in height and $\{-\}$ a shift in quantum degree.
\begin{example}
    Let us consider the following link, with $n_+=0$ and $n_-=3$:
    \begin{equation*}
        \linkthreeundercross
    \end{equation*}
    we can build the cube of its resolutions
\begin{figure}
    \centering
    \includegraphics[width=0.3\linewidth]{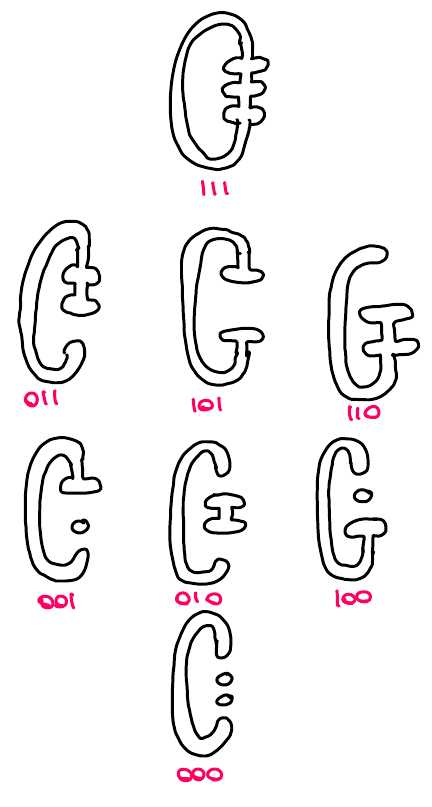}
    \caption{Cube of the link $n_+=0$ and $n_-=3$}
    \label{fig:cube}
\end{figure}
\end{example}

We can find a $2d$ TQFT, i.e., a Frobenius algebra,
\begin{equation*}
    Z: \Cob_{2,1} \to \Vect,
\end{equation*}
so that $Z\left(\unknot\right)=V$. It is given by the following data:
\begin{itemize}
    \item the multiplication $m:V\otimes V\to V$ is defined by $v_+$ being the unit and $v_-^2=0$;
    \item the counit $c:V\to \Kb$ is defined by 
    \begin{equation*}
        c(v_+)=0, \quad c(v_-)=1;
    \end{equation*}
    \item and the comultiplication $\Delta:V \to V\otimes V$ is defined by
    \begin{align*}
        &\Delta(v_+)=v_+\otimes v_- + v_-\otimes v_+,\\
        &\Delta(v_-)=v_-\otimes v_-.
    \end{align*}
\end{itemize}
So now we have
\begin{equation*}
    \begin{tikzcd}[column sep = 40]
        \Links \arrow[r,dashed,"\text{cube}"]&\Cob\arrow[r,"\text{fixed }","2d \text{ TQFT}"'] &\ZChain,
    \end{tikzcd}
\end{equation*}
the first map is not well defined but the composition does have a chance to be well defined. Observe that the comultiplication $\Delta$ and the multiplication $m$ are of degree $-1$. This means that the quantum differentials would have degree $-1$, and thus the dimensions would not cancel in the Euler characteristic. One can solve that issue by adding grading shifts.

Let $ \Cob_{2,1}^{\subseteq\Rb^3}$ be the category with
\begin{itemize}
    \item objects: one dimensional oriented manifolds in $\Rb^2$;
    \item morphisms: two dimensional oriented cobordisms in $\Rb^2\times[0,1]$, up to isotopy.
\end{itemize}
Now consider $\ch(\Zb[\Cob_{2,1}^{\subseteq \Rb^3}])$, i.e., chain complexes in the category with objects
\begin{equation*}
    \varnothing^{\oplus n_0}\oplus {S^1}^{\oplus n_1}\oplus (S^1\amalg S^1)^{\oplus n_2}\oplus \ldots,
\end{equation*}
and morphisms are matrices with entries morphisms in $\Cob_{2,1}^{\subseteq \Rb^3}$. For it to be a chain complex, we need to sprinkle some signs, so that differential diagrams commute up to a sign and cancel each other, which then give a chain complex.

\begin{prop}
    Given a link diagram $L$, there exists a chain complex
    $[\![L]\!]\in \ch(\Zb[\Cob_{2,1}^{\subseteq \Rb^3}])$
\end{prop}
The issue is that there exists isotopic links giving different (non homotopy equivalent) chain complexes. To solve this, we need to consider $\Kob/l$, the quotient of $ \ch(\Zb[\Cob_{2,1}^{\subseteq \Rb^3}])$ by the relations $l$:
\begin{align*}
    \torus \simeq 2,\\
    \sphere \simeq 0,\\
    4Tu: \tube{u}+\tube{d}\simeq\tube{l}+\tube{r}
\end{align*}

\begin{theorem}
    $[\![L]\!]\in \Kob/l$ is a link invariant
\end{theorem}
\begin{corollary}
    Let
    \begin{equation*}
        Z: \Cob_{2,1}^{\subseteq\Rb^3}\to \Zb\text{-graded } \Ab \text{ groups or modules}
    \end{equation*}
    be a graded functor satisfying
    \begin{align*}
        Z\left(\torus\right)=2,\\
        Z\left(\sphere\right)=0,\\
        Z(4Tu)=0,
    \end{align*}
    then we get a link invariant.
\end{corollary}
So now we have a map
\begin{equation*}
    \Links \to \Kob/l \to \ZChain,
\end{equation*}
which is functorial up to a sign.

%% file: talks/1-2/1-2.tex
\textit{Talk by Tomas Mejia Gomez, notes by Matthias Vancraeynest.}
\bigskip

\section{Introduction}
One can consider $\gl_2$ homology as a version of Khovanov homology that has better formal properties. In particular, $\gl_2$ homology is functorial. Moreover, in the case of Khovanov homology the orientation of the links becomes only relevant when considering the degree shifts of the complex, while in the $\gl_2$ homology the orientation is essential from the beginning. For a link $L$ with diagram $D$, we will define $\gl_2$ homology as
\begin{align*}
    \khr^{h,q}_2 := H_*(V(\llbracket D\rrbracket_{or})),
\end{align*}
where the subscript $2$ corresponds to $\gl_2$, $V$ corresponds to some TQFT as before and $\llbracket D\rrbracket_{or}$ to some cube of resolutions, now taking values in the category $\ch(\foam)$. The category $\foam$ will be defined later and can be thought of as some sort of refinement of $\mathit{Cob}/\ell$ from before. Also, note there is no degree shift in this definition.
\paragraph{Facts}
\begin{itemize}
    \item $\khr^{h,q}_2$ is functorial with respect to link cobordisms  both in $\Rb^3 \times I$ and $S^3 \times I$.
    \item There exist isomorphisms
    \begin{align}\label{gl2 to Kh}
        \khr^{h,q}_2(L) \cong \text{Kh}^{h,-q-w(L)}(-L),
    \end{align}
    where $-L$ is the mirror image of the link $L$ and $w(L)$ is the writhe.
\end{itemize}
Moreover, these isomorphisms are natural in the following way. Consider $S: L_1 \to L_2$ a link cobordism, then the following square commutes up to a sign

\[
\begin{tikzcd}
\khr_2(L_1) \arrow[r, "\cong"] \arrow[d, "\khr_2(S)"] &
\text{Kh}(-L_1) \arrow[d, "\pm\text{Kh}(-S)"] \\
\khr_2(L_2) \arrow[r, "\cong"'] &
\text{Kh}(-L_2)
\end{tikzcd}.
\]
\section{The category $\foam$}
\begin{figure}[H]
    \centering
    \includegraphics[scale=0.2]{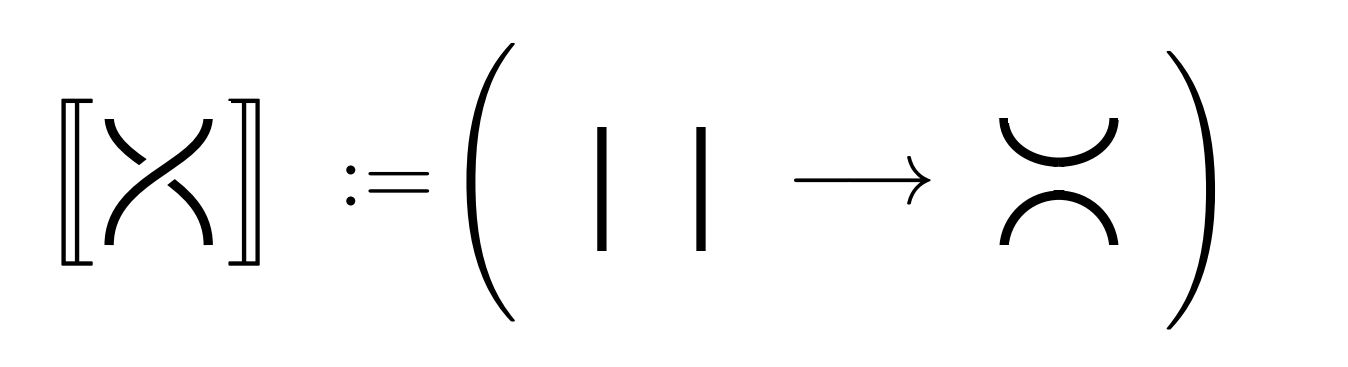}
    \caption{Unoriented skein relation, adapted from \cite{KW23}.}
    \label{unoriented skein relation}
\end{figure}

How to make sense of crossing resolutions in the presence of orientations? This question motivates the category $\foam$.\\
Recall that earlier we had skein relations of the form as in Figure \ref{unoriented skein relation}

Suppose one would like to introduce orientations, for example going from the bottom to the bottom. One could label the source on the right hand side naturally with its corresponding orientation. However, a compatible orientation is not possible for the target on the right hand side. \\
\\In order to deal with this, one introduces \textit{webs} on the level of diagrams and \textit{foams} on the level of cobordisms.
\begin{definition}
A web is a trivalent, directed, planar graph where each edge is labeled by either $1$ or $2$ and is drawn solid or doubled respectively. The only allowed vertices are given in Figure \ref{flow condition}.
\begin{figure}[H]
    \centering
    \includegraphics[scale=0.2]{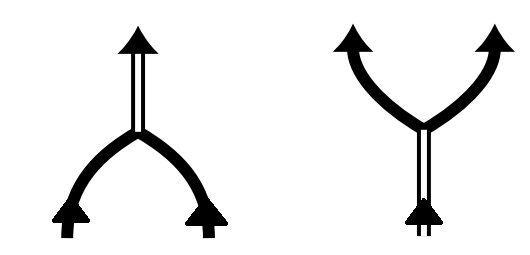}
    \caption{Allowed vertices, adapted from \cite{KW23}.}
    \label{flow condition}
\end{figure}
\end{definition}

\begin{figure}[H]
    \centering
    \includegraphics[scale=0.55]{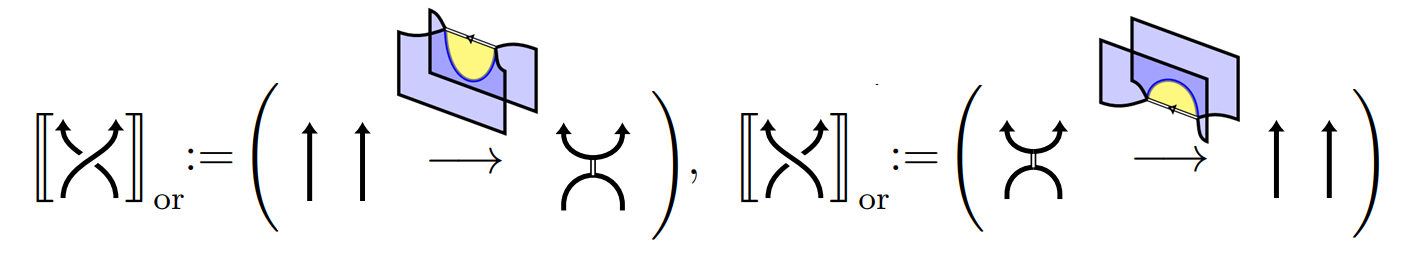}
    \caption{Oriented skein relations, adapted from \cite{KW23}.}
    \label{Oriented skein relations}
\end{figure}

\begin{definition}
    A foam is a two-dimensional CW complex obtained by gluing faces along seams. Each face is oriented and is labeled either $1$ or $2$. Faces can be dotted. They are glued as shown in Figure \ref{foam}, where the $1$-labelled faces are shaded blue and the $2$-labelled faces are shaded yellow.
    \begin{figure}[H]
    \centering
    \includegraphics[scale=0.3]{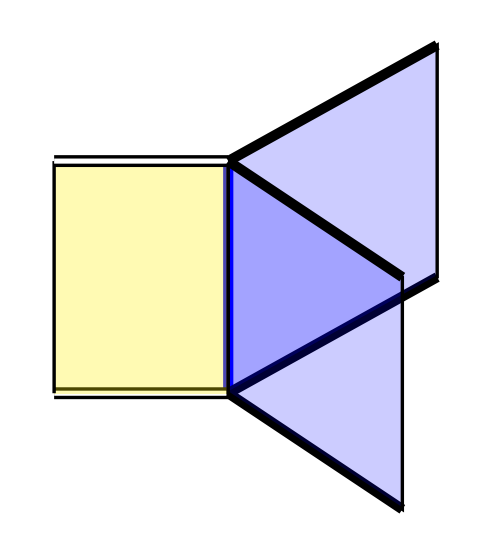}
    \caption{Gluing faces along a seam, adapted from \cite{KW23}.}
    \label{foam}
\end{figure}
\end{definition}
\begin{definition}[\cite{B10}, \cite{KW23}]
    The $\gl_2$ foam category $\foam$ is the additive completion of the graded pre-additive category with
    \begin{itemize}
        \item \textbf{objects} webs embedded in $\Rb^2$ (and degree shifts thereof),
        \item  \textbf{morphisms} $\Zb$-linear combinations of foams embedded in $\Rb^2\times I$, up to isotopy and the local relations given in Figure \ref{foam relations}.
    \end{itemize} 
    \begin{figure}[H]
    \centering
    \includegraphics[scale=0.45]{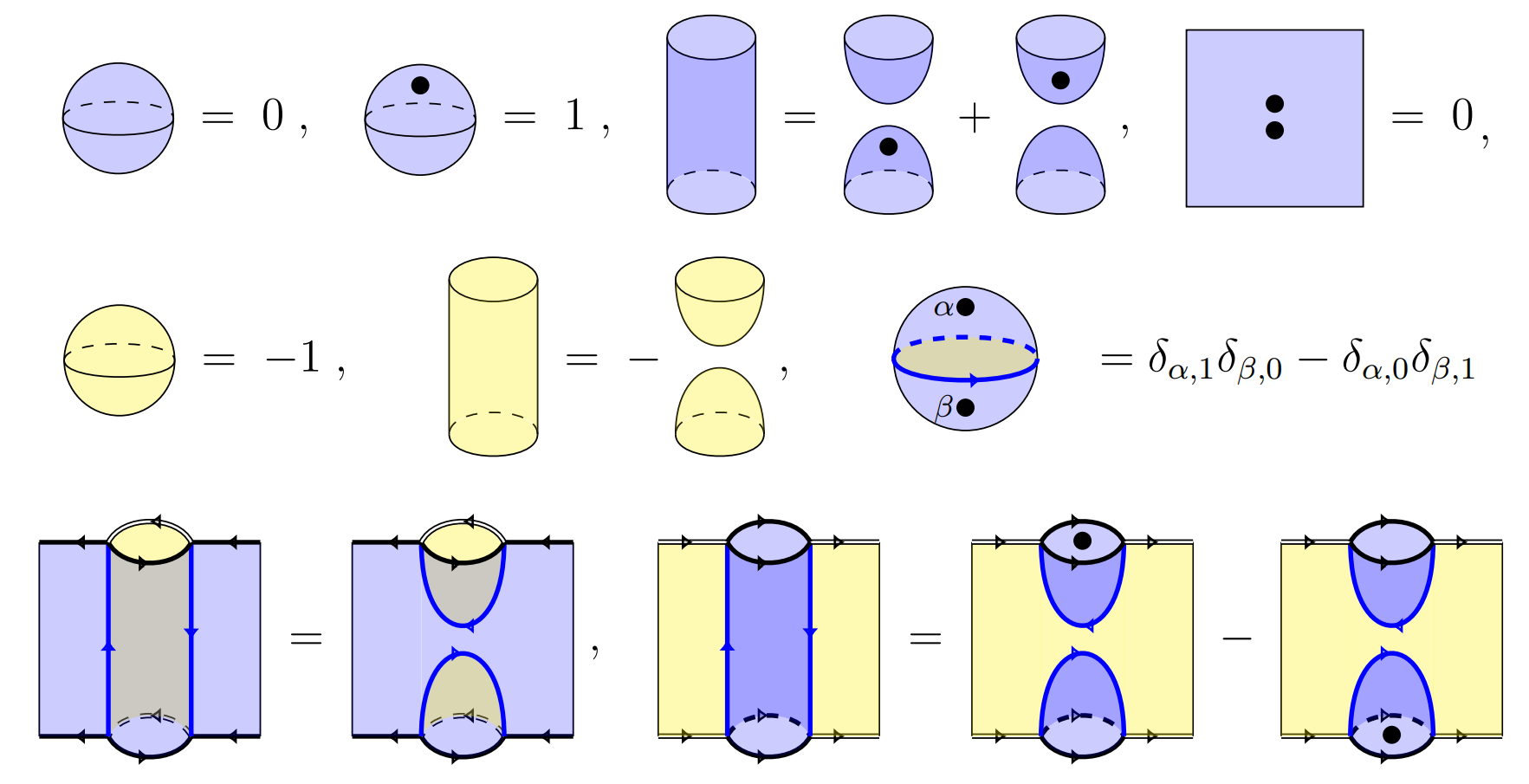}
    \caption{Local foam relations,  from \cite{KW23}.}
    \label{foam relations}
\end{figure}
    In Figure \ref{foam relations}, the labels $\alpha, \beta$ denote whether a dot is present $(1)$ or not $(0)$. 
\end{definition}
With this machinery in play, one updates the skein relations to be the ones in Figure \ref{Oriented skein relations}.

\begin{figure}[H]
    \centering
    \includegraphics[scale=0.55]{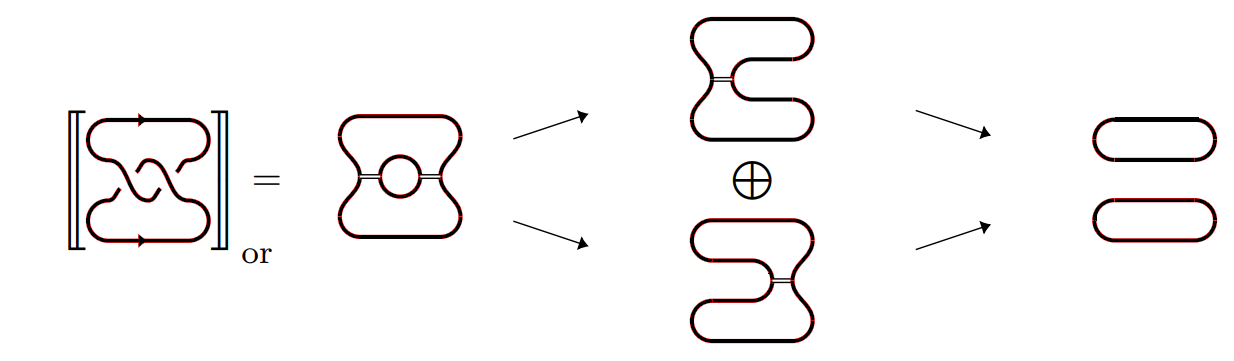}
    \caption{Hopf link resolution, adapted from \cite{W25}.}
    \label{Hopf link resolution}
\end{figure}

We now can resolve links in $\foam$. For example the resolution for the Hopf link up to some sign rule is given in Figure $\ref{Hopf link resolution}$.

We can now formally define the $\gl_2$ homology.
\section{$\gl_2$ homology}
\begin{figure}[H]
    \centering
    \includegraphics[scale=0.55]{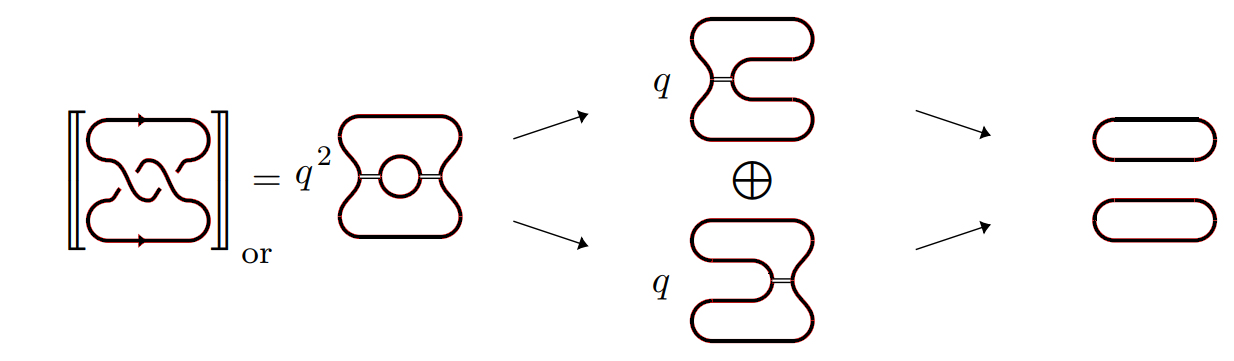}
    \caption{Hopf link resolution, adapted from \cite{W25}.}
    \label{Hopf link resolution with q}
\end{figure}

\begin{definition}
    The $\gl_2$ homology of a link $L$ is given by  $$\khr^{h,q}_2 := H_*(V(\llbracket D\rrbracket_{or})),$$ where the TQFT $V$ is given by $V(\Gamma) = \hom_{\foam}(\emptyset,\Gamma)$ for any web $\Gamma$.
\end{definition}
If we now fix gradings depending on the crossing, one obtains the resolution in Figure $\ref{Hopf link resolution with q}$.

\begin{figure}[H]
    \centering
    \includegraphics[scale=0.55]{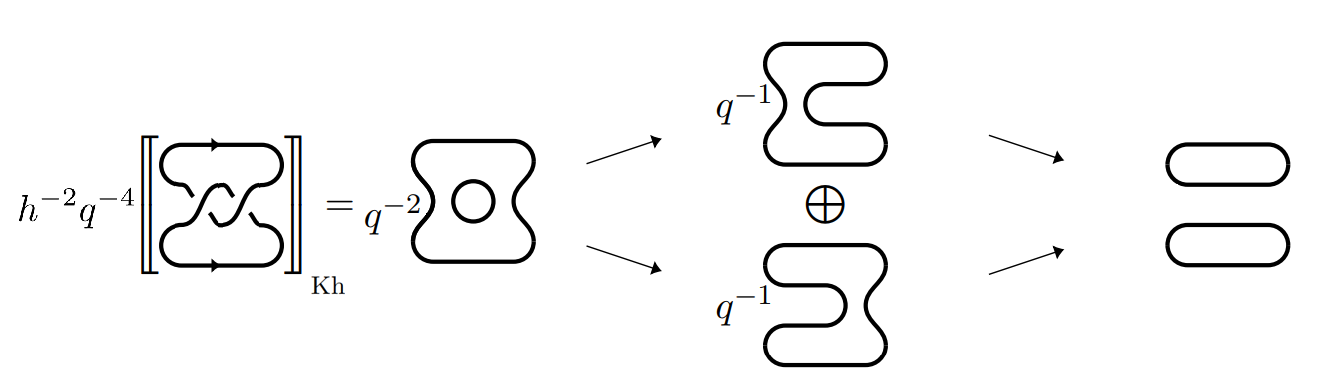}
    \caption{Khovanov resolution of Hopf link, adapted from \cite{W25}.}
    \label{khovanov hopf link}
\end{figure}

For the Khovanov bracket, one obtains the resolution as in Figure \ref{khovanov hopf link}.
A naive comparison would suggest a map which forgets the doubled edges and $q$ is mapped to $q^{-1}$. However, note that the map \ref{gl2 to Kh} is not a functor. Nevertheless there exists a highly non-trivial map:
\begin{theorem}[\cite{BHPW23}]
    There exists a functor \[\mathit{Cob}/\ell  \to \foam.\]
\end{theorem}
\section{Functoriality}
\begin{figure}[H]
    \centering
    \includegraphics[scale=0.3]{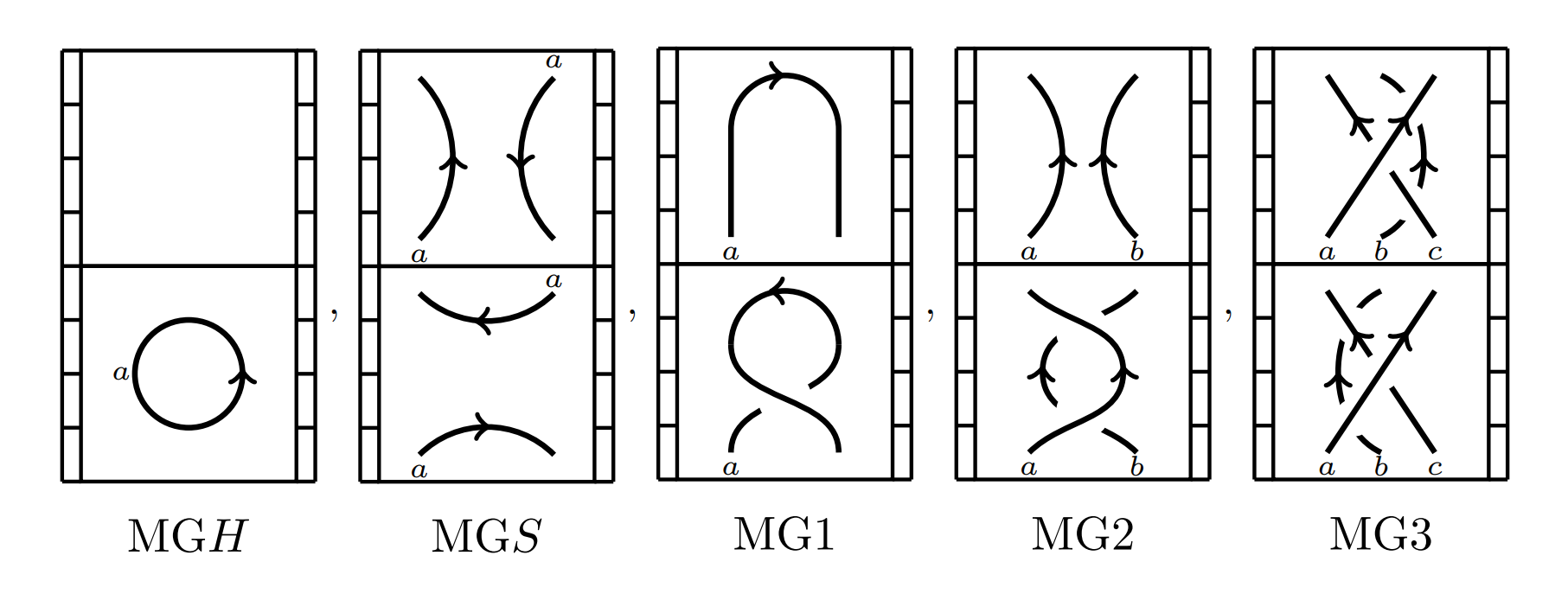}
    \caption{Examples of elementary movies, adapted from \cite{ETW17}.}
    \label{elementary movies}
\end{figure}

We conclude with a remark on functoriality. For a cobordism $S$ between links $L_1$ and $L_2$, there is an induced map between the two complexes associated to the links. A link cobordism can be expressed as composition of elementary movies whose consecutive diagrams show the transformation of horizontal slices of the cobordism. See Figure \ref{elementary movies} for examples.
To each of these movies we associate its corresponding chain map. These movies should satisfy certain coherence conditions called \textit{movie moves}. There are in fact $15$ of such movie moves and an example can be found below.
\begin{figure}[H]
    \centering
    \includegraphics[scale=0.3]{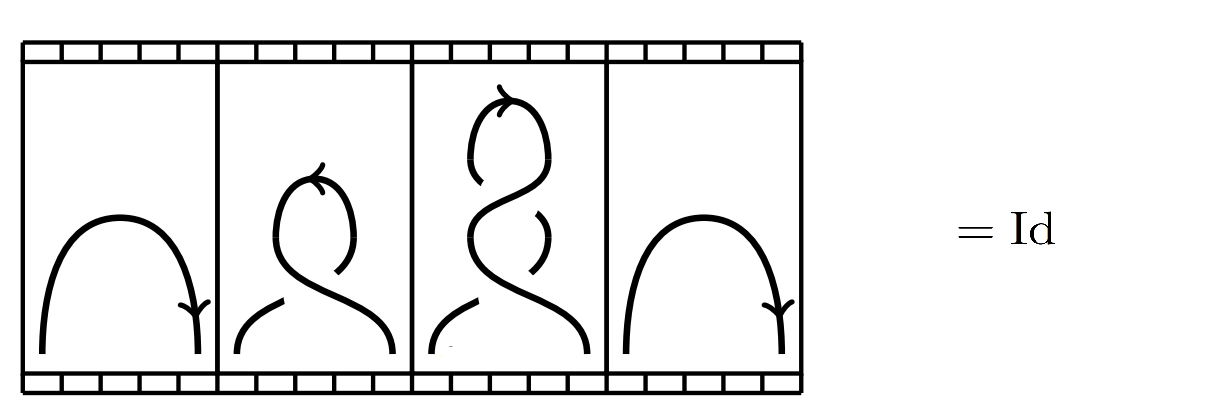}
    \caption{Example of a movie move, adapted from \cite{ETW17}.}
    \label{movie move}
\end{figure}
Proving functoriality amounts to verifying that for each movie move the induced maps on homology coincide. The essential insight of Bar-Natan is that the group of degree $0$ endomorphisms of many basic webs in $\foam$ is isomorphic to $\Zb$. Additionally, each elementary Reidemeister movie induces a homotopy equivalence, which implies that the endomorphism is equal to either $\text{Id}$ or $-\text{Id}$. This argument holds for movie moves equivalent to Id as the one in Figure $\ref{movie move}$.
Note that a similar argument was already used in the case of Khovanov homology.
Finally, one should figure out the signs in a simplified setting, i.e. Lee homology, which will be discussed in the next lecture.

%% file: talks/1-3/1-3.tex
\textit{Talk by Ali Ramsey, notes by Juan Ramón Gómez García.}
\bigskip

\section{Definition of Lee Homology}

Recall that in the definition of Khovanov homology, we have a Frobenius algebra with underlying vector space $V=\mathrm{span}\{v_+,v_-\}$ and structure maps determined by $$m(v_+\otimes v_+)=v_+,\quad m(v_+\otimes v_-)=m(v_-\otimes v_+)=v_-,\quad m(v_-\otimes v_-)=0,\quad \eta(1)=v_+,$$ $$\Delta(v_+)=v_+\otimes v_-+v_-\otimes v_+,\quad \Delta(v_-)=v_-\otimes v_-,\quad\varepsilon(v_-)=1,\quad\varepsilon(v_+)=0.$$ Note that the algebra $(V,m,\eta)$ is isomorphic to $\mathbb{Q}[x]/(x^2)$, with $v_+$ corresponding to $1$ and $v_-$ corresponding to $x$. \emph{Lee homology} is obtained by replacing this Frobenius algebra structure on $V$ with the one defined by $$m(v_+\otimes v_+)=m(v_-\otimes v_-)=v_+,\quad m(v_+\otimes v_-)=m(v_-\otimes v_+)=v_-,\quad \eta(1)=v_+,$$ $$\Delta(v_+)=v_+\otimes v_-+v_-\otimes v_+, \quad \Delta(v_-)=v_-\otimes v_-+v_+\otimes v_+, \quad\varepsilon(v_+)=0,\quad\varepsilon(v_-)=1.$$ In this case, we have an isomorphism between $(V,m,\eta)$ and $\mathbb{Q}[x]/(x^2-1)$ given by the same identification as above.

Recall the quantum grading $q$, which we can write by setting $p(v_\pm) = \pm 1$, $h = |v| - n_-$, and:
$$ q(v) = p(v) + h(v) + n_+ - n_- $$
where for a tensor product, $p(v_1 \otimes \dots \otimes v_n) = \sum p(v_i)$. Note that $q(dv) \ge q(v)$, so we obtain a filtered chain complex $C_{Lee}$:
$$ 0 = F^p C_{Lee} \subseteq \dots \subseteq F^{p-k} C_{Lee} \subseteq \dots \subseteq F^q C_{Lee} = C_{Lee} $$
where the filtration levels are defined by $F^p C_{Lee} := \langle v : q(v) \ge p \rangle$.

\begin{theorem}
For a link $L$ with $n$ components, the dimension of the Lee homology is:
$$ \dim_{\mathbb{Q}} H_{Lee}(L) = 2^n. $$
\end{theorem}

Set $a=v_-+v_+$ and $b=v_--v_+$. Given a link $K$ with link diagram $D$ and orientation $o$, proceed as follows.  Fix a checkerboard coloring of the complement of $D$ and let $D_o$ be the orientation preserving resolution of $D$. This is the resolution obtained by solving all crossings in such a way that the orientation of every edge is preserved. Label each circle of $D_o$ as follows: if the exterior of the circle (wrt. its orientation) is white, we label the circle with $a$; otherwise, we label it with $b$. Let $\mathfrak{s}_o$ denote the  corresponding chain. Then, $\{[\mathfrak{s}_o]\}_o$ is a set of generators for Lee homology, called \emph{canonical generators}.

\section{Functoriality}

\textbf{Aim.} Given a cobordism $S\colon L_0\to L_1$, assign a map $$\varphi_S\colon H_{Lee}(L_0)\to H_{Lee}(L_1)$$ so that $$\varphi_{S_2\circ S_1}=\pm\varphi_{S_2}\circ\varphi_{S_1}.$$

To achieve this, we fix an orientation $O_S$ on $S$, and orientations $o, o_1$ on $L_0, L_1$. Any surface $S$ can be decomposed into elementary cobordisms (cylinders, pants, cups and caps).
At the chain complex level, each elementary cobordism induces a map $$\begin{array}{cccc}
\varphi \colon &  C_{Lee}(L_0) & \to & C_{Lee}(L_1)  \\
 &  v  & \mapsto & \mathcal{A}(S)(v).
\end{array}$$

\begin{prop}
Let $S: L_0 \to L_1$ be an orientable cobordism with no closed components, and let $o$ be an orientation of $L_0$. On homology, $$\varphi_S([\mathfrak{s}_o])=\sum_{o_1} a_{o_1}[\mathfrak{s}_{o_1}],$$ where the sum runs over orientations $o_1$ of $L_1$ such that $o$ and $o_1$ extend to an orientation of $S$, using the incoming and outgoing boundary conventions. Each coefficient in this sum is nonzero; if there is no compatible orientation, the image is zero.
\end{prop}

\begin{proof}[Proof (sketch)] We proceed by induction on the number of elementary cobordisms in the decomposition of $S$. For instance, for the cup and cap, we have: 
\begin{itemize}
    \item if $S=\text{cup}$, then $$\varphi_S(\mathfrak{s}_o)=\mathfrak{s}_{o}\otimes\eta(1)=\mathfrak{s}_o\otimes\frac{1}{2}(a-b),$$ so we get a linear combination with non-zero coefficients of the chains $\mathfrak{s}_o\otimes a$ and $\mathfrak{s}_o\otimes b$ obtained from $\mathfrak{s}_o$ by adding a new circle coloured by either $a$ or $b$.
    \item if $S=\text{cap}$, then $\varphi_S$ consists in removing the circle killed by $S$ and applying $\varepsilon$ to its label ($a$ or $b$). Since $\varepsilon(a)=\varepsilon(b)=1$, we obtain $$\varphi_S(\mathfrak{s}_o)=\mathfrak{s'_o},$$ where $\mathfrak{s}'_o$ is 
    obtained from $\mathfrak{s}_o$ by removing  the circle annihilated by the cap.
\end{itemize}
Now, if $S=S_2\circ S_1$, we have $$\varphi_S(\mathfrak{s}_o) = \varphi_{S_2} \left( \varphi_{S_1} (\mathfrak{s}_o) \right) = \varphi_{S_2} \left( \sum_{o_1} a_{o_1} \mathfrak{s}_{o_1} \right) = \sum_{o_1, o_1'} a_{o_1} b_{o_1'} \mathfrak{s}_{o_1'}.$$
For saddle moves, multiplication and comultiplication in the $a,b$ basis retain precisely the compatible orientation assignments. Checking the coefficients through these moves is necessary to rule out cancellation; the detailed induction is given in the proof of \cite[Proposition~4.1]{rasmussen2010khovanov}.
\end{proof}

\begin{corollary}
    Let $K_0$ and $K_1$ be two knots and $S\colon K_0\to K_1$ be a connected oriented cobordism between them. Then, we have an isomorphism $$\begin{array}{cccc}
        \varphi_S & H_{Lee}(K_0) & \to & H_{Lee}(K_1) \\ & \{\mathfrak{s}_o,\mathfrak{s}_{o'}\} & \mapsto & \{k_1\mathfrak{s}_{o_1}, k_2\mathfrak{s}_{o'_1}\},
    \end{array}$$
    where $k_1$ and $k_2$ are non-zero constants.
\end{corollary}

\section{The Rasmussen invariant}

Recall our filtered chain complex. We have a sequence of subcomplexes based on the $q$-grading:
$$ 0 = F^p C_{Lee} \subseteq F^{p-1} C_{Lee} \subseteq \dots \subseteq F^q C_{Lee} = C_{Lee}.$$ We say that an element $x \in C_{Lee}$ has \emph{grading} $i$ if
$$ x \in F^i C_{Lee} \quad \text{and} \quad x \notin F^{i+1} C_{Lee}. $$ Then filtration on the chain complex naturally induces a filtration 
$$ 0 = F^p H_{Lee} \subseteq F^{p-1} H_{Lee} \subseteq \dots \subseteq F^q H_{Lee} = H_{Lee}. $$ on the Lee homology. Namely, a class $x \in F^i H_{Lee}$ if and only if it has a representative cycle in $F^i C_{Lee}$. Using this, we extend the grading to the homology by setting $s(x) = i$ if and only if
$$ x \in F^i H_{Lee} \quad \text{and} \quad x \notin F^{i+1} H_{Lee}.$$

For a knot $K$, we know that $H_{Lee}(K)$ is a 2-dimensional vector space. We look at the extreme values of this $s$-grading across all non-zero homology classes:
\begin{align*}
    s_{min}(K) &= \min \{ s(x) : 0 \neq x \in H_{Lee}(K) \}, \\
    s_{max}(K) &= \max \{ s(x) : 0 \neq x \in H_{Lee}(K) \}.
\end{align*}

\noindent \textbf{Goal:} 
For any knot $K$, the values $s_{min}(K)$ and $s_{max}(K)$ differ by exactly 2. We define the \emph{Rasmussen invariant} $s(K)$ as the integer exactly between them:
$$ s(K) = s_{min}(K) + 1 = s_{max}(K) - 1.$$

Because the Lee differential has components of quantum degree 0 and 4, the Lee chain complex splits into a direct sum of two independent subcomplexes:

\begin{lemma}
We have a decomposition
$$ C_{Lee}(K) \cong C_{Lee}^o(K) \oplus C_{Lee}^e(K),$$
where $C_{Lee}^o(K)=\langle v : q(v) \equiv 3 \pmod 4 \rangle$ and $C_{Lee}^e(K)=\langle v : q(v) \equiv 1 \pmod 4 \rangle$.
\end{lemma}

When we look at the canonical generators $\mathfrak{s}_o$ and $\mathfrak{s}_{o'}$,
\begin{itemize}
    \item the sum $\mathfrak{s}_o + \mathfrak{s}_{o'}$ is contained entirely within one summand;
    \item the difference $\mathfrak{s}_o - \mathfrak{s}_{o'}$ is contained entirely within the other summand.
\end{itemize}

\begin{corollary}
The $s$-grading of both canonical classes is exactly the minimum $s$-grading of the knot:
$$ s([\mathfrak{s}_o]) = s([\mathfrak{s}_{o'}]) = s_{min}(K).$$
\end{corollary}

\begin{corollary}
$$ s_{max}(K) > s_{min}(K).$$
\end{corollary}

\begin{lemma}
Let $K_1, K_2$ be oriented knots. There is a short exact sequence in Lee homology induced by the standard saddle cobordisms connecting and disconnecting the knots:
$$ 0 \to H_{Lee}(K_1 \# K_2) \xrightarrow{p_*} H_{Lee}(K_1) \otimes H_{Lee}(K_2) \xrightarrow{\partial} H_{Lee}(K_1 \# K_2^r) \to 0 $$
where $K_1 \# K_2^r$ denotes the connected sum where the orientation of $K_2$ is reversed. The induced maps $p_*$ and $\partial$ have a filtered degree of $-1$.
\end{lemma}

\begin{proof}[Proof (sketch)]
The sequence arises from the short exact sequence of the underlying chain complexes. By resolving the crossing of the connecting band between $K_1$ and $K_2$, we obtain:
$$ 0 \to C_{Lee}(K_1 \# K_2^r)\{2\} \xrightarrow{i} C_{Lee}(K_1 \sqcup K_2) \xrightarrow{p} C_{Lee}(K_1 \# K_2)\{1\} \to 0 $$
where $i$ and $p$ are the maps induced by the saddle cobordisms, and $\{ \cdot \}$ denotes a quantum grading shift. Taking homology yields the result.
\end{proof}

\begin{prop}
For any knot $K$, $s_{max}(K) = s_{min}(K) + 2$.
\end{prop}

\begin{proof}
Taking $K_1 = K$ and $K_2 = \text{unknot}$ we obtain the following exact sequence:
\[ 0 \to H_{Lee}(K) \xrightarrow{p_*} H_{Lee}(K) \otimes H_{Lee}(\text{unknot}) \xrightarrow{\partial} H_{Lee}(K) \to 0. \] Let the canonical states of $K$ be $\mathfrak{s}_a$ and $\mathfrak{s}_b$. By the mod 4 splitting, one of their combinations realizes the maximum grading; assume $s(\mathfrak{s}_a - \mathfrak{s}_b) = s_{max}(K)$.

The unknot has canonical generators $a$ and $b$ with $s(a) = -1$. Due to the additivity of the filtration under the tensor product, we have:
$$ s((\mathfrak{s}_a - \mathfrak{s}_b) \otimes a) = s(\mathfrak{s}_a - \mathfrak{s}_b) + s(a) = s_{max}(K) - 1. $$

The boundary map $\partial$ acts via a saddle cobordism that merges the components, corresponding to the multiplication map $m$. Evaluating this map yields:
\[ \partial((\mathfrak{s}_a - \mathfrak{s}_b) \otimes a) = m(\mathfrak{s}_a \otimes a) - m(\mathfrak{s}_b \otimes a) = 2\mathfrak{s}_a - 0 = 2\mathfrak{s}_a \]
Since $\partial$ has a filtered degree of $-1$, the grading satisfies the inequality $s(x) \le s(\partial x) + 1$. Substituting our states:
$$ s_{max}(K) - 1 \le s(2\mathfrak{s}_a) + 1 = s_{min}(K) + 1 \implies s_{max}(K) - s_{min}(K) \le 2. $$
Since the difference must be a positive integer and congruent to $2 \pmod 4$, it is forced that $s_{max}(K) - s_{min}(K) = 2$.
\end{proof}

\begin{definition}
The Rasmussen $s$-invariant of a knot $K$ is the integer defined by
$$s(K)\coloneqq s_{min}(K) + 1 = s_{max}(K) - 1$$
\end{definition}

\begin{prop}
    For every knot $K$, $s(-K)=-s(K)$, where $-K$ denotes the mirror of $K$.
\end{prop}

\begin{theorem}
    For every knot $K$, $$|s(K)|\leq 2g_\ast(K)$$
\end{theorem}

\begin{proof}[Proof (sketch)]
Let $S: K \to U$ be a connected oriented cobordism of genus $g$, where $U$ is the unknot. Its induced map is an isomorphism of filtration degree $-2g$. Choose $0\neq x\in H_{Lee}(K)$ with $s(x)=s_{max}(K)=s(K)+1$. Since $s_{max}(U)=1$, we have $$s(K)+1-2g\leq s(\varphi_S(x))\leq 1,$$ so $s(K)\leq 2g$. Applying the same argument to the mirror knot and using $s(-K)=-s(K)$ gives $|s(K)|\leq 2g$. Minimize over such cobordisms to obtain the slice genus bound.
\end{proof}

\begin{theorem}
    If $K$ is a positive knot, then $$s(K)=2g_\ast(K)=2g(K).$$
\end{theorem}

\begin{proof}[Proof (sketch)]
First, we expand the canonical state $\mathfrak{s}_o$ in terms of the standard basis elements $v_+$ and $v_-$. For a diagram with $n$ crossings and $k$ circles, the quantum grading evaluates to
$$ q(\mathfrak{s}_o) = n - k,$$
This determines the $s$-invariant of the knot to be $$ s(K) = 1 + n - k.$$ The Seifert resolution yields a surface $S$ whose Euler characteristic is
$$ \chi_S = k - n. $$ Since the standard genus $g(K)$ is bounded by the genus of this specific surface $S$, we have
$$ 2g(K) \leq 2g(S) = s(K) \le 2g_*(K).$$
\end{proof}

%% file: talks/2-1/2-1.tex
\def\centerarc[#1](#2)(#3:#4:#5);%
{
	\draw[#1]([shift=(#3:#5)]#2) arc (#3:#4:#5);
}

\textit{Talk by Alexis Guérin, notes by Tyler Franke.}
\bigskip

\section{The goal}

For functoriality of Khovanov--Rozansky homology out of the category of link cobordisms in $S^3$, we require the composition
\begin{equation}
	\begin{gathered}
		\begin{tikzpicture}
			\draw (-0.3,-0.3) -- (-0.3,0.3) -- (0.3,0.3) -- (0.3,-0.3) -- (-0.3,-0.3);
			\node at (0,0) {$T$};
			\centerarc[](0.5,0.3)(0:180:0.5);
			\centerarc[](0.5,-0.3)(180:360:0.5);
			\draw[->] (1,0.3) -- (1,0);
			\draw (1,0.3) -- (1,-0.3);
		\end{tikzpicture}
	\end{gathered}
	\xrightarrow{R1}
	\begin{gathered}
		\begin{tikzpicture}
			\draw (-0.3,-0.3) -- (-0.3,0.3) -- (0.3,0.3) -- (0.3,-0.3) -- (-0.3,-0.3);
			\node at (0,0) {$T$};
			\draw (0,0.3) -- (0,0.9);
			\centerarc[](-0.15,0.9)(0:270:0.15);
			\draw (-0.15,0.75) -- (-0.10,0.75);
			\draw (0.1,0.75) -- (0.85,0.75);
			\centerarc[](0.85,0.6)(0:90:0.15);
			\draw (1,0.6) -- (1,0);
			\centerarc[](0.5,-0.3)(180:360:0.5);
			\draw[->] (1,0.3) -- (1,0);
			\draw (1,0.3) -- (1,-0.3);
		\end{tikzpicture}
	\end{gathered}
	\xrightarrow{R2\,,R3}
	\begin{gathered}
		\begin{tikzpicture}
			\draw (-0.3,-0.3) -- (-0.3,0.3) -- (0.3,0.3) -- (0.3,-0.3) -- (-0.3,-0.3);
			\node at (0,0) {$T$};
			\draw (-1,0.3) -- (-1,0);
			\centerarc[](-0.5,0.3)(0:180:0.5);
			\draw[->] (-1,0.3) -- (-1,0);
			\draw (-1,0.3) -- (-1,-0.6);
			
			\draw (0,-0.3) -- (0,-0.9);
			\centerarc[](0.15,-0.9)(180:450:0.15);
			\draw (0.15,-0.75) -- (0.10,-0.75);
			\draw (-0.1,-0.75) -- (-0.85,-0.75);
			\centerarc[](-0.85,-0.6)(180:270:0.15);
		\end{tikzpicture}
	\end{gathered}
	\xrightarrow{R1_-^{-1}}
	\begin{gathered}
		\begin{tikzpicture}
			\draw (-0.3,-0.3) -- (-0.3,0.3) -- (0.3,0.3) -- (0.3,-0.3) -- (-0.3,-0.3);
			\node at (0,0) {$T$};
			\centerarc[](-0.5,0.3)(0:180:0.5);
			\centerarc[](-0.5,-0.3)(180:360:0.5);
			\draw[->] (-1,0.3) -- (-1,0);
			\draw (-1,0.3) -- (-1,-0.3);
		\end{tikzpicture}
	\end{gathered}
	\xrightarrow{R1_+}
	\begin{gathered}
		\begin{tikzpicture}
			\draw (-0.3,-0.3) -- (-0.3,0.3) -- (0.3,0.3) -- (0.3,-0.3) -- (-0.3,-0.3);
			\node at (0,0) {$T$};
			\draw (-1,0.3) -- (-1,0);
			\centerarc[](-0.5,0.3)(0:180:0.5);
			\draw[->] (-1,0.3) -- (-1,0);
			\draw (-1,0.3) -- (-1,-0.6);
			
			\draw (0,-0.3) -- (0,-0.65);
			\draw (0,-0.85) -- (0,-0.9);
			\centerarc[](0.15,-0.9)(180:450:0.15);
			\draw (0.15,-0.75) -- (-0.85,-0.75);
			\centerarc[](-0.85,-0.6)(180:270:0.15);
		\end{tikzpicture}
	\end{gathered}
	\xrightarrow{R2\,,R3}
	\begin{gathered}
		\begin{tikzpicture}
			\draw (-0.3,-0.3) -- (-0.3,0.3) -- (0.3,0.3) -- (0.3,-0.3) -- (-0.3,-0.3);
			\node at (0,0) {$T$};
			\draw (0,0.3) -- (0,0.65);
			\draw (0,0.85) -- (0,0.9);
			\centerarc[](-0.15,0.9)(0:270:0.15);
			\draw (-0.15,0.75) -- (0.85,0.75);
			\centerarc[](0.85,0.6)(0:90:0.15);
			\draw (1,0.6) -- (1,0);
			\centerarc[](0.5,-0.3)(180:360:0.5);
			\draw[->] (1,0.3) -- (1,0);
			\draw (1,0.3) -- (1,-0.3);
		\end{tikzpicture}
	\end{gathered}
	\xrightarrow{R1_+^{-1}}
	\begin{gathered}
		\begin{tikzpicture}
			\draw (-0.3,-0.3) -- (-0.3,0.3) -- (0.3,0.3) -- (0.3,-0.3) -- (-0.3,-0.3);
			\node at (0,0) {$T$};
			\centerarc[](0.5,0.3)(0:180:0.5);
			\centerarc[](0.5,-0.3)(180:360:0.5);
			\draw[->] (1,0.3) -- (1,0);
			\draw (1,0.3) -- (1,-0.3);
		\end{tikzpicture}
	\end{gathered}
\end{equation}
to induce the identity. This composition is called the \emph{sweep-around move}, and denoted $\mathsf{sw}_T$ for a given tangle $T$. The aim of this section is then to prove the following theorem. 
\begin{theorem}{\cite[Thm.\, 1.1]{MWW22}}\label{Thm:sweep-around}
	For any $1-1$ tangle $T$, the sweep-around move $\mathsf{sw}_T$ induces the identity on the level of link homology. In other words, $\llbracket\mathsf{sw}_T\rrbracket = \llbracket\mathsf{id}_T\rrbracket$ as chain maps.
\end{theorem}
Throughout, we work with the $\mathfrak{gl}_2$ version of Khovanov homology, defined by the skein relations of Figure~\ref{Oriented skein relations}, together with the chain maps associated with each elementary move. 

All proofs in this section are proof sketches, aimed at delivering the diagrams and intuition which equip the reader with the know-how to understand the computations of \cite{MWW22}.

\section{Simplifications}

To prove Theorem\,\ref{Thm:sweep-around} we will first establish that it is sufficient to prove it for tangles known as \emph{almost braid closures}.  We will then decompose the move into two moves $\mathsf{sw}_\pm$, such that $\mathsf{sw}_T = (\mathsf{sw}_-)^{-1}\circ\mathsf{sw}_+$. We now show that $\llbracket\mathsf{sw}_-\rrbracket = \llbracket\mathsf{sw}_+\rrbracket$ as chain maps.

First we note the following extension of Alexander's Theorem to 1-1 tangles.
\begin{lemma}
	Every 1-1 tangle can be isotoped in $\mathbb{R}^3$ to an almost braid closure.
	\begin{equation}
		\begin{gathered}
			\begin{tikzpicture}
				\draw (0,0) circle (0.4);
				\node at (0,0) {$T$};
				\draw (0,0.4) -- (0,1.3);
				\draw (0,-1.3) -- (0,-0.4);
				\draw[->] (0,0.4) -- (0,0.85);
				\draw[->] (0,-1.3) -- (0,-0.85);
			\end{tikzpicture}
		\end{gathered}
		\sim
		\begin{gathered}
			\begin{tikzpicture}
				\draw (-0.6,-0.4) -- (-0.6,0.4) -- (0.6,0.4) -- (0.6,-0.4) -- (-0.6,-0.4);
				\node at (0,0) {$\beta$};
				\centerarc[](0.8,0.4)(0:180:0.3);
				\centerarc[](0.8,-0.4)(180:360:0.3);
				\draw[->] (1.1,0.4) -- (1.1,0);
				\draw (1.1,0.4) -- (1.1,-0.4);
				\node at (1.35,0) {$...$};
				\centerarc[](0.8,0.4)(0:180:0.8);
				\centerarc[](0.8,-0.4)(180:360:0.8);
				\draw[->] (1.6,0.4) -- (1.6,0);
				\draw (1.6,0.4) -- (1.6,-0.4);
				\draw (-0.3,0.4) -- (-0.3,1.3);
				\draw (-0.3,-1.3) -- (-0.3,-0.4);
				\draw[->] (-0.3,0.4) -- (-0.3,0.85);
				\draw[->] (-0.3,-1.3) -- (-0.3,-0.85);
			\end{tikzpicture}
		\end{gathered}
	\end{equation}
\end{lemma}
Using this fact, we arrive at the following Proposition.
\begin{lemma}{\cite[Prop.\,3.2]{MWW22}}
	It is enough to prove the sweep-around move for almost braid closures.
\end{lemma}
\begin{proof}
	Assume that the sweep-around move induces the identity on almost braid closures. Let $T$ be a 1-1 tangle and $\phi:T\to T^\prime$ an isotopy to an almost braid closure $T^\prime$. The map $\phi$ induces an isomorphism of chain complexes $\llbracket\phi\rrbracket:\llbracket T\rrbracket\to\llbracket T^\prime\rrbracket$. Thus
	\begin{equation}
		\llbracket\mathsf{sw}_T\rrbracket = \llbracket\phi\rrbracket^{-1}\llbracket\mathsf{sw}_{T^\prime}\rrbracket\llbracket\phi\rrbracket = \llbracket\phi\rrbracket^{-1}\llbracket\mathsf{id}_{T^\prime}\rrbracket\llbracket\phi\rrbracket = \llbracket\mathsf{id}_T\rrbracket \;.
	\end{equation}
\end{proof}

We now move on to decomposing the move. Fix an almost closure $T$ of a braid word $\beta\in B_n$, and consider the two movies between the right-hand closure $L$ and left-hand closure $L^\prime$.
\begin{align*}
	\mathsf{sw}_{\pm} =
	\begin{gathered}
		\begin{tikzpicture}
			\draw (-0.6,-0.4) -- (-0.6,0.4) -- (0.6,0.4) -- (0.6,-0.4) -- (-0.6,-0.4);
			\node at (0,0) {$\beta$};
			\centerarc[](0.8,0.4)(0:180:0.3);
			\centerarc[](0.8,-0.4)(180:360:0.3);
			\draw[->] (1.1,0.4) -- (1.1,0);
			\draw (1.1,0.4) -- (1.1,-0.4);
			\node at (1.35,0) {$...$};
			\centerarc[](0.8,0.4)(0:180:0.8);
			\centerarc[](0.8,-0.4)(180:360:0.8);
			\draw[->] (1.6,0.4) -- (1.6,0);
			\draw (1.6,0.4) -- (1.6,-0.4);
			\centerarc[](1,0.4)(0:180:1.3);
			\centerarc[](1,-0.4)(180:360:1.3);
			\draw[->] (2.3,0.4) -- (2.3,0);
			\draw (2.3,0.4) -- (2.3,-0.4);
		\end{tikzpicture}
	\end{gathered}
	&\xrightarrow{R1_\pm} 
	\begin{gathered}
		\begin{tikzpicture}
			\draw (-0.6,-0.4) -- (-0.6,0.4) -- (0.6,0.4) -- (0.6,-0.4) -- (-0.6,-0.4);
			\node at (0,0) {$\beta$};
			\centerarc[](0.8,0.4)(0:180:0.3);
			\centerarc[](0.8,-0.4)(180:360:0.3);
			\draw[->] (1.1,0.4) -- (1.1,0);
			\draw (1.1,0.4) -- (1.1,-0.4);
			\node at (1.35,0) {$...$};
			\centerarc[](0.8,0.4)(0:180:0.8);
			\centerarc[](0.8,-0.4)(180:360:0.8);
			\draw[->] (1.6,0.4) -- (1.6,0);
			\draw (1.6,0.4) -- (1.6,-0.4);
			\draw (-0.3,0.4) -- (-0.3,1.5);
			\centerarc[](-0.5,1.5)(0:270:0.2);
			\draw (-0.5,1.3) -- (2,1.3);
			\centerarc[](1,-0.4)(180:360:1.3);
			\draw[->] (2.3,0.4) -- (2.3,0);
			\draw (2.3,1) -- (2.3,-0.4);
			\centerarc[](2,1)(0:90:0.3);
		\end{tikzpicture}
	\end{gathered}
	\xrightarrow{n\times R2_{\pm}}
	\begin{gathered}
		\begin{tikzpicture}
			\draw (-0.6,-0.4) -- (-0.6,0.4) -- (0.6,0.4) -- (0.6,-0.4) -- (-0.6,-0.4);
			\node at (0,0) {$\beta$};
			\centerarc[](0.8,0.4)(0:180:0.3);
			\centerarc[](0.8,-0.4)(180:360:0.3);
			\draw[->] (1.1,0.4) -- (1.1,0);
			\draw (1.1,0.4) -- (1.1,-0.4);
			\node at (1.35,0) {$...$};
			\centerarc[](0.8,0.4)(0:180:0.8);
			\centerarc[](0.8,-0.4)(180:360:0.8);
			\draw[->] (1.6,0.4) -- (1.6,0);
			\draw (1.6,0.4) -- (1.6,-0.4);
			\draw (-0.3,0.4) -- (-0.3,0.8);
			\centerarc[](-0.5,0.8)(0:270:0.2);
			\draw (-0.5,0.6) -- (2,0.6);
			\centerarc[](1,-0.4)(180:360:1.3);
			\draw[->] (2.3,0.4) -- (2.3,0);
			\draw (2.3,0.3) -- (2.3,-0.4);
			\centerarc[](2,0.3)(0:90:0.3);
		\end{tikzpicture}
	\end{gathered}
	\xrightarrow{R3_\pm} \ldots  \\ \xrightarrow{R3_\pm}
	\begin{gathered}
		\begin{tikzpicture}
			\draw (-0.6,-0.4) -- (-0.6,0.4) -- (0.6,0.4) -- (0.6,-0.4) -- (-0.6,-0.4);
			\node at (0,0) {$\beta$};
			\centerarc[](0.8,0.4)(0:180:0.3);
			\centerarc[](0.8,-0.4)(180:360:0.3);
			\draw[->] (1.1,0.4) -- (1.1,0);
			\draw (1.1,0.4) -- (1.1,-0.4);
			\node at (1.35,0) {$...$};
			\centerarc[](0.8,0.4)(0:180:0.8);
			\centerarc[](0.8,-0.4)(180:360:0.8);
			\draw[->] (1.6,0.4) -- (1.6,0);
			\draw (1.6,0.4) -- (1.6,-0.4);
			\centerarc[](-0.6,0.4)(0:180:0.3);
			\draw (-0.9,0.4) -- (-0.9,-0.4);
			\draw (-0.6,-0.6) -- (1.8,-0.6);
			\centerarc[](-0.6,-0.3)(180:270:0.3);
			\centerarc[](1.8,-1)(270:450:0.4);
			\centerarc[](0.1,-1)(180:270:0.4);
			\draw (0.1,-1.4) -- (1.8,-1.4);
			\draw[->](1.8,-1.4) -- (0.85,-1.4);
			\draw (-0.3,-1) -- (-0.3,-0.4);
		\end{tikzpicture}
	\end{gathered} 
	&\xrightarrow{n\times R2_\pm^{-1}} 
    \begin{gathered}
		\begin{tikzpicture}
			\draw (-0.6,-0.4) -- (-0.6,0.4) -- (0.6,0.4) -- (0.6,-0.4) -- (-0.6,-0.4);
			\node at (0,0) {$\beta$};
			\centerarc[](0.8,0.4)(0:180:0.3);
			\centerarc[](0.8,-0.4)(180:360:0.3);
			\draw[->] (1.1,0.4) -- (1.1,0);
			\draw (1.1,0.4) -- (1.1,-0.4);
			\node at (1.35,0) {$...$};
			\centerarc[](0.8,0.4)(0:180:0.8);
			\centerarc[](0.8,-0.4)(180:360:0.8);
			\draw[->] (1.6,0.4) -- (1.6,0);
			\draw (1.6,0.4) -- (1.6,-0.4);
			\centerarc[](-0.6,0.4)(0:180:0.3);
			\draw (-0.9,0.4) -- (-0.9,-0.6);
			\draw[->] (-0.9,0.4) -- (-0.9,0);
			\centerarc[](-0.1,-1.1)(180:450:0.2);
			\draw (-0.3,-1.1) -- (-0.3,-0.4);
			\draw (-0.1,-0.9) -- (-0.6,-0.9);
			\centerarc[](-0.6,-0.6)(180:270:0.3);
		\end{tikzpicture}
	\end{gathered}
	\xrightarrow{R1_\pm^{-1}}
	\begin{gathered}
		\begin{tikzpicture}
			\draw (-0.6,-0.4) -- (-0.6,0.4) -- (0.6,0.4) -- (0.6,-0.4) -- (-0.6,-0.4);
			\node at (0,0) {$\beta$};
			\centerarc[](0.8,0.4)(0:180:0.3);
			\centerarc[](0.8,-0.4)(180:360:0.3);
			\draw[->] (1.1,0.4) -- (1.1,0);
			\draw (1.1,0.4) -- (1.1,-0.4);
			\node at (1.35,0) {$...$};
			\centerarc[](0.8,0.4)(0:180:0.8);
			\centerarc[](0.8,-0.4)(180:360:0.8);
			\draw[->] (1.6,0.4) -- (1.6,0);
			\draw (1.6,0.4) -- (1.6,-0.4);
			\centerarc[](-0.6,0.4)(0:180:0.3);
			\draw (-0.9,0.4) -- (-0.9,-0.4);
			\draw[->] (-0.9,0.4) -- (-0.9,0);
			\centerarc[](-0.6,-0.4)(180:360:0.3);
		\end{tikzpicture}
	\end{gathered}
\end{align*}
Here we define two moves, $\mathsf{sw}_+$ and $\mathsf{sw}_-$, obtained by using only $+$ Reidemeister moves (resp. only $-$ Reidemeister moves). In other words, $\mathsf{sw}_+$ can be written as
\[  \mathsf{sw}_+ = R1_+^{-1} \circ R2_+^{-1} \circ R3_+ \circ \cdots \circ R3_+ \circ R2_+ \circ R1_+,\]
and similarly for $\mathsf{sw}_-$.
\begin{lemma}
	The sweep-around move can be decomposed as
	\begin{equation}
		\mathsf{sw}_T = (\mathsf{sw}_-)^{-1}\circ\mathsf{sw}_+ \;.
	\end{equation}
\end{lemma}

\section{Proof of the main theorem}
We are ready to prove Theorem \ref{Thm:sweep-around}, which follows directly from the following:
\begin{theorem}
    \label{thm:sw_simp}
	For every almost braid closure diagram $T$, we have the following identity: 
    \[\mathsf{sw_-}=\mathsf{sw_+}.\]
\end{theorem}
The remainder of this section is devoted to outlining how part of this theorem is proven. The proof strategy can then be applied to the other parts. See \cite[Sec.\,3]{MWW22} for the full proof.

We will be considering the first Reidemeister I chain maps, resulting in the links
\[
\begin{gathered}
	\begin{tikzpicture}
		\draw (-0.6,-0.4) -- (-0.6,0.4) -- (0.6,0.4) -- (0.6,-0.4) -- (-0.6,-0.4);
		\node at (0,0) {$\beta$};
		\centerarc[](0.8,0.4)(0:180:0.3);
		\centerarc[](0.8,-0.4)(180:360:0.3);
		\draw[->] (1.1,0.4) -- (1.1,0);
		\draw (1.1,0.4) -- (1.1,-0.4);
		\node at (1.35,0) {$...$};
		\centerarc[](0.8,0.4)(0:180:0.8);
		\centerarc[](0.8,-0.4)(180:360:0.8);
		\draw[->] (1.6,0.4) -- (1.6,0);
		\draw (1.6,0.4) -- (1.6,-0.4);
		\draw[orange] (-0.3,0.4) -- (-0.3,0.8);
		\centerarc[orange](-0.5,0.8)(0:270:0.2);
		\draw[orange] (-0.5,0.6) -- (2,0.6);
		\centerarc[orange](1,-0.4)(180:360:1.3);
		\draw[orange,->] (2.3,0.4) -- (2.3,0);
		\draw[orange] (2.3,0.3) -- (2.3,-0.4);
		\centerarc[orange](2,0.3)(0:90:0.3);
	\end{tikzpicture}
\end{gathered}
\]
There are two types of crossings in this link; those which create \emph{external} components upon resolutions and others which remain internal:
\[
\text{Internal:}\quad \begin{gathered}
	\begin{tikzpicture}
		\draw[orange] (0,0) -- (1,1);
		\draw (1,0) -- (0,1);
	\end{tikzpicture}
\end{gathered}
\;, \quad\begin{gathered}
	\begin{tikzpicture}
		\draw (0,0) -- (1,1);
		\draw[orange] (1,0) -- (0,1);
	\end{tikzpicture}
\end{gathered}
\quad\quad
\text{External:}\quad\begin{gathered}
	\begin{tikzpicture}
		\draw[orange] (0,0) -- (1,1);
		\draw[orange] (1,0) -- (0,1);
	\end{tikzpicture}
\end{gathered}
\]
The total homological grading $hgr(W)$ of a resolution $W$ will split into a sum over the total grading of internal crossings $hgr_{int}(W)$ and external crossings $hgr_{ext}$. For example, consider
\[ 
L_-^1 :=
\begin{gathered}
	\begin{tikzpicture}[scale=4]
		\centerarc[orange](-0.2,0)(180:360:0.3);
		\draw plot [smooth, tension=0.3] coordinates {(-0.5,0) (-0.5,0.1) (-0.3,0.3) (-0.3,0.5)};
		\draw plot [smooth, tension=0.3] coordinates {(-0.5,0.4) (-0.5,0.3) (-0.45,0.25)};
		\draw[<-] plot [smooth, tension=0.3] coordinates {(-0.35,0.15) (-0.3,0.1) (-0.3,0)};
		\centerarc[](-0.2,0)(180:360:0.1);
		\centerarc[](-0.2,0.5)(0:180:0.1);
		\draw (-0.1,0.5) -- (-0.1,0);
		\draw[orange] (-0.5,0.4) -- (-0.5,0.5);
		\centerarc[orange](-0.55,0.5)(0:270:0.05);
		\draw[orange] (-0.45,0.45) -- (-0.35,0.45);
		\draw[orange] (-0.25,0.45) -- (-0.15,0.45);
		\centerarc[orange](0.025,0.375)(0:90:0.075);
		\draw[orange] (-0.05,0.45) -- (0.025,0.45);
		\draw[orange] (0.1,0.375) -- (0.1,0);
	\end{tikzpicture}
\end{gathered}
\]
Upon resolving, we obtain
\[
W = \begin{gathered}
	\begin{tikzpicture}[scale=4]
		\centerarc[](-0.2,0)(180:360:0.3);
		\centerarc[](-0.2,0)(180:360:0.1);
		\centerarc[](-0.2,0.5)(0:180:0.1);
		\centerarc[](-0.55,0.5)(0:360:0.05);
		\centerarc[](-0.4,0)(0:180:0.1);
		\draw (-0.42,0.095) -- (-0.42,0.2);
		\draw (-0.38,0.095) -- (-0.38,0.2);
		\node at (-0.3,0.15) {$-1$};
		\centerarc[](-0.4,0.3)(180:360:0.1);
		\centerarc[](-0.2,0.3)(0:180:0.1);
		\draw (-0.1,0.3) -- (-0.1,0);
		\centerarc[](0.05,0.4)(0:90:0.05);
		\draw (0.1,0) -- (0.1,0.4);
		\centerarc[](-0.05,0.5)(180:270:0.05);
		\draw (-0.05,0.45) -- (0.05,0.45);
		\centerarc[](-0.35,0.5)(270:360:0.05);
		\centerarc[](-0.45,0.4)(90:180:0.05);
		\draw (-0.5,0.4) -- (-0.5,0.3);
		\draw (-0.45,0.45) -- (-0.35,0.45);
		\node at (-0.1,0.4) {$0$};
		\node at (-0.35,0.5) {$0$};
		\node at (-0.1,0.4) {$0$};
		\node at (-0.45,0.5) {$0$};
	\end{tikzpicture}
\end{gathered}
\]
The internal and external gradings are $hgr_{int}(W) = -1$ and $hgr_{ext}(W) = 0+0+0$, respectively.

\begin{lemma}\cite[Lem.\,3.8]{MWW22}
	The Reidemeister I chain maps preserve the internal and external homological degrees individually. Moreover, their only non-zero components are in external homological grading zero.
\end{lemma}
\begin{proof}
	Let us look at the chain map for the external crossing:
	\[
	\begin{tikzcd}
		\left \llbracket \hspace{.2cm} \begin{gathered}
			\begin{tikzpicture}[scale = 4]
				\draw[orange] plot [smooth, tension=0.3] coordinates {(0,0) (0,0.05) (0.1,0.15) (0.1,0.2)};
				\draw[orange] plot [smooth, tension=0.3] coordinates {(0.1,-0.2) (0.1,0) (0.1,0.05) (0.075,0.075)};
				\draw[orange] plot [smooth, tension=0.3] coordinates {(0.025,0.125) (0,0.15) (0,0.2)};
				\centerarc[orange](-0.1,0)(180:360:0.1);
				\centerarc[orange](-0.1,0.2)(0:180:0.1);
				\draw[orange, ->] (0.1,0.2) -- (0.1,0.4);
				\draw[orange] (-0.2,0) -- (-0.2,0.2);
			\end{tikzpicture}
		\end{gathered} \hspace{.2cm} \right\rrbracket : \quad \begin{gathered}
		\begin{tikzpicture}[scale = 4]
			\centerarc[](-0.1,0)(180:360:0.1);
			\centerarc[](-0.1,0.2)(0:180:0.1);
			\draw[->] (0.1,0.2) -- (0.1,0.4);
			\draw (-0.2,0) -- (-0.2,0.2);
			\draw plot [smooth, tension=0.3] coordinates {(0,0) (0.04,0.05) (0.04,0.15) (0,0.2)};
			\draw plot [smooth, tension=0.3] coordinates {(0.1,-0.2) (0.1,0) (0.06,0.05) (0.06,0.15) (0.1,0.2)};
			\draw (0.04,0.05) -- (0.06,0.05);
			\draw (0.04,0.15) -- (0.06,0.15);
		\end{tikzpicture}
		\end{gathered} &&& \begin{gathered}
		\begin{tikzpicture}[scale = 4]
			\centerarc[](0,0)(0:360:0.1);
			\draw[->] (0.2,-0.2) -- (0.2,0.2);
		\end{tikzpicture}
		\end{gathered} \\ &&& \begin{gathered}\begin{tikzpicture}
			\draw (0,0) -- (0,1) -- (0.3,1.1) -- (0.3,0.1) -- (0,0);
			\draw (-0.8,0.8) ellipse (0.4cm and 0.1cm);
			\centerarc[](-0.8,0.8)(180:360:0.4);
			\end{tikzpicture}\end{gathered} \\
		\left \llbracket \hspace{.2cm} \begin{gathered}
			\begin{tikzpicture}[scale = 4]
				\draw[orange, ->] (0,0) -- (0,0.4);
			\end{tikzpicture}
		\end{gathered} \hspace{.2cm} \right \rrbracket  : \quad 
        \begin{gathered}
		\begin{tikzpicture}[scale=1]
			\node[]{$0$};
		\end{tikzpicture} 
		\end{gathered} &&& \quad 
        \begin{gathered}
		\begin{tikzpicture}[scale = 4]
			\draw[->] (0,0) -- (0,0.4);
		\end{tikzpicture}
		\end{gathered}
		\arrow[from=1-1, to=1-4]
		\arrow[from=3-1, to=3-4]
		\arrow[no head, from=3-4, to=2-4]
		\arrow[from=2-4, to=1-4]
	\end{tikzcd}
	\]
	The vertical arrow is the move $R1_+$. The bottom right and top right are in external degree zero, and these are the only non-zero components. The top left corner is in external degree $-1$.
\end{proof}

To lighten the notation, we drop the brackets $\llbracket \cdot \rrbracket$ in what follows.

\begin{lemma}\cite[Lem.\,3.9]{MWW22}
	In external homological grading zero, we have $R1_- = p\circ R1_+$ and $R1_+^{-1} = R1_-^{-1}\circ p^\prime$, where $p$ and $p^\prime$ are chain maps of decorated identity foams such that
	\begin{equation}
		R2_-^{-1}\circ R3_-\circ\cdots\circ R3_-\circ R2_- \circ p = p^\prime \circ R2_-^{-1}\circ R3_-\circ\cdots\circ R3_-\circ R2_- \;.
	\end{equation}
\end{lemma}

\begin{proof}[Sketch of proof]
	We will display the decomposition of $R1_-$, and refer to \cite[Lem.\,3.8]{MWW22} for the details. Looking at the external crossing again,
		\[
	\begin{tikzcd}
		\left \llbracket \hspace{.2cm}\begin{gathered}
			\begin{tikzpicture}[scale = 4]
				\draw[orange] plot [smooth, tension=0.3] coordinates {(0,0) (0,0.05) (0.025,0.075)};
				\draw[orange] plot [smooth, tension=0.3] coordinates {(0.05,0.1) (0.1,0.15) (0.1,0.2)};
				\draw[orange] plot [smooth, tension=0.3] coordinates {(0.1,-0.2) (0.1,0) (0,0.15) (0,0.2)};
				\centerarc[orange](-0.1,0)(180:360:0.1);
				\centerarc[orange](-0.1,0.2)(0:180:0.1);
				\draw[orange, ->] (0.1,0.2) -- (0.1,0.4);
				\draw[orange] (-0.2,0) -- (-0.2,0.2);
			\end{tikzpicture}
		\end{gathered}  \hspace{.2cm} \right \rrbracket :& \begin{gathered}
		\begin{tikzpicture}[scale = 4]
			\centerarc[](0,0)(0:360:0.1);
			\draw[->] (0.2,-0.2) -- (0.2,0.2);
		\end{tikzpicture}
		\end{gathered} &&& \begin{gathered}
		\begin{tikzpicture}[scale = 4]
			\centerarc[](-0.1,0)(180:360:0.1);
			\centerarc[](-0.1,0.2)(0:180:0.1);
			\draw[->] (0.1,0.2) -- (0.1,0.4);
			\draw (-0.2,0) -- (-0.2,0.2);
			\draw plot [smooth, tension=0.3] coordinates {(0,0) (0.04,0.05) (0.04,0.15) (0,0.2)};
			\draw plot [smooth, tension=0.3] coordinates {(0.1,-0.2) (0.1,0) (0.06,0.05) (0.06,0.15) (0.1,0.2)};
			\draw (0.04,0.05) -- (0.06,0.05);
			\draw (0.04,0.15) -- (0.06,0.15);
		\end{tikzpicture}
		\end{gathered} \\ & \begin{gathered}\begin{tikzpicture}
			\draw (0,0) -- (0,1) -- (0.3,1.1) -- (0.3,0.1) -- (0,0);
			\draw (-0.8,0.8) ellipse (0.4cm and 0.1cm);
			\centerarc[](-0.8,0.8)(180:360:0.4);
			\node at (-0.8,0.5) {$\bullet$};
			\end{tikzpicture}\end{gathered} + \begin{gathered}\begin{tikzpicture}
			\draw (0,0) -- (0,1) -- (0.3,1.1) -- (0.3,0.1) -- (0,0);
			\draw (-0.8,0.8) ellipse (0.4cm and 0.1cm);
			\centerarc[](-0.8,0.8)(180:360:0.4);
			\node at (0.15,0.5) {$\bullet$};
		\end{tikzpicture}\end{gathered} &&& \\
		\left \llbracket \hspace{.2cm} \begin{gathered}
			\begin{tikzpicture}[scale = 4]
				\draw[orange, ->] (0,0) -- (0,0.4);
			\end{tikzpicture}
		\end{gathered} \hspace{.2cm}\right \rrbracket : & \begin{gathered}
		\begin{tikzpicture}[scale = 4]
			\draw[->] (0,0) -- (0,0.4);
		\end{tikzpicture}
		\end{gathered} &&& \quad 
		\begin{gathered}
		\begin{tikzpicture}[]
			\node[]{$0$};
		\end{tikzpicture}
		\end{gathered}
		\arrow[from=1-2, to=1-5]
		\arrow[from=3-2, to=3-5]
		\arrow[no head, from=3-2, to=2-2]
		\arrow[from=2-2, to=1-2]
	\end{tikzcd}
	\]
	The left upward arrow is $R1_-$, which can be given as a composition
	\[
	R1_- = \left(\begin{gathered}\begin{tikzpicture}
			\draw (0,0) -- (0,1) -- (0.3,1.1) -- (0.3,0.1) -- (0,0);
			\draw (-0.8,0.9) ellipse (0.4cm and 0.1cm);
			\draw (-0.8,0.1) ellipse (0.4cm and 0.1cm);
			\draw (-1.2,0.1) -- (-1.2,0.9);
			\draw (-0.4,0.1) -- (-0.4,0.9);
			\node at (-0.8,0.5) {$\bullet$};
		\end{tikzpicture}\end{gathered}+\begin{gathered}\begin{tikzpicture}
		\draw (0,0) -- (0,1) -- (0.3,1.1) -- (0.3,0.1) -- (0,0);
		\draw (-0.8,0.9) ellipse (0.4cm and 0.1cm);
		\draw (-0.8,0.1) ellipse (0.4cm and 0.1cm);
		\draw (-1.2,0.1) -- (-1.2,0.9);
		\draw (-0.4,0.1) -- (-0.4,0.9);
		\node at (0.15,0.5) {$\bullet$};
	\end{tikzpicture}\end{gathered}\right)\circ\left( \begin{gathered}\begin{tikzpicture}
	\draw (0,0) -- (0,1) -- (0.3,1.1) -- (0.3,0.1) -- (0,0);
	\draw (-0.8,0.8) ellipse (0.4cm and 0.1cm);
	\centerarc[](-0.8,0.8)(180:360:0.4);
\end{tikzpicture}\end{gathered}\right) = p\circ R1_+
	\]
\end{proof}

The next two lemmas are stated somewhat informally; they are meant to convey the main idea of the proof.

\begin{lemma}\cite[Lem.\,3.10 and 3.11]{MWW22}
   The Reidemeister II moves involved in $\mathsf{sw}_\pm$ preserve both the internal and the external homological gradings. Moreover, the following equalities hold:
    \[  R2_- = (-1)^k R2_+ \quad \text{and} \quad R2_-^{-1} = (-1)^k R2_+^{-1}, \]
    for some integer $k$ whose precise value will not be needed.
\end{lemma}

\begin{lemma}\cite[Lem.\,3.12 and 3.13]{MWW22}
    \label{lem:R3}
    The Reidemeister III moves involved in $\mathsf{sw}_\pm$ do not decrease the external homological grading. Moreover, the components of $R3_+ \circ \cdots \circ R3_+$ and of $R3_- \circ \cdots \circ R3_-$ that preserve the external homological grading coincide.
\end{lemma}

We can now sketch the proof of Theorem~\ref{thm:sw_simp} by showing that the chain maps $\mathsf{sw}_+$ and $\mathsf{sw}_-$ are equal (not merely chain homotopic, but equal). Let $W$ and $W'$ be webs appearing in $\llbracket L \rrbracket$ and $\llbracket L' \rrbracket$ respectively, such that $\mathsf{sw}_-$ has a nonzero component from $W$ to $W'$. We denote this component by $\mathsf{sw}_-(W,W')$, thus, 

\begin{align}
\mathsf{sw}_-(W,W') &= (R1_-^{-1} \circ R2_-^{-1} \circ R3_- \ldots R3_- \circ R2_- \circ R1_-)(W,W') \\
    &= (R1_-^{-1} \circ R2_-^{-1} \circ R3_- \ldots R3_- \circ R2_- \circ \textcolor{red}{p \circ R1_+})(W,W') \\
    &= (R1_-^{-1} \circ \textcolor{red}{p'} \circ R2_-^{-1} \circ R3_- \ldots R3_- \circ R2_- \circ R1_+)(W,W') \\
    &= (\textcolor{red}{R1_+^{-1}} \circ R2_-^{-1} \circ R3_- \ldots R3_- \circ R2_- \circ R1_+)(W,W') \\
    &= (R1_+^{-1} \circ \textcolor{red}{(-1)^k R2_+^{-1}} \circ R3_- \ldots R3_- \circ \textcolor{red}{(-1)^k R2_+} \circ R1_+)(W,W') \\ 
    &= (R1_+^{-1} \circ R2_+^{-1} \circ \textcolor{red}{R3_+ \ldots R3_+} \circ R2_+ \circ R1_+)(W,W') \label{eq:R3}\\
    &= \mathsf{sw}_+(W,W')
\end{align}

The only step that requires further detail is~\eqref{eq:R3}. Since neither $L$ nor $L'$ has external crossings, we have $\mathrm{hgr}_{\mathrm{ext}}(W) = \mathrm{hgr}_{\mathrm{ext}}(W') = 0$. Moreover, Reidemeister I and II moves preserve the external homological grading, while Reidemeister III moves do not decrease it. Hence only the components of the $\mathrm{R3}$ moves that preserve the external homological grading contribute here and we can use Lemma~\ref{lem:R3}.

\section{Functoriality in $B^4\setminus \bigcup_i B_i^4$}

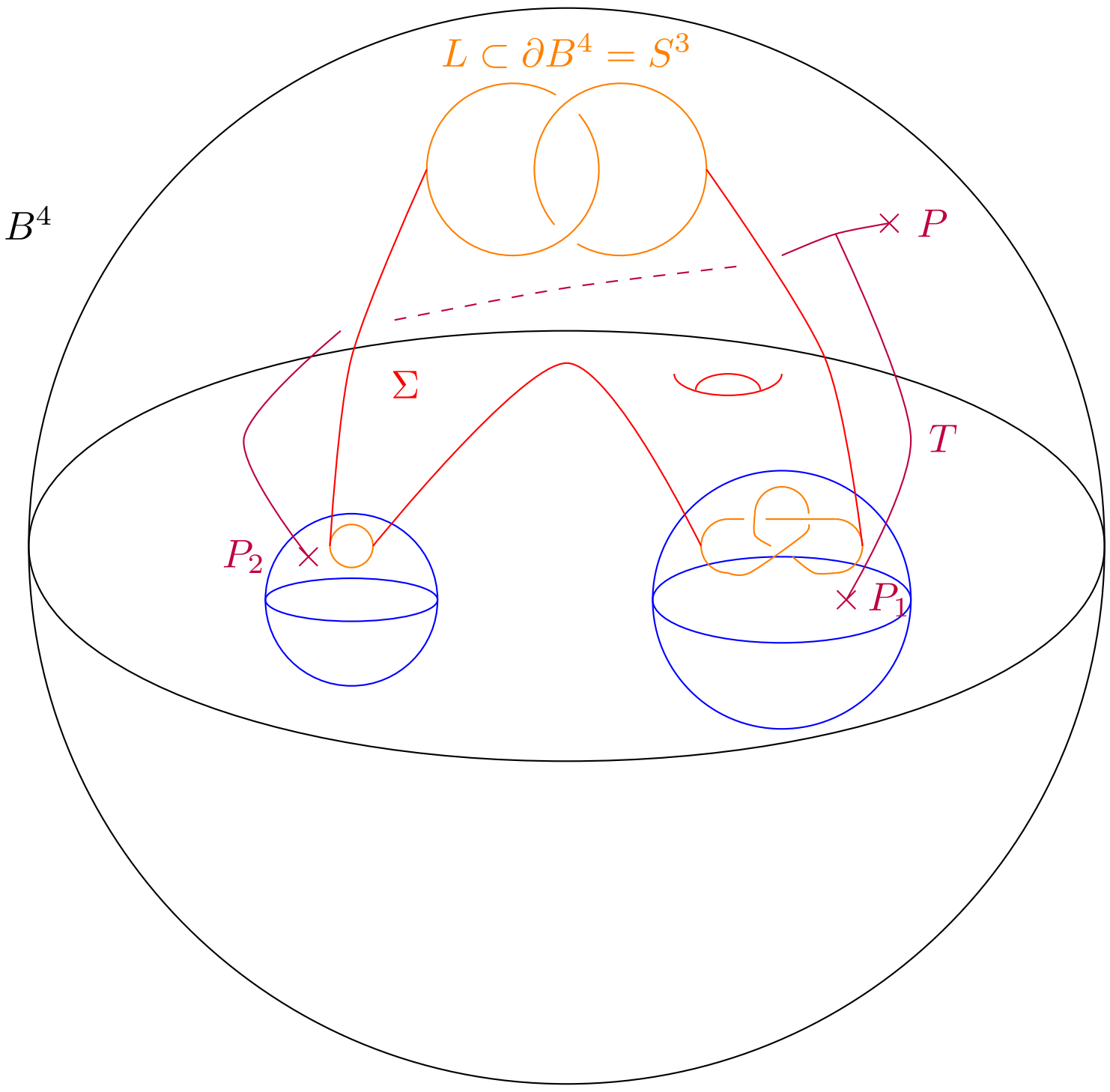
\begin{figure}[h!]
    \begin{tikzpicture}[scale=.95]
    	\draw (0,0) circle  (5);
    	\draw (0,0) ellipse (5 and 2);
    	\centerarc[orange](-0.5,3.5)(60:400:.8);
    	\centerarc[orange](0.5,3.5)(240:580:.8);
    	\draw[blue] (-2,-0.5) circle  (.8);
    	\draw[blue] (-2,-0.5) ellipse (.8 and 0.2);
    	\draw[orange] (-2,0) circle (0.2);
    	\draw[blue] (2,-0.5) circle  (1.2);
    	\draw[blue] (2,-0.5) ellipse (1.2 and 0.4);
    	\centerarc[orange](2,0.3)(0:180:0.25);
    	\centerarc[orange](1.5,0)(90:270:0.25);
    	\centerarc[orange](2.5,0)(270:450:0.25);
    	\draw[orange] plot [smooth] coordinates {(1.5,-0.25) (1.7,-0.25) (2.2,0.1) (2.25,0.2)};
    	\draw[orange] plot [smooth] coordinates {(1.75,0.3) (1.75,0.1) (1.9,0)};
    	\draw[orange] plot [smooth] coordinates {(2.1,-0.1) (2.3,-0.25) (2.5,-0.25)};
    	\draw[orange](2.5,0.25) -- (1.85,0.25);
    	\draw[orange] (1.65,0.25) -- (1.5,0.25);
    	\draw[red] plot [smooth] coordinates {(-1.8,0) (0,1.7) (1.25,0)};
    	\draw[red] plot [smooth] coordinates {(-2.2,0) (-2,1.75) (-1.3,3.5)};
    	\draw[red] plot [smooth] coordinates {(2.75,0) (2.4,1.75) (1.3,3.5)};
    	\draw[red] (1,1.6) arc [start angle = 180, end angle = 360, x radius = 0.5, y radius = 0.2] ;
    	\draw[red] (1.8,1.45) arc [start angle = 0, end angle = 180, x radius = 0.3, y radius = 0.15] ;
    	\node[purple] at (-2.4,-0.1) {$\times$};
    	\node[purple] at (-3,-0.1) {$P_2$};
    	\draw[purple] plot [smooth] coordinates {(-2.4,-0.1) (-3,1) (-2.1,2)};
    	\draw[purple, dashed] plot [smooth] coordinates {(-1.6,2.1) (0,2.4) (1.6,2.6)};
    	\draw[purple] plot [smooth] coordinates {(2,2.7) (2.5,2.9) (3,3)};
    	\node[purple] at (3,3) {$\times$};
    	\node[purple] at (3.4,3) {$P$};
    	\draw[purple] plot [smooth] coordinates {(2.6,-0.5) (3.2,1) (2.5,2.9)};
    	\node[purple] at (2.6,-0.5) {$\times$};
    	\node[purple] at (3,-0.5) {$P_1$};
    	\node[purple] at (3.5,1) {$T$};
    	\node[orange] at (0,4.6) {$L\subset\partial B^4 = S^3$}; 
    	\node[red] at (-1.5,1.5) {$\Sigma$};
    	\node at (-5,3) {$B^4$};
    \end{tikzpicture}
    \centering
    \caption{An example of a link cobordism in $B^4\setminus \bigcup_i B_i^4$, with a chosen path between boundary spheres.}
    \label{Fig:B4sInB4}
\end{figure}

The sweeparound move tells us what happens if one has many balls embedded in $B^4$, the attached links of whom will trace out some link cobordism $\Sigma$. To define a map between incoming and outgoing 3-spheres, one must choose points and a path $T$ from points on the incoming and outgoing spheres. See Figure\,\ref{Fig:B4sInB4} for an example. 
Let $\CN(T)$ be the tubular neighbourhood of $T$ such that $\CN(T)\cap\Sigma = \emptyset$. There is a diffeomorphism $B^4\setminus\CN(T)\to \mathbb{R}^3\times I$ for any path. This in addition to the sweeparound move implies that the map is independent of the chosen path $T$. See \cite[Sec.\,4]{MWW22} for a detailed discussion.

%% file: talks/2-2/2-2.tex
\textit{Talk by Karim Ritter von Merkl, notes by Maartje Wisse.}
\bigskip

\noindent \color{black} Where are we?
We can:
\begin{itemize}
    \item Compute link homologies for links in $\mathbb{R}^3$ ($\mathit{Kh}$, $\mathit{KhR}_2$, $\mathit{Kh}_{\text{Lee}}$ )
    \item Upgrade this to links in abstract $S^3$ together with functoriality in $S^3 \times [0,1]$
\end{itemize}
Now we will define some 4-manifold invariants following \cite{MWW22} via \cite{RW25KhovanovHomologyExotic}
\section{The Category of Skeins}
Throughout, $X$ will be a smooth compact and oriented $4$-manifold and $L$ will be a framed, oriented link in $\partial X$
Consider the category given by:
\begin{description}
    \item[\textbf{Objects:}] The objects will be framed, oriented surfaces $\Sigma$ which are properly embedded in $X\backslash (\sqcup_{i=1}^n \text{int}(B_i))$ such that $\partial \Sigma \mid_{\partial X}=L$. The $B_i \subset X$ are $4$-balls which we refer to as the \textit{input balls}. We will call the links $K_i= \Sigma \cap \partial B_i$ the \textit{input links} and our surface $\Sigma$ a \textit{skein} in $X\text{ rel } L$. See Figure \ref{skeinobject} for a visualisation:
    \begin{figure}[h]
        \centering
        \includegraphics[width=0.5\linewidth]{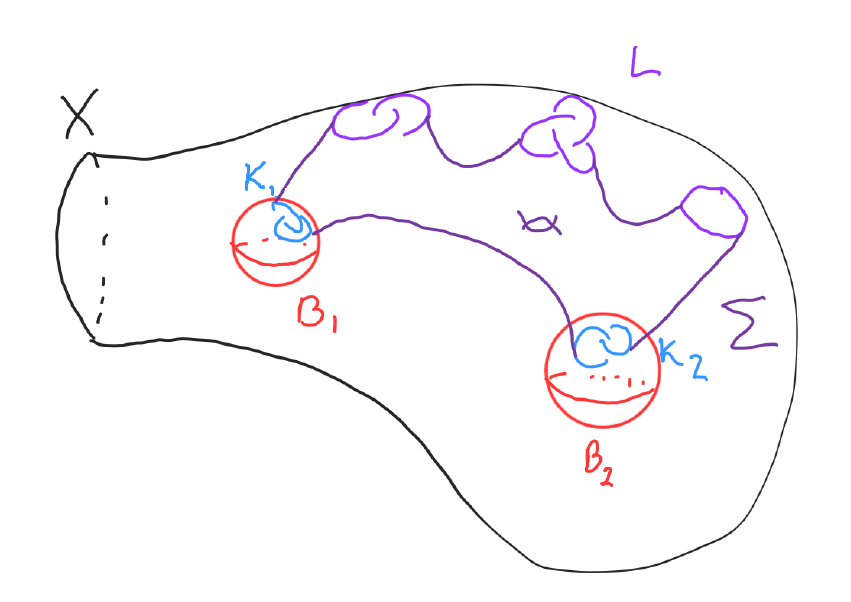}
        \caption{An example of a skein, noting that we only see a portion of $X$, which continues left of the image}
        \label{skeinobject}
    \end{figure}
    \item[\textbf{Morphisms:}] We let $\Sigma, \Sigma'$ be skeins in $X\text{ rel } L$ with input balls $B_i$ and $B_j'$ such that $\sqcup_{j=1}^{n'} B_j' \subseteq \sqcup_{i=1}^{n} B_i$. A \textit{morphism} $\Sigma' \to \Sigma$ is defined by an isotopy class $[S]$ of surfaces $S\subset \sqcup_i B_i \backslash \sqcup_j \text{int}(B_j')$ (together with an isotopy class of isotopies $S \cup \Sigma \to \Sigma' \text{ rel } \partial$, which we suppress from now on). An example is given in Figure \ref{skeinmorphism}.
    \begin{figure}[h]
        \centering
        \includegraphics[width=1\linewidth]{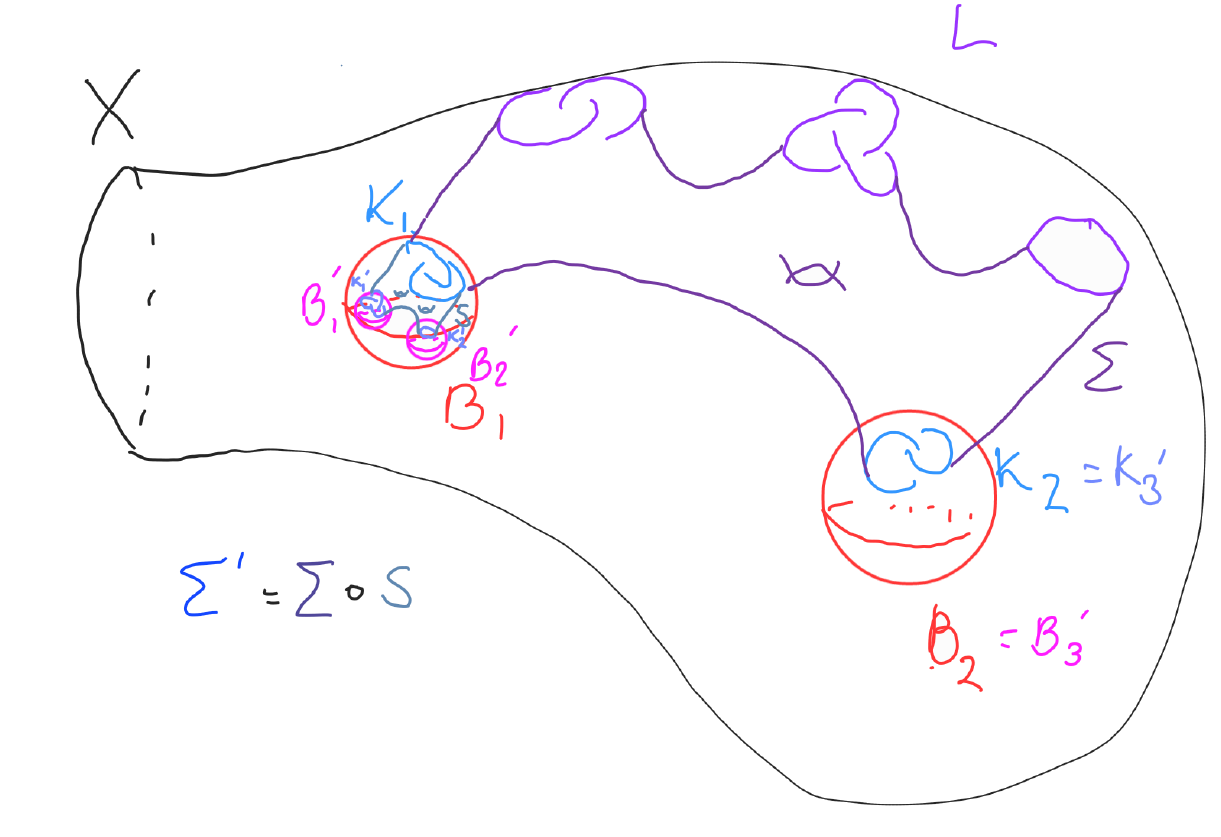}
        \caption{An example of a morphism between skeins}
        \label{skeinmorphism}
    \end{figure}
    \textbf{N. B.:} A morphism $\Sigma'\to\Sigma$ evaluates the filling inside the larger input balls of $\Sigma$; its induced map is $Z(\Sigma')\to Z(\Sigma)$.
    If we do not have such an isotopy class $[S]$, we do not have a morphism. The identity morphism is represented by product cylinders on the input links and composition will be via unions on the level of surfaces, gluing along the relevant links and taking isotopies to make sure we retain smoothness.
\end{description}
\section{Applying a link homology}
We fix a commutative ring $R$ and an $R$-valued link homology $Z$ with the following ``wish-list" of properties:
\begin{itemize}
    \item We have lax monoidal canonical maps:
    \begin{displaymath}
        Z(L_0) \otimes Z(L_1) \to Z(L_0 \sqcup L_1)
    \end{displaymath}
    (c.f. the Künneth theorem, we care the most about $\xrightarrow{\sim}$)
    \item The sweep-around move is the identity (we have to upgrade from $\mathbb{R}^3$ to $S^3$)
    \item The cobordism that traces a $2\pi$ rotation (see Figure \ref{tracecob}) induces the identity on homology (again we must upgrade to abstract $S^3$). 
    \begin{figure}[h]
        \centering
        \includegraphics[width=1\linewidth]{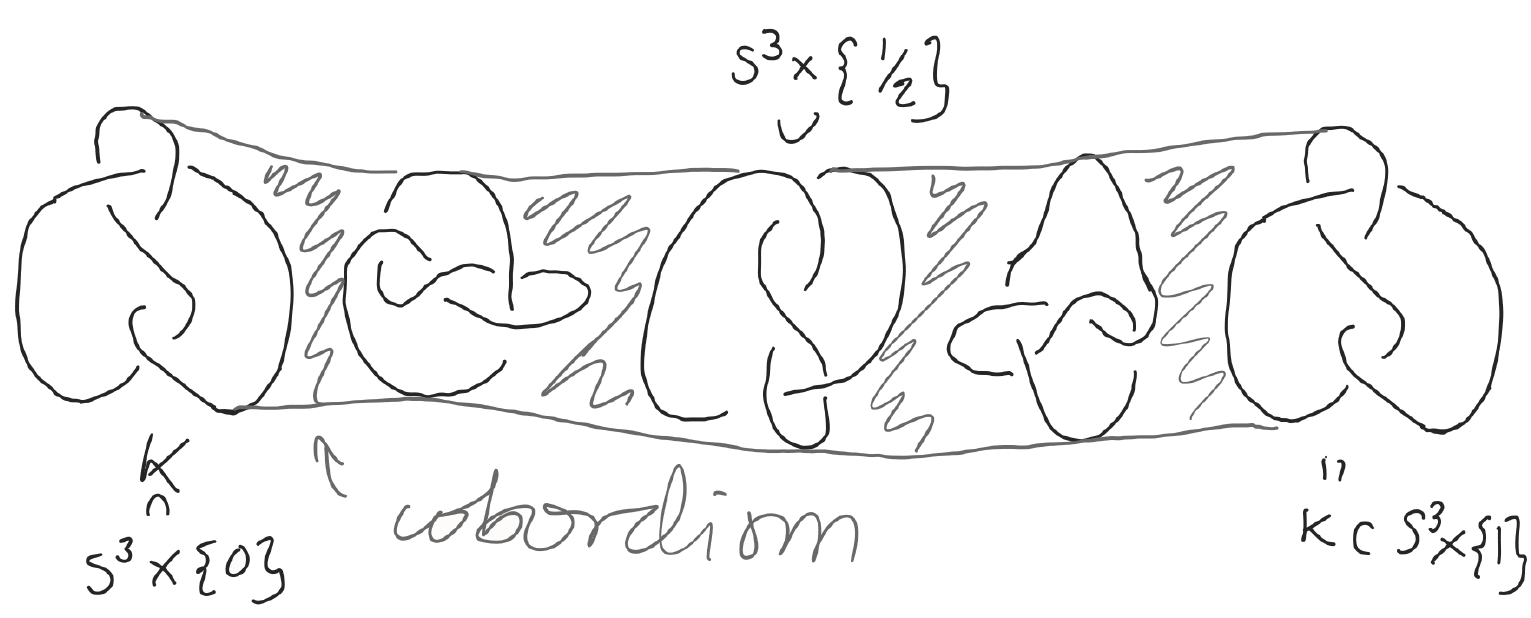}
        \caption{The cobordism tracing out a $2\pi$-rotation on the figure-eight knot}
        \label{tracecob}
    \end{figure}
\end{itemize}
We can extend $Z$ to a functor 
\begin{displaymath}
    Z: \mathcal C(X, L) \to R\text{-modules}
\end{displaymath}
which is defined as follows:
\begin{description}
    \item[\textbf{On objects:}] Given a skein $\Sigma$ with $k$-input balls $B_i$ for $i=1, \ldots k$ and corresponding input links $K_i$ for $i=1, \ldots k$, we define 
    \begin{displaymath}
        Z(\Sigma) = \bigotimes_{i=1}^k Z(K_i)
    \end{displaymath}
    There will also be some grading shifts, but we will suppress these.
    \item[\textbf{On morphisms:}] Key idea: we use functoriality!
    For each outer input ball $B_i$
    \begin{itemize}
        \item If $B_i=B_j'$, then we let $Z(S_i)= \text{id}_{Z(K_i)}$
        \item If $B_i$ contains multiple input balls $B_{j_1}', \ldots B_{j_k}'$, we ``tube together" these input balls via a 1-handle (see Figure \ref{balltube}) to create one $4$-ball inside $B_i$.
        \begin{figure}[h]
            \centering
            \includegraphics[width=1\linewidth]{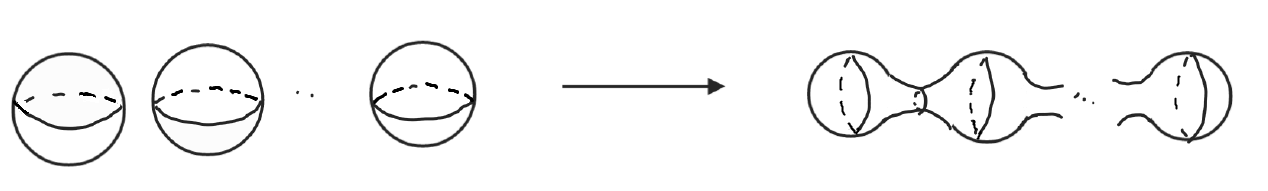}
            \caption{``Tubing together" input balls }
            \label{balltube}
        \end{figure}
        We then consider the map coming from
        \begin{displaymath}
            S: \sqcup_{\{j|B_j' \subset B_i\}} K_j' \to K_i
        \end{displaymath}
        given by:
        \begin{displaymath}
            Z(S_i): \bigotimes_{\{j\mid B_j'\subset B_i\}} Z(K_j') \to Z(K_i)
        \end{displaymath}
        using lax monoidality.
    \end{itemize}
    We can then combine these cases to give:
    \begin{displaymath}
        Z(S) = \otimes_i Z(S_i): Z(\Sigma') \to Z(\Sigma)
    \end{displaymath}
\end{description}
\section{Lasagna (or: profit!)}
The \textit{skein lasagna module} of $(X,L)$ with respect to $Z$ is the colimit given by:
\begin{displaymath}
    \mathcal S_0^Z(X,L) = \text{colim}(Z: \mathcal C(X, L) \to R\text{-modules})
\end{displaymath}
More concretely:
\begin{displaymath}
    \mathcal S_0^Z(X,L) = \langle (\Sigma, v) \mid \Sigma \subset X \backslash (\sqcup_{i=1}^k \text{int} (B_i)), v \in Z(\Sigma) \rangle /  \sim
\end{displaymath}
where $\sim$ is the minimal equivalence relation generated by linearity in $v$ and $(\Sigma', v) \sim (\Sigma, Z([S])(v))$ for all $[S]: \Sigma' \to \Sigma$ in $\mathcal C(X, L)$. Morally, we have two sources of relations: the category of the functor and the colimit. (N.B. The $B_i$ implicitly form part of the data.) We also write $\mathcal S_0^Z(X)$ for $\mathcal S_0^Z(X, \emptyset)$.
\subsection{$H_2$ grading}
\label{sec:grading}
We have a long exact sequence for relative homology:
\begin{displaymath}
    \ldots \to H_2(L)=0 \to H_2(X) \to H_2(X, L) \xrightarrow{\partial} H_1(L) \to H_1(X) \to \ldots
\end{displaymath}
Every skein $\Sigma$ in $(X,L)$ defines a class $[\Sigma] \in H_2(X,L)$ and if $S: \Sigma' \to \Sigma$ is a morphism in $\mathcal C(X,L)$, then $[\Sigma'] = [\Sigma]$. We also have $\partial([\Sigma])=[L] \in H_1(L)$. So if we define $H_2^L(X)= \partial^{-1}([L]) \subseteq H_2(X,L)$, we can use this to define a grading on $\mathcal S_0^Z(X,L)$, giving:
\begin{displaymath}
    \mathcal S_0^Z(X,L) = \bigoplus_{\alpha \in H_2^L(X)} \mathcal S_0^Z(X,L;\alpha).
\end{displaymath}
If $[L]\neq 0$ in $H_1(X)$, $\mathcal S_0^Z(X,L)=0$, as we cannot find a skein that generates. Hence we from now on must assume $[L]=0 \in H_1(X)$ , in order to obtain non-trivial $\mathcal S_0^Z(X,L)$.

%% file: talks/2-3/2-3.tex
\textit{Talk by Alex Epelde, notes by Sebastian Halbig.}
\bigskip

\noindent
In the following we will derive three important properties of skein Lasagna modules that are to a large extent agnostic to the underlying link homology theory.
\medskip

\section{Setup}
Fix a commutative ring \(R\) and consider a link homology theory
\begin{equation*}
  Z \colon \Links \to \Rmod
\end{equation*}
satisfying the following three properties:
\begin{description}
  \item [lax-monoidality] For every pair of links \(L_{1}\), \(L_{2}\) there exists a canonical map
  \begin{equation*}
    \iota_{L_{1}, L_{2}} \colon Z(L_{1}) \otimes_{R} Z(L_{2}) \to Z(L_{1} \sqcup L_{2}).
  \end{equation*}

  \item [sweep-around] The sweep-around move (Lecture \ref{lec4})
  yields the identity.
  \item [\(2\pi\)-rotation] The trace of a \(2\pi\)-rotation on \( \mathbb{R}^{3}\) induces the identity map \(Z(L) \to Z(L)\).
\end{description}

Recall that for any \(4\)-manifold \(X\) with a framed and oriented link \(L \subset \partial X\) on its boundary one can define the category \(\mathcal{C}(X,L)\) of \emph{skeins in \((X,L)\)}, see \cite[Section~2]{RW25KhovanovHomologyExotic}.
Its objects, called \emph{skeins in \(X\) relative to \(L\)}, are properly embedded framed oriented surfaces \(\Sigma\) in \(X\) with the interiors of finitely many disjoint \(4\)-balls deleted, satisfying \(\partial \Sigma |_{\partial X} = L\).
The deleted (unparametrised) balls \((B_{i})_{i=1}^{k}\) are called \emph{input balls} of the skein \(\Sigma\), and the framed links \(K_{i} \coloneqq \Sigma \cap \partial B_{i}\), contained in (unparametrised) \(3\)-spheres,  are called input links of \(\Sigma\).
The morphisms of \(\mathcal{C}(X, L)\) are certain pairs consisting of surfaces and isotopies.
\medskip

The link homology theory \(Z\) can be extended to a functor
\begin{equation}\label{eq:extension-of-functor}
  Z\colon \mathcal{C}(X,L) \to \Rmod, \qquad \Sigma \mapsto \otimes_{i=1}^{k} Z(K_{i}).
\end{equation}

\begin{definition}\label{def:s-l-module}
  The \emph{skein lasagna module} of \((X,L)\) with respect to \(Z\) is the colimit
  \begin{equation}
    \SkLa(X,L)\coloneqq \mathrm{colim}(Z\colon \mathcal{C}(X, L) \to \Rmod).
  \end{equation}

\end{definition}

Explicitly, we have
\begin{equation*}
  \SkLa(X,L) = \mathrm{span}_{R}\{ (\Sigma,v) \mid \Sigma \in \mathcal{C}(X,L), v \in Z(\Sigma)\}/\!\!\sim.
\end{equation*}
We will call a pair \((\Sigma, v)\in \SkLa(X,L)\) a \emph{lasagna filling}.

\medskip

In the following we are going to study morphisms between skein lasagna modules induced by topological operations---gluing and forming connected sums.
In particular, we will use these to show that skein lasagna modules recover our initial link homology theory \(Z\).

\section{Gluing Formulas}\label{sec:gluing-formulas}

Consider a pair of a \(4\)-manifold \(X\) and a link \(L \subset \partial X\).
Furthermore, suppose that there is a properly embedded separating oriented \(3\)-manifold \(Y\), possibly admitting transverse intersections with \(L\).
We set \(P \coloneqq \partial Y \cap L\).
The manifold \(Y\) cuts both \(X\) and \(L\) into two halves \((X_{1}, T_{1})\) and \((X_{2}, T_{2})\).
\begin{equation}
  \begin{tikzpicture}
	\begin{pgfonlayer}{nodelayer}
		\node [style=none] (0) at (3, 2.025) {};
		\node [style=none] (1) at (3.75, -1) {};
		\node [style=none] (2) at (0.5, 3) {};
		\node [style=none] (3) at (0.5, -2) {};
		\node [style=none] (4) at (6.5, 3) {};
		\node [style=none] (5) at (6.5, -2) {};
		\node [style=none] (6) at (3.5, 2.05) {};
		\node [style=none] (7) at (3.5, -1) {};
		\node [style=none] (8) at (3.5, 2.05) {};
		\node [style=none] (9) at (3.5, -1) {};
		\node [style=none] (10) at (5.25, -1.45) {};
		\node [style=none] (11) at (1.5, 0.5) {};
		\node [style=none] (12) at (5, 1.5) {};
		\node [style=fullblackdot, fill=green] (13) at (2.675, 0.75) {};
		\node [style=none] (14) at (1.5, 2.65) {};
		\node [style=none] (15) at (2.25, -0.25) {};
		\node [style=fullblackdot, fill=green] (16) at (4.2, 0) {};
		\node [style=none] (17) at (5.075, -0.25) {};
		\node [style=none] (18) at (3.25, 3.125) {};
		\node [style=none] (19) at (3.25, 3.25) {};
		\node [style=none] (20) at (1.5, 3.125) {};
		\node [style=none] (21) at (1.5, 3.4) {};
		\node [style=none] (22) at (1.5, 3.25) {};
		\node [style=none] (23) at (3.25, 3.375) {};
		\node [style=none] (24) at (5.75, 3.125) {};
		\node [style=none] (25) at (5.75, 3.25) {};
		\node [style=none] (26) at (4, 3.125) {};
		\node [style=none] (27) at (4, 3.4) {};
		\node [style=none] (28) at (4, 3.25) {};
		\node [style=none] (29) at (5.75, 3.375) {};
		\node [style=none] (30) at (3.75, 4) {$P$};
		\node [style=none] (31) at (2.5, 1.1) {};
		\node [style=none] (32) at (4.5, 0.25) {};
		\node [style=none] (33) at (3.625, 2.75) {};
		\node [style=none] (34) at (3.75, 3.75) {};
		\node [style=none] (35) at (3.775, 0.5) {};
		\node [style=none] (36) at (3.425, 0.5) {};
		\node [style=none] (37) at (3.425, 0.3) {};
		\node [style=none] (38) at (3.75, 0.325) {};
	\end{pgfonlayer}
	\begin{pgfonlayer}{edgelayer}
		\draw [in=360, out=180] (0.center) to (2.center);
		\draw [in=180, out=-180] (2.center) to (3.center);
		\draw [in=180, out=0] (3.center) to (1.center);
		\draw [in=180, out=0] (1.center) to (5.center);
		\draw [in=360, out=0] (5.center) to (4.center);
		\draw [in=0, out=-180] (4.center) to (0.center);
		\draw [fill=orange, draw=none, opacity=0.25] (7.center)
			 to [in=195, out=-165] (6.center)
			 to [in=15, out=15] cycle;
		\draw [in=-165, out=195] (8.center) to (9.center);
		\draw [dashed, in=15, out=15] (8.center) to (9.center);
		\draw [style=object, draw={purple!25!blue}] (10.center)
			 to [in=345, out=30] (12.center)
			 to [in=30, out=-195] (13);
		\draw [style=object, draw={purple!75!blue}] (13)
			 to [in=0, out=-150] (11.center)
			 to [in=-150, out=165] (14.center);
		\draw [style=object, dashed, draw={purple!75!blue}] (14.center)
			 to [in=165, out=-30] (15.center)
			 to [in=195, out=-15] (16);
		\draw [style=object, dashed, draw={purple!25!blue}] (16)
			 to [in=135, out=15] (17.center)
			 to [in=195, out=-45] (10.center);
		\draw (22.center) to node [midway, above] {$T_1$} (19.center);
		\draw (21.center) to (20.center);
		\draw (23.center) to (18.center);
		\draw (28.center) to node [midway, above] {$T_2$} (25.center);
		\draw (27.center) to (26.center);
		\draw (29.center) to (24.center);
		\draw [dashed, ->, in=60, out=-60] (33.center) to (32.center);
		\draw [dashed, ->, in=105, out=-135] (33.center) to (31.center);
		\draw [dashed, in=105, out=-90] (34.center) to (33.center);
		\draw [style=object, dashed, green, in=105, out=-60] (13) to (16);
		\draw [style=object, dashed, green, in=90, out=75, looseness=2.00] (35.center) to (36.center);
		\draw [style=object, dashed, green, in=-75, out=-90, looseness=1.75] (37.center) to (38.center);
	\end{pgfonlayer}
\end{tikzpicture}
\end{equation}

Let \(T_{0}\subset Y\) be a framed oriented tangle with \(\partial T_{0} = P\).
We can form new links \(T_{1} \cup_{P} T_{0}\) in \(\partial X_{1}\) and \(-T_{0} \cup_{P}T_{2}\) in \(\partial X_{2}\).
\begin{equation}
  \begin{tikzpicture}
	\begin{pgfonlayer}{nodelayer}
		\node [style=none] (0) at (-0.5, 2.025) {};
		\node [style=none] (1) at (0.25, -1) {};
		\node [style=none] (2) at (-3, 3) {};
		\node [style=none] (3) at (-3, -2) {};
		\node [style=none] (4) at (3, 3) {};
		\node [style=none] (5) at (3, -2) {};
		\node [style=none] (8) at (0, 2.05) {};
		\node [style=none] (9) at (0, -1) {};
		\node [style=none] (10) at (0, 2.05) {};
		\node [style=none] (11) at (0, -1) {};
		\node [style=none] (13) at (1.75, -1.45) {};
		\node [style=none] (14) at (-2, 0.5) {};
		\node [style=none] (15) at (1.5, 1.5) {};
		\node [style=fullblackdot, fill=green] (16) at (-0.825, 0.75) {};
		\node [style=none] (18) at (-2, 2.65) {};
		\node [style=none] (19) at (-1.25, -0.25) {};
		\node [style=fullblackdot, fill=green] (20) at (0.75, 0) {};
		\node [style=none] (21) at (1.45, -0.25) {};
		\node [style=none] (22) at (-0.5, 3.125) {};
		\node [style=none] (23) at (-0.5, 3.25) {};
		\node [style=none] (24) at (-2, 3.125) {};
		\node [style=none] (25) at (-2, 3.4) {};
		\node [style=none] (26) at (-2, 3.25) {};
		\node [style=none] (27) at (-0.5, 3.375) {};
		\node [style=none] (28) at (2.25, 3.125) {};
		\node [style=none] (29) at (2.25, 3.25) {};
		\node [style=none] (30) at (0.75, 3.125) {};
		\node [style=none] (31) at (0.75, 3.4) {};
		\node [style=none] (32) at (0.75, 3.25) {};
		\node [style=none] (33) at (2.25, 3.375) {};
		\node [style=none] (34) at (0.65, 3.125) {};
		\node [style=none] (35) at (0.65, 3.25) {};
		\node [style=none] (36) at (-0.4, 3.125) {};
		\node [style=none] (37) at (-0.4, 3.4) {};
		\node [style=none] (38) at (-0.4, 3.25) {};
		\node [style=none] (39) at (0.65, 3.375) {};
	\end{pgfonlayer}
	\begin{pgfonlayer}{edgelayer}
		\draw [in=360, out=180] (0.center) to (2.center);
		\draw [in=180, out=-180] (2.center) to (3.center);
		\draw [in=180, out=0] (3.center) to (1.center);
		\draw [in=180, out=0] (1.center) to (5.center);
		\draw [in=360, out=0] (5.center) to (4.center);
		\draw [in=0, out=-180] (4.center) to (0.center);
		\draw [fill=orange, draw=none, opacity=0.25] (9.center)
			 to [in=195, out=-165] (8.center)
			 to [in=15, out=15] cycle;
		\draw [in=-165, out=195] (10.center) to (11.center);
		\draw [dashed, in=15, out=15] (10.center) to (11.center);
		\draw [style=object, draw={purple!25!blue}] (13.center)
			 to [in=345, out=30] (15.center)
			 to [in=30, out=-195] (16);
		\draw [style=object, draw={purple!75!blue}] (16)
			 to [in=0, out=-150] (14.center)
			 to [in=-150, out=165] (18.center);
		\draw [style=object, dashed, draw={purple!75!blue}] (18.center)
			 to [in=165, out=-30] (19.center)
			 to [in=195, out=-15] (20);
		\draw [style=object, dashed, draw={purple!25!blue}] (20)
			 to [in=135, out=15] (21.center)
			 to [in=195, out=-45] (13.center);
		\draw (26.center) to node [midway, above] {$T_1$} (23.center);
		\draw (25.center) to (24.center);
		\draw (27.center) to (22.center);
		\draw (32.center) to node [midway, above] {$T_2$} (29.center);
		\draw (31.center) to (30.center);
		\draw (33.center) to (28.center);
		\draw [style=object, draw=green, in=105, out=-75] (16) to (20);
		\draw (38.center) to node [midway, above] {$T_0$} (35.center);
		\draw (37.center) to (36.center);
		\draw (39.center) to (34.center);
	\end{pgfonlayer}
\end{tikzpicture}
\end{equation}

Lasagna fillings \((\Sigma_{1}, v_{1})\) of \((X_{1}, T_{1} \cup_{P} T_{0})\) and \((\Sigma_{2}, v_{2})\) of \((X_{2}, -T_{0} \cup_{P}T_{2})\) glue to the lasagna filling \((\Sigma_{1}\# \Sigma_{2}, v_{1}\otimes v_{2})\) of \((X, L)\).
This induces the \emph{gluing map}
\begin{equation*}
  \SkLa(X_{1}, T_{1} \cup_{P} T_{0}) \otimes \SkLa (X_{2}, -T_{0} \cup_{P}T_{2} ) \to \SkLa(X, L).
\end{equation*}
\begin{example}
  Consider the \(4\)-manifold \(X_{1}\) to be contained in the interior of another \(4\)-manifold \(X\).
  Set \(Y\) to be the boundary of \(X_{1}\) and choose \(X_{2}\) to be the complement of \(X_{1}\) in \(X\).
  Any lasagna filling \(\Sigma \in \SkLa(X_{2}, \emptyset)\) now defines a map
  \begin{equation*}
    \SkLa(\Sigma) \colon\SkLa(X_{1}, \emptyset) \to \SkLa(X, \emptyset).
  \end{equation*}

\end{example}

\begin{example}
  Let  \(X_{1}\) be a \(4\)-manifold with boundary \(\partial X_{1} = Y_{1}\) and a let \(L_{1}\subset Y_{1}\) be a link.
  Given a \(3\)-manifold \(Y_{2}\), a cobordism \(X_{2}\colon Y_{1} \to Y_{2}\), we can form the \(4\)-manifold \(X = X_{1}\cup_{Y_{1}} X_{2}\).
  \begin{equation*}
    \begin{tikzpicture}
	\begin{pgfonlayer}{nodelayer}
		\node [style=none] (0) at (4.675, 2.075) {};
		\node [style=none] (1) at (4.3, -1.025) {};
		\node [style=none] (2) at (1.5, 3) {};
		\node [style=none] (3) at (1.5, -2) {};
		\node [style=none] (4) at (4.5, 2.05) {};
		\node [style=none] (5) at (4.5, -1) {};
		\node [style=none] (6) at (4.5, 2.05) {};
		\node [style=none] (7) at (4.5, -1) {};
		\node [style=none] (8) at (8.925, 2.075) {};
		\node [style=none] (9) at (8.55, -1.025) {};
		\node [style=none] (10) at (8.75, 2.05) {};
		\node [style=none] (11) at (8.75, -1) {};
		\node [style=none] (12) at (8.75, 2.05) {};
		\node [style=none] (13) at (8.75, -1) {};
		\node [style=none] (14) at (3.925, 0.625) {};
		\node [style=none] (15) at (4.85, 0.75) {};
		\node [style=none] (16) at (3.9, 0.35) {};
		\node [style=none] (17) at (4.55, -0.1) {};
		\node [style=none] (18) at (4.8, 0.525) {};
		\node [style=none] (19) at (4.4, 0.1) {};
		\node [style=none] (20) at (4.15, 0.5) {};
		\node [style=none] (21) at (5, 0.675) {};
		\node [style=none] (22) at (4.725, -0.1) {};
		\node [style=none] (23) at (8.275, 1.125) {};
		\node [style=none] (24) at (9.2, 0.8) {};
		\node [style=none] (25) at (8.25, 0.85) {};
		\node [style=none] (26) at (8.65, -0.225) {};
		\node [style=none] (27) at (9.15, 0.525) {};
		\node [style=none] (28) at (8.5, -0.025) {};
		\node [style=none] (29) at (8.5, 1) {};
		\node [style=none] (30) at (9.35, 0.675) {};
		\node [style=none] (31) at (8.825, -0.225) {};
		\node [style=none] (32) at (4.5, 1.1) {};
		\node [style=none] (33) at (8.3, -0.425) {};
		\node [style=none] (34) at (8.5, 1.425) {};
		\node [style=none] (35) at (5.85, 0.5) {};
		\node [style=none] (36) at (7.1, 0.5) {};
		\node [style=none] (37) at (6.9, 0.6) {};
		\node [style=none] (38) at (6.075, 0.6) {};
		\node [style=none] (39) at (6, 3.25) {};
		\node [style=none] (40) at (5.6, 2.75) {};
		\node [style=none] (41) at (6.85, 2.75) {};
		\node [style=none] (42) at (6.65, 2.85) {};
		\node [style=none] (43) at (5.775, 2.85) {};
		\node [style=none] (44) at (6.875, 0.6) {};
		\node [style=none] (45) at (1.25, 1) {};
		\node [style=none] (46) at (0.75, 1) {};
		\node [style=none] (47) at (1.75, 2) {};
		\node [style=none] (48) at (1.5, -0.5) {};
		\node [style=none] (49) at (4.225, -0.25) {};
		\node [style=none] (50) at (4.2, 1.075) {};
		\node [style=none] (51) at (1, 1.275) {};
		\node [style=none] (52) at (1, 0.725) {};
		\node [style=none] (53) at (2, 0.5) {$\Sigma_1$};
		\node [style=none] (54) at (6.5, 2) {$X_2$};
		\node [style=none] (55) at (7.25, 1) {$\Sigma$};
		\node [style=none] (56) at (4.65, -0.5) {$L_1$};
		\node [style=none] (57) at (8.825, -0.625) {$L$};
		\node [style=none] (58) at (9, 1.675) {$Y_2$};
		\node [style=none] (59) at (4.6, 1.65) {$Y_1$};
		\node [style=none] (60) at (1.5, -1.25) {$X_1$};
	\end{pgfonlayer}
	\begin{pgfonlayer}{edgelayer}
		\draw [draw=red, in=195, out=0] (22.center) to (33.center);
		\draw [draw=red, in=165, out=0, looseness=1.25] (32.center) to (34.center);
		\draw [draw=red, in=45, out=135] (36.center) to (35.center);
		\draw [draw=red, in=225, out=-45] (38.center) to (37.center);
		\draw [draw=orange, in=0, out=-180] (49.center) to (48.center);
		\draw [draw=orange, in=-180, out=0] (47.center) to (50.center);
		\draw [draw=orange, in=90, out=-180] (47.center) to (51.center);
		\draw [draw=orange, in=180, out=-90] (52.center) to (48.center);
		\draw [in=360, out=180] (0.center) to (2.center);
		\draw [in=180, out=-180] (2.center) to (3.center);
		\draw [in=180, out=0] (3.center) to (1.center);
		\draw [fill=orange, draw=none, opacity=0.25] (5.center)
			 to [in=195, out=-165] (4.center)
			 to [in=15, out=15] cycle;
		\draw [in=-165, out=195] (6.center) to (7.center);
		\draw [dashed, in=15, out=15] (6.center) to (7.center);
		\draw [fill=orange, draw=none, opacity=0.25] (11.center)
			 to [in=195, out=-165] (10.center)
			 to [in=15, out=15] cycle;
		\draw [in=-165, out=195] (12.center) to (13.center);
		\draw [dashed, in=15, out=15] (12.center) to (13.center);
		\draw [style=object, in=105, out=75, looseness=1.50] (15.center) to (14.center);
		\draw [style=object, in=-135, out=-120, looseness=1.50] (17.center) to (16.center);
		\draw [style=object, in=60, out=-105] (18.center) to (17.center);
		\draw [style=object, in=135, out=-75] (14.center) to (19.center);
		\draw [style=object, in=180, out=30] (20.center) to (21.center);
		\draw [style=object, in=0, out=0, looseness=1.25] (21.center) to (22.center);
		\draw [style=object, in=105, out=75, looseness=1.50] (24.center) to (23.center);
		\draw [style=object, in=-135, out=-120, looseness=1.50] (26.center) to (25.center);
		\draw [style=object, in=60, out=-105] (27.center) to (26.center);
		\draw [style=object, in=135, out=-75] (23.center) to (28.center);
		\draw [style=object, in=180, out=30] (29.center) to (30.center);
		\draw [style=object, in=0, out=0, looseness=0.75] (30.center) to (31.center);
		\draw (9.center) to (1.center);
		\draw [in=180, out=0] (0.center) to (39.center);
		\draw [in=360, out=180] (8.center) to (39.center);
		\draw [in=405, out=135] (41.center) to (40.center);
		\draw [in=225, out=-45] (43.center) to (42.center);
		\draw [draw=blue, in=210, out=-30] (46.center) to (45.center);
		\draw [draw=blue, dashed, in=150, out=30] (46.center) to (45.center);
		\draw [draw=blue, in=90, out=-180] (51.center) to (46.center);
		\draw [draw=blue, in=180, out=-90] (46.center) to (52.center);
		\draw [draw=orange, in=90, out=0] (51.center) to (45.center);
		\draw [draw=orange, in=360, out=-90] (45.center) to (52.center);
	\end{pgfonlayer}
\end{tikzpicture}
  \end{equation*}
  If  \(L_{2}\) is a link in \(Y_{2}\) and \(\Sigma\) an embedded framed oriented surface in \(X_{2}\) with \(\partial\Sigma = L_{1} \sqcup L_{2}\), the gluing map induces the morphism
  \begin{equation*}
    \SkLa(X_{2}, \Sigma) \colon \SkLa (X_{1}, L_{1}) \to \SkLa(X,L_{2}), \qquad
    (\Sigma_{1}, v_{1}) \mapsto
    (\Sigma_{1}\# \Sigma, v_{1})
  \end{equation*}
\end{example}

\begin{prop}[Gluing formula]\label{prop:gluing}
  The gluing map
  \begin{equation}
    \begin{aligned}
      \bigoplus_{\substack{T_{0} \subset Y,\\ \partial T_{0}=P}} \SkLa(X_{1}, T_{1} \cup_{P} T_{0}) \otimes \SkLa (X_{2}, -T_{0} \cup_{P}T_{2} ) &\to \SkLa(X, L),\\[-1\baselineskip] (\Sigma_{1}, v_{1}) \otimes (\Sigma_{2}, v_{2}) &\mapsto (\Sigma_{1}\# \Sigma_{2}, v_{1}\otimes v_{2})
    \end{aligned}
  \end{equation}
  is surjective.
\end{prop}
\begin{proof}
  Consider a lasagna filling of \((X, L)\).
  Applying an isotopy, we can ensure that it intersects \(Y\) transversely in some tangle \(T_{0}\) and the claim follows.
\end{proof}

\section{Connected-sum Formulas}\label{sec:connected-sum-formulas}

Recall that the lax monoidal functor \(Z\) is \emph{strict monoidal} if for every pair of links \(L_{1}\) and \(L_{2}\) the canonical map
\begin{equation*}
  \iota_{L_{1}, L_{2}} \colon Z(L_{1}) \otimes Z(L_{2}) \to Z(L_{1} \sqcup L_{2} )
\end{equation*}
is an isomorphism.

\begin{prop}\label{prop:monoidal-implies-morph-tensor-products}
  If \(Z\) is strict monoidal, then there exists an isomorphism
  \begin{equation}
    \begin{aligned}
      \Psi\colon \SkLa(X_{1}, L_{1}) \otimes \SkLa(X_{2}, L_{2}) & \to \SkLa(X_{1} \natural X_{2}, L_{1} \sqcup L_{2}), \\ (\Sigma_{1}, v_{1})\otimes (\Sigma_{2}, v_{2}) & \mapsto (\Sigma_{1} \sqcup \Sigma_{2}, v_{1}\otimes v_{2}).
    \end{aligned}
  \end{equation}
\end{prop}
\begin{proof}[Proof (sketch).]
  We may write \(X_{1} \natural X_{2}= X_{1} \cup I\times B^{3} \cup X_{2}\).
  Given a lasagna filling \((\Sigma,v)\in \SkLa(X_{1} \natural X_{2}, L_{1} \sqcup L_{2})\), we can isotope \(\Sigma\) so that it meets the cocore of the neck \(I\times B^{3}\) transversely and its input balls do not intersect the cocore.
  \begin{equation*}
    \begin{tikzpicture}
	\begin{pgfonlayer}{nodelayer}
		\node [style=none] (19) at (-0.35, 0.75) {};
		\node [style=none] (20) at (-1, 0.275) {};
		\node [style=none] (21) at (-0.55, -0.025) {};
		\node [style=none] (22) at (-0.35, 0.525) {};
		\node [style=none] (23) at (-0.625, 0.125) {};
		\node [style=none] (25) at (-0.15, 0.625) {};
		\node [style=none] (26) at (-0.4, 0.05) {};
		\node [style=none] (27) at (0, 2) {};
		\node [style=none] (28) at (0, -2) {};
		\node [style=none] (46) at (4, 0.975) {};
		\node [style=none] (47) at (4, -0.925) {};
		\node [style=none] (50) at (0, -0.75) {};
		\node [style=none] (51) at (0.75, -0.75) {};
		\node [style=none] (56) at (-0.5, 0.95) {};
		\node [style=none] (57) at (8.525, 0.25) {};
		\node [style=none] (58) at (8.25, -0.4) {};
		\node [style=none] (59) at (8.725, 0.25) {};
		\node [style=none] (60) at (9.025, -0.2) {};
		\node [style=none] (61) at (8.475, -0.4) {};
		\node [style=none] (62) at (8.875, -0.125) {};
		\node [style=none] (63) at (8.575, 0.05) {};
		\node [style=none] (64) at (8.375, -0.6) {};
		\node [style=none] (65) at (8.95, -0.35) {};
		\node [style=none] (66) at (8, 2) {};
		\node [style=none] (67) at (8, -2) {};
		\node [style=none] (68) at (6, 1) {};
		\node [style=none] (69) at (6, -1) {};
		\node [style=none] (81) at (2, 1) {};
		\node [style=none] (82) at (2, -1) {};
		\node [style=none] (87) at (7.5, 0.75) {};
		\node [style=none] (88) at (6.75, 0.75) {};
		\node [style=none] (89) at (3.925, 0.25) {};
		\node [style=none] (90) at (3.725, -0.5) {};
		\node [style=none] (91) at (8.05, -0.25) {};
		\node [style=none] (92) at (-1, 0.475) {};
		\node [style=none] (98) at (-0.8, 0.425) {};
		\node [style=none] (112) at (8.6, 0.25) {};
		\node [style=none] (132) at (3.75, 2.75) {};
		\node [style=none] (133) at (3.75, 1.25) {};
		\node [style=none] (135) at (3.75, 3.25) {cocore};
		\node [style=none] (136) at (0.25, -1.5) {$X_1$};
		\node [style=none] (137) at (8.75, -1.25) {$X_2$};
		\node [style=none] (138) at (9.5, 0.75) {$L_2$};
		\node [style=none] (139) at (-1.5, 0.75) {$L_1$};
		\node [style=none] (140) at (1, 0.25) {$\Sigma$};
		\node [style=none] (141) at (8.5, -0.85) {};
		\node [style=none] (142) at (8.625, 0.3) {};
		\node [style=none] (149) at (3.75, 0.2) {};
		\node [style=none] (150) at (3.75, -0.45) {};
		\node [style=none] (151) at (3.475, -0.025) {};
		\node [style=none] (152) at (3.475, -0.275) {};
		\node [style=none] (153) at (4, -0.075) {};
		\node [style=none] (154) at (4, -0.325) {};
		\node [style=none] (155) at (3.625, -0.025) {};
		\node [style=none] (156) at (3.825, -0.3) {};
		\node [style=none] (157) at (3.8, -0.175) {};
		\node [style=none] (158) at (3.875, -0.075) {};
		\node [style=none] (159) at (3.65, -0.25) {};
		\node [style=none] (160) at (3.65, -0.175) {};
		\node [style=none] (161) at (4.5, -1.5) {$K$};
		\node [style=none] (162) at (4.675, -1.25) {};
		\node [style=none] (163) at (4.25, -0.2) {};
	\end{pgfonlayer}
	\begin{pgfonlayer}{edgelayer}
		\draw [fill=orange, opacity=0.5, draw=none] (47.center)
			 to [in=-15, out=390] (46.center)
			 to [in=210, out=-195, looseness=1.50] cycle;
		\draw [style=object, in=-135, out=-120, looseness=1.50] (21.center) to (20.center);
		\draw [style=object, in=60, out=-105] (22.center) to (21.center);
		\draw [style=object, in=-15, out=-15, looseness=1.50] (25.center) to (26.center);
		\draw [in=180, out=-180, looseness=1.75] (27.center) to (28.center);
		\draw [draw=blue, in=-270, out=-270, looseness=1.75] (51.center) to (50.center);
		\draw [draw=blue, in=270, out=270, looseness=1.75] (51.center) to (50.center);
		\draw [draw=blue, in=225, out=-45] (50.center) to (51.center);
		\draw [dashed, draw=blue, in=120, out=60, looseness=0.75] (50.center) to (51.center);
		\draw [red, in=345, out=90] (50.center) to (21.center);
		\draw [style=object, in=165, out=-165, looseness=1.50] (58.center) to (57.center);
		\draw [style=object, in=45, out=30, looseness=1.50] (60.center) to (59.center);
		\draw [style=object, in=-150, out=15] (61.center) to (60.center);
		\draw [style=object, in=120, out=-15] (57.center) to (62.center);
		\draw [style=object, in=105, out=-120] (63.center) to (64.center);
		\draw [style=object, in=-75, out=-75, looseness=1.50] (64.center) to (65.center);
		\draw [in=0, out=0, looseness=1.75] (66.center) to (67.center);
		\draw [in=0, out=180] (66.center) to (68.center);
		\draw [in=0, out=180] (67.center) to (69.center);
		\draw (68.center) to (81.center);
		\draw (82.center) to (69.center);
		\draw [draw=blue, in=90, out=90, looseness=1.75] (88.center) to (87.center);
		\draw [draw=blue, in=-90, out=-90, looseness=1.75] (88.center) to (87.center);
		\draw [draw=blue, in=-45, out=-135] (87.center) to (88.center);
		\draw [dashed, draw=blue, in=60, out=120, looseness=0.75] (87.center) to (88.center);
		\draw [draw=red, in=180, out=15] (56.center) to (89.center);
		\draw [draw=red, in=180, out=45] (51.center) to (90.center);
		\draw [in=180, out=0] (27.center) to (81.center);
		\draw [in=180, out=0] (28.center) to (82.center);
		\draw [in=390, out=-15] (46.center) to (47.center);
		\draw [dashed, in=210, out=-195, looseness=1.50] (46.center) to (47.center);
		\draw [dashed, ->, in=105, out=-120, looseness=0.75] (132.center) to (133.center);
		\draw [style=object, in=105, out=75, looseness=1.50] (19.center) to (92.center);
		\draw [style=object, in=150, out=-75] (92.center) to (23.center);
		\draw [style=object, in=165, out=30] (98.center) to (25.center);
		\draw [draw=red, in=360, out=-150, looseness=0.50] (141.center) to (90.center);
		\draw [draw=red, in=180, out=0] (89.center) to (88.center);
		\draw [draw=red, in=105, out=0] (87.center) to (142.center);
		\draw [style=object, draw=green, in=0, out=0] (149.center) to (150.center);
		\draw [style=object, draw=green, in=180, out=-180, looseness=1.50] (151.center) to (152.center);
		\draw [style=object, draw=green, in=0, out=0, looseness=1.50] (153.center) to (154.center);
		\draw [style=object, draw=green, in=180, out=0] (155.center) to (156.center);
		\draw [style=object, draw=green, in=180, out=-180] (149.center) to (150.center);
		\draw [style=object, draw=green] (157.center) to (158.center);
		\draw [style=object, draw=green] (159.center) to (160.center);
		\draw [dashed, ->, in=-15, out=60, looseness=1.25] (162.center) to (163.center);
	\end{pgfonlayer}
\end{tikzpicture}
  \end{equation*}
  The intersection \(\Sigma\cap \mathrm{cocore}\) is a link \(K\).
  We now place a copy of \(B^{4}\) in the neck with \(K\) inside its interior.
  The cobordism \(C= I \times K \colon \emptyset \to K \sqcup \overline{K}\) allows us to define an element \(Z[C] 1 \in Z(K \sqcup \overline{K})\) and by strict monoidality we find there exist \(\{u_{i}\in Z(K)\}\) and \(\{ w_{i}\in Z ( \overline{K})\}\) such that
  \begin{equation}
    \iota^{-1}_{K, \overline{K}}(Z[C]1) = \sum_{i} u_{i} \otimes w_{i}  \in Z(K) \otimes Z(\overline{K}).
  \end{equation}
  We can now ``cut the neck'' as shown below \cite[Lemma~7.2]{MN22}
  \begin{equation*}
    \begin{tikzpicture}
	\begin{pgfonlayer}{nodelayer}
		\node [style=none] (18) at (-0.575, 0.625) {};
		\node [style=none] (19) at (0.35, 0.75) {};
		\node [style=none] (20) at (-0.6, 0.35) {};
		\node [style=none] (21) at (0.05, -0.1) {};
		\node [style=none] (22) at (0.3, 0.525) {};
		\node [style=none] (23) at (-0.1, 0.1) {};
		\node [style=none] (24) at (-0.35, 0.5) {};
		\node [style=none] (25) at (0.45, 0.625) {};
		\node [style=none] (26) at (0.225, -0.1) {};
		\node [style=none] (27) at (4.225, 0.625) {};
		\node [style=none] (28) at (3.3, 0.75) {};
		\node [style=none] (29) at (4.25, 0.35) {};
		\node [style=none] (30) at (3.6, -0.1) {};
		\node [style=none] (31) at (3.35, 0.525) {};
		\node [style=none] (32) at (3.75, 0.1) {};
		\node [style=none] (33) at (4, 0.5) {};
		\node [style=none] (34) at (3.2, 0.625) {};
		\node [style=none] (35) at (3.425, -0.1) {};
		\node [style=none] (36) at (4.325, -0.25) {};
		\node [style=none] (37) at (-0.775, 1.125) {};
		\node [style=none] (38) at (-0.75, -0.25) {};
		\node [style=none] (39) at (4.25, 1.125) {};
		\node [style=none] (40) at (6.875, 0.625) {};
		\node [style=none] (41) at (7.8, 0.75) {};
		\node [style=none] (42) at (6.85, 0.35) {};
		\node [style=none] (43) at (7.5, -0.1) {};
		\node [style=none] (44) at (7.75, 0.525) {};
		\node [style=none] (45) at (7.35, 0.1) {};
		\node [style=none] (46) at (7.1, 0.5) {};
		\node [style=none] (47) at (7.9, 0.625) {};
		\node [style=none] (48) at (7.675, -0.1) {};
		\node [style=none] (49) at (11.675, 0.625) {};
		\node [style=none] (50) at (10.75, 0.75) {};
		\node [style=none] (51) at (11.7, 0.35) {};
		\node [style=none] (52) at (11.05, -0.1) {};
		\node [style=none] (53) at (10.8, 0.525) {};
		\node [style=none] (54) at (11.2, 0.1) {};
		\node [style=none] (55) at (11.45, 0.5) {};
		\node [style=none] (56) at (10.65, 0.625) {};
		\node [style=none] (57) at (10.875, -0.1) {};
		\node [style=none] (58) at (10.875, -0.1) {};
		\node [style=none] (59) at (7.35, 1.1) {};
		\node [style=none] (60) at (7.675, -0.125) {};
		\node [style=none] (61) at (11.2, 1.1) {};
		\node [style=none] (62) at (5.25, 0.5) {$\to$};
		\node [style=none] (63) at (5.85, 0.5) {$\sum_{i}$};
		\node [style=none] (64) at (7.2, -0.25) {};
		\node [style=none] (65) at (6.1, 1.125) {};
		\node [style=none] (66) at (6.125, -0.25) {};
		\node [style=none] (67) at (7.375, 1.125) {};
		\node [style=none] (68) at (12.45, -0.25) {};
		\node [style=none] (69) at (11.1, 1.125) {};
		\node [style=none] (70) at (11.4, -0.25) {};
		\node [style=none] (71) at (12.375, 1.125) {};
		\node [style=none] (72) at (8.5, 0.5) {$u_i$};
		\node [style=none] (73) at (10, 0.5) {$w_i$};
		\node [style=none] (74) at (9.25, 0.5) {$\otimes$};
	\end{pgfonlayer}
	\begin{pgfonlayer}{edgelayer}
		\draw [style=object, in=105, out=75, looseness=1.50] (19.center) to (18.center);
		\draw [style=object, in=-135, out=-120, looseness=1.50] (21.center) to (20.center);
		\draw [style=object, in=60, out=-105] (22.center) to (21.center);
		\draw [style=object, in=135, out=-75] (18.center) to (23.center);
		\draw [style=object, in=165, out=30] (24.center) to (25.center);
		\draw [style=object, in=-15, out=-15, looseness=1.50] (25.center) to (26.center);
		\draw [style=object, in=75, out=105, looseness=1.50] (28.center) to (27.center);
		\draw [style=object, in=-45, out=-60, looseness=1.50] (30.center) to (29.center);
		\draw [style=object, in=120, out=-75] (31.center) to (30.center);
		\draw [style=object, in=45, out=-105] (27.center) to (32.center);
		\draw [style=object, in=15, out=150] (33.center) to (34.center);
		\draw [style=object, in=-165, out=-165, looseness=1.50] (34.center) to (35.center);
		\draw (36.center) to (38.center);
		\draw (37.center) to (39.center);
		\draw [style=object, in=105, out=75, looseness=1.50] (41.center) to (40.center);
		\draw [style=object, in=-135, out=-120, looseness=1.50] (43.center) to (42.center);
		\draw [style=object, in=60, out=-105] (44.center) to (43.center);
		\draw [style=object, in=135, out=-75] (40.center) to (45.center);
		\draw [style=object, in=165, out=30] (46.center) to (47.center);
		\draw [style=object, in=-15, out=-15, looseness=1.50] (47.center) to (48.center);
		\draw [style=object, in=75, out=105, looseness=1.50] (50.center) to (49.center);
		\draw [style=object, in=-45, out=-60, looseness=1.50] (52.center) to (51.center);
		\draw [style=object, in=120, out=-75] (53.center) to (52.center);
		\draw [style=object, in=45, out=-105] (49.center) to (54.center);
		\draw [style=object, in=15, out=150] (55.center) to (56.center);
		\draw [style=object, in=-165, out=-165, looseness=1.50] (56.center) to (57.center);
		\draw (64.center) to (66.center);
		\draw (65.center) to (67.center);
		\draw (68.center) to (70.center);
		\draw (69.center) to (71.center);
	\end{pgfonlayer}
\end{tikzpicture}
  \end{equation*}
  This provides a new representative of \((\Sigma, v)\) which is in the image of \(\Psi\), implying surjectivity.

  The above construction allows us to define an inverse for  \(\Psi\) whose well-definedness we omit.
\end{proof}

\begin{remark}\label{rmk:con-sum-variant}
  A similar claim holds for connected sums and disjoint unions.
  That is, there are isomorphisms
  \begin{align*}
    \SkLa(X_{1}, L_{1}) \otimes \SkLa(X_{2}, L_{2}) & \to \SkLa(X_{1} \# X_{2}, L_{1} \sqcup L_{2}),\\
    \SkLa(X_{1}, L_{1}) \otimes \SkLa(X_{2}, L_{2}) & \to \SkLa(X_{1} \sqcup X_{2}, L_{1} \sqcup L_{2}).
  \end{align*}
\end{remark}

\section{Recovering the original link homology theory}\label{sec:recovering-the-original-link-homology-theory}
One can think of skein lasagna modules as an extension of \(Z\) from an invariant of links in \(S^{3}\) to arbitrary \(3\)-manifolds \(Y\) with the caveat that it relies on a  (non-unique) ``ambient'' \(4\)-manifold \(X\) such that \(\partial X = Y\).
\medskip

Note that for any homology class \(v\in Z(L)\), we can define the lasagna filling \((I\times L, v)\) of \(B^{4}\) depicted below
\begin{equation*}
\begin{tikzpicture}
	\begin{pgfonlayer}{nodelayer}
		\node [style=none] (1) at (4.25, 0) {};
		\node [style=none] (3) at (2.75, 0) {};
		\node [style=none] (32) at (-0.25, 0) {};
		\node [style=none] (33) at (0.25, 0) {};
		\node [style=none] (35) at (2, -2.25) {};
		\node [style=none] (36) at (1.5, -1.25) {};
		\node [style=none] (38) at (2, 2.25) {};
		\node [style=none] (39) at (1.5, 1.25) {};
		\node [style=none] (40) at (3.5, 0.5) {};
		\node [style=none] (41) at (4, -0.25) {};
		\node [style=none] (42) at (4, 0.5) {};
		\node [style=none] (43) at (3.5, -0.25) {};
		\node [style=none] (44) at (3.85, 0.05) {};
		\node [style=none] (45) at (3.675, 0.175) {};
		\node [style=none] (47) at (1.8, 0.05) {};
		\node [style=none] (48) at (2.2, -0.3) {};
		\node [style=none] (49) at (2.2, 0.05) {};
		\node [style=none] (50) at (1.8, -0.3) {};
		\node [style=none] (51) at (2.075, -0.2) {};
		\node [style=none] (52) at (1.95, -0.075) {};
		\node [style=none] (53) at (3.55, -0.45) {};
		\node [style=none] (54) at (2.2, -0.425) {};
		\node [style=none] (55) at (2.175, 0.2) {};
		\node [style=none] (56) at (3.5, 0.65) {};
	\end{pgfonlayer}
	\begin{pgfonlayer}{edgelayer}
		\draw [draw=blue, in=180, out=90] (33.center) to (39.center);
		\draw [draw=blue, in=90, out=0] (39.center) to (3.center);
		\draw [draw=blue, in=0, out=-90] (3.center) to (36.center);
		\draw [draw=blue, in=270, out=180] (36.center) to (33.center);
		\draw [in=180, out=90] (32.center) to (38.center);
		\draw [in=90, out=0] (38.center) to (1.center);
		\draw [in=0, out=-90] (1.center) to (35.center);
		\draw [in=270, out=180] (35.center) to (32.center);
		\draw [draw=blue, dashed, in=405, out=135] (3.center) to (33.center);
		\draw [draw=blue, in=240, out=-60] (33.center) to (3.center);
		\draw [style=object] (45.center)
			 to [in=270, out=135] (40.center)
			 to [in=90, out=90] (42.center)
			 to [in=90, out=-90] (43.center)
			 to [in=270, out=-90] (41.center)
			 to [in=315, out=90] (44.center);
		\draw [style=object] (52.center)
			 to [in=270, out=135] (47.center)
			 to [in=90, out=90] (49.center)
			 to [in=90, out=-90] (50.center)
			 to [in=270, out=-90] (48.center)
			 to [in=315, out=90] (51.center);
		\draw [draw=orange] (55.center) to (56.center);
		\draw [draw=orange] (53.center) to (54.center);
	\end{pgfonlayer}
\end{tikzpicture}
\end{equation*}
Depending on properties of \(Z\) this gives rise to an isomorphism between \(Z(L)\) and \(\SkLa(B^{4}, L)\).

\begin{lemma}\label{lem:naive-extension}
  If \(Z\) is a lasagna algebra in the sense of \cite[Definition~5.1]{MWW22}, there is an isomorphism
  \begin{equation}
    \phi_{L} \colon Z(L) \to \SkLa(B^{4}, L), \qquad v \mapsto (I\times L, v)
  \end{equation}
  for each link \(L\) whose inverse \(\SkLa(B^{4}, L)\to Z(L)\) is defined by \((\Sigma,v)\mapsto Z(\Sigma)v\), where we consider \(\Sigma\) as an appropriate cobordism and use the extension of \(Z\) given in Equation~\eqref{eq:extension-of-functor}.
\end{lemma}
\begin{proof}
  The well-definedness of our candidate inverse \(\phi_{L}^{-1}\colon \SkLa(B^{4}, L) \to Z(L)\) follows from \(Z\) being a lasagna algebra.
  Moreover, \(\phi_{L}^{-1}\phi_{L}=\mathrm{id}\) follows directly from the definitions, and it remains to show \(\phi_{L}\phi_{L}^{-1}=\mathrm{id}\).
  Consider a lasagna filling \((\Sigma, v)\).
  By inserting a large enough copy of \(B^{4}\), we can cut \(\Sigma\) into \(L\times I\) and some \(\Sigma_{0}\) such that
  \((\Sigma, v) = (L\times I, Z(\Sigma_{0})v)\) as indicated below.
  \begin{equation*}
    \begin{tikzpicture}
	\begin{pgfonlayer}{nodelayer}
		\node [style=none] (40) at (6.65, -0.175) {};
		\node [style=none] (41) at (5.9, -0.175) {};
		\node [style=none] (42) at (7.425, -1.15) {};
		\node [style=none] (43) at (6.675, -1.15) {};
		\node [style=none] (44) at (6.75, 0.25) {};
		\node [style=none] (45) at (7.75, 0.25) {};
		\node [style=none] (46) at (7, 0.325) {};
		\node [style=none] (47) at (7.5, 0.325) {};
		\node [style=none] (48) at (9.75, 0) {};
		\node [style=none] (49) at (8.5, 0) {};
		\node [style=none] (50) at (5.25, 0) {};
		\node [style=none] (51) at (5.5, 0) {};
		\node [style=none] (52) at (7.5, -2.25) {};
		\node [style=none] (53) at (7, -1.5) {};
		\node [style=none] (54) at (7.5, 2.25) {};
		\node [style=none] (55) at (7, 1.5) {};
		\node [style=none] (56) at (9, 0.5) {};
		\node [style=none] (57) at (9.5, -0.25) {};
		\node [style=none] (58) at (9.5, 0.5) {};
		\node [style=none] (59) at (9, -0.25) {};
		\node [style=none] (60) at (9.35, 0.05) {};
		\node [style=none] (61) at (9.175, 0.175) {};
		\node [style=none] (68) at (9.05, -0.45) {};
		\node [style=none] (69) at (9.075, -0.45) {};
		\node [style=none] (70) at (8.175, 0.9) {};
		\node [style=none] (71) at (9, 0.65) {};
	\end{pgfonlayer}
	\begin{pgfonlayer}{edgelayer}
		\draw [in=90, out=90, looseness=1.50] (41.center) to (40.center);
		\draw [in=270, out=-90, looseness=1.50] (41.center) to (40.center);
		\draw [in=210, out=-30] (41.center) to (40.center);
		\draw [dashed, in=150, out=30] (41.center) to (40.center);
		\draw [in=90, out=90, looseness=1.50] (43.center) to (42.center);
		\draw [in=270, out=-90, looseness=1.50] (43.center) to (42.center);
		\draw [in=210, out=-30] (43.center) to (42.center);
		\draw [dashed, in=150, out=30] (43.center) to (42.center);
		\draw [draw=orange, in=75, out=-30, looseness=0.75] (40.center) to (43.center);
		\draw [draw=orange, in=150, out=30] (44.center) to (45.center);
		\draw [draw=orange, in=225, out=-45] (46.center) to (47.center);
		\draw [draw=blue, in=180, out=90] (51.center) to (55.center);
		\draw [draw=blue, in=90, out=0] (55.center) to (49.center);
		\draw [draw=blue, in=0, out=-90] (49.center) to (53.center);
		\draw [draw=blue, in=270, out=180] (53.center) to (51.center);
		\draw [in=180, out=90] (50.center) to (54.center);
		\draw [in=90, out=0] (54.center) to (48.center);
		\draw [in=0, out=-90] (48.center) to (52.center);
		\draw [in=270, out=180] (52.center) to (50.center);
		\draw [draw=blue, dashed, in=405, out=135] (49.center) to (51.center);
		\draw [draw=blue, in=240, out=-60] (51.center) to (49.center);
		\draw [style=object] (61.center)
			 to [in=270, out=135] (56.center)
			 to [in=90, out=90] (58.center)
			 to [in=90, out=-90] (59.center)
			 to [in=270, out=-90] (57.center)
			 to [in=315, out=90] (60.center);
		\draw [draw=orange] (70.center) to (71.center);
		\draw [draw=orange, in=180, out=75] (42.center) to (69.center);
		\draw [draw=orange, in=165, out=90] (41.center) to (70.center);
	\end{pgfonlayer}
\end{tikzpicture}
  \end{equation*}
  Now, a direct computation shows
  \begin{equation*}
    \phi_{L}\phi_{L}^{-1}(\Sigma,v)
    = \phi_{L}\phi_{L}^{-1}(L \times I,Z(\Sigma_{0})v)
    = \phi_{L}(Z(\Sigma_{0})v)
    = (L \times I,Z(\Sigma_{0})v)
    =(\Sigma,v). \qedhere
  \end{equation*}
\end{proof}
Indeed, the maps constructed above give rise to a natural isomorphism between \(Z\) and its skein lasagna modules.
\begin{prop}\label{prop:functorial-relation-between-skein-and-z}
  If \(f \colon L_{1}\to L_{2}\) is a framed link cobordism, there is a commutative square:
  \begin{equation}
    \begin{tikzcd}[ampersand replacement=\&,cramped]
      {Z(L_1)} \&\& {Z(L_2)}
      \\\\
      {\SkLa(B^4, L_1)} \&\& {\SkLa(B^4,L_2)}
      \arrow["{\text{gluing }f}", from=3-1, to=3-3]
      \arrow["{\phi_{L_1}}"', from=1-1, to=3-1]
      \arrow["{\phi_{L_2}}", from=1-3, to=3-3]
      \arrow["{Z(f)}", from=1-1, to=1-3]
    \end{tikzcd}
  \end{equation}
\end{prop}

%% file: talks/3-1/3-1.tex
\textit{Talk by Ayodeji Lindblad, notes by Luuk Stehouwer.}
\bigskip






The goal of this lecture is to describe how $\mathcal{S}_0^Z(X)$ changes when attaching handles to $X$.
We will focus on $Z$ being $\mathfrak{gl}_2$ homology for simplicity, though much can be said in higher generality.
We will define cabled Khovanov Rozansky homology later in the lecture. First, let us briefly recall how handle attachments work.

\section{Handle basics}

The idea is similar to CW complexes: build the (compact connected) $4$-manifold $X$ with boundary from $4$-balls, $3$-balls, etc.
Since $k$-balls for $k <4$ are not $4$-manifolds we need to thicken them a little bit and we then call them $k$-handles.
More precisely, a (four-dimensional) \emph{$k$-handle} is the space $D^k \times D^{4-k}$ (manifold with corners).
We then build more exciting $4$-manifolds with boundary by starting with $D^4$ and gluing $\partial D^k \times D^{4-k}$ to the boundary.
This boundary is $\partial D^4 = S^3$ at first, but later we attach it to the boundary $\partial X'$ of the $4$-manifold $X'$ we built so far. 

Since $\partial D^k = S^{k-1}$, we need to embed $S^{k-1} \times D^{4-k}$ in our current manifold $\partial X'$ to attach a $k$-handle.
By pushing off a small neighborhood of the normal bundle, it suffices to identify a smoothly embedded framed $S^{k-1}$ instead.

\begin{example}
A $1$-handle $D^1 \times D^3$ is attached at two points $S^0$ which are trivially normally framed.
A $2$-handle $D^2 \times D^2$ is attached at a framed knot $S^1$.
\end{example}

It's easier to draw handle attachments in three dimensions, where a $1$-handle really looks like attaching a handle in the sense of a solid handle (say to a solid cup seen as a $3$-ball), and a $2$-handle looks like an igloo.

\begin{remark}
    The role of framings in attaching handles is different than the role of framings in link homologies.
\end{remark}

The \emph{core} of a $k$-handle is the subset $D^k \times \{0\} \subseteq D^k \times D^{4-k}$.
The \emph{re}\footnote{Some people refer to the `re' as `cocore', but this terminology is redundant by duality.} is the subset $\{0\} \times D^{4-k} \subseteq D^k \times D^{4-k}$.

\section{Handles, skein lasagna and cabling}

Our goal is to follow work of Manolescu--Neithalath~\cite{MN22} and show that 
\begin{enumerate}
    \item $\mathcal{S}_0^2(X) \cong \mathcal{S}_0^2(X \cup h_4)$
    \item $\mathcal{S}_0^2(X) \to \mathcal{S}_0^2(X \cup h_3)$ is surjective
    \item $\mathcal{S}_0^2(B^4 \cup_K h_2) \cong \underline{KhR}_2(K)$, the cabled Khovanov Rozansky homology of the framed knot $K$.
\end{enumerate}
Here $h_k$ denotes a $k$-handle.

Let $X$ be a $4$-manifold with boundary and $X'$ the result of attaching a $k$-handle.
Recall from previous lectures that the inclusion map $i\colon X \hookrightarrow X'$ induces a map
\[
i_* \colon \mathcal{S}^2_0(X) \to \mathcal{S}^2_0(X').
\]

The proof of point 2 is relatively easy:

\begin{prop}
Suppose $k =3$ or $4$. 
Then $i_*$ is surjective.
\end{prop}
\begin{proof}
We focus on $k = 3,4$. 
Since the dimension of the re is $4-k$, we have 
\[
2+\dim(\mathrm{re}) = 2 + (4-k) < 4.
\]
Therefore a surface in a filling of $X'$ can be isotoped away from the re and then pushed into $X$.
So any filling in $X'$ can be isotoped to one in $X$.
The input balls can also be moved into $X$ after shrinking them if necessary.
Recall that in $\mathcal{S}^2_0(X) := \mathcal{S}^2_0(X, \emptyset)$ the link in the boundary of $X$ is taken to be empty and so lasagna fillings are given by input balls $B_i$ and surfaces $\Sigma$ with boundary contained in $\bigsqcup_i \partial B_i$.
\end{proof}

This proves point 2 and surjectivity of point 1.
To show point 1, we therefore only need to show

\begin{lemma}
If $k = 4$, then $i_*$ is injective.
\end{lemma}
\begin{proof}
Consider an isotopy between $\Sigma^2 \subseteq X'$ and $\tilde{\Sigma}^2 \subseteq X'$.
We can view it as a $3$-dimensional submanifold $F$ of $X' \times I$.
Now since $k = 4$ we have that $3+(4-k+1) < 4+1$ and so $F$ intersects the re cross $I$ transversally.
Therefore $F$ is isotopic to a $3$-manifold in $(X' \setminus \mathrm{re}) \times I$.
We can arrange that it is still an isotopy between $\Sigma$ and $\tilde{\Sigma}$ (this requires some work but can be done).
We see that any surface isotopy in $X'$ can be done in $X$ and hence $i_*$ is injective.
\end{proof}

The rest of the lecture concerns the proof of point 3.
So take $X = B^4$ and $k = 2$.
Then both core and re are $D^2$.
The boundary of the core is thus some framed knot $K$.
The pushoff of the knot into the core has some linking number $n$ with $K$.
Note that this linking number is related to this normal framing.

\begin{definition}
The resulting handle attachment $X_n(K) := X'$ is called the \emph{$n$-trace} of the knot $K$.   
\end{definition}

Let $F = (\Sigma, \{(B_i,v_i)\})$ be a filling of $X_n(K)$, i.e. a generator of the lasagna skein module.
Recall that here $\Sigma \subseteq X_n(K)$ is an embedded surface with boundary lying on the $B_i$.
By a transversality argument we can assume the $B_i$ to lie inside $X$ and we can combine them into a single ball $B$.
We can also arrange that $\Sigma$ intersects transversally with the re.
Therefore around the re $\Sigma$ will look like a bunch of parallel sheets looking like $K$.
These can be extended to be of the form $I \times$ some disjoint copies of $K$ all the way to the $4$-ball.
The intersection $\Sigma \cap \partial B$ is thus a link $K(k_+, k_-)$ consisting of $k_-$ copies of $K$ with opposite orientation and $k_+$ copies with the same orientation.
This type of construction is called a cabling:

\begin{definition}
The \emph{cable} of a framed knot is a sort of doubling of the knot. 
You create the second copy by moving an epsilon bit into the direction of the first vector of the framing of the normal bundle.
\end{definition}

We thus get a cobordism from $\bigcup_i \partial B_i \cap \Sigma$ to $K(k_+,k_-)$.
We obtain an element $\phi(F)$ of $KhR_2(K(k_+,k_-))$.
However, this element $\phi(F)$ is not well defined as an element of $\mathcal{S}^2_0(X_n(K))$ as we did make some choices in the isotopy/transversality arguments:

\begin{enumerate}[(a)]
    \item We could have braided together the sheets of $\Sigma$ (ordered them in different ways) to obtain a different filling $\phi(\tilde{F})$. This would change $\phi(F)$ by the map on $KhR_2(K(k_+,k_-))$ induced by the braiding cobordism $\mathcal{B}$, i.e. $\phi(\tilde{F}) = (\mathcal{B})_*(\phi(F))$.
\item We can introduce two parallel $2$-spheres. This adds a pair of opposite orientation sheets to $\Sigma$ and thus changes $\phi(F)$ by a map $KhR_2(K(k_+,k_-)) \to KhR_2(K(k_++1,k_-+1))$.
\end{enumerate}

However, the difference $\alpha = k_+ - k_-$ stays the same, and there is a homological reason for this. 
Indeed, it corresponds to the element $[\Sigma]$ of homology $H_2(X_n(K)) \cong \mathbb{Z}$.
This element stays the same for any filling equivalent to $F$.
Indeed, we have seen that $\mathcal{S}_0^Z(X,L)$ is graded by $\alpha \in H_2^L(X)$ in Section \ref{sec:grading} (the \emph{homology class (or skein) grading}).

We can thus characterize ``non well definedness" as follows.
Any Khovanov-Rozansky labeling $\phi(\tilde{F})$ for $\tilde{F} \in [F]$ does live in 
\[
\bigoplus_{r \in \mathbb{N}} KhR_2(K(r+\alpha_+,r+\alpha_-))
\]
where $\alpha_+ = \max\{\alpha, 0\}$ and $\alpha_- = \max\{-\alpha, 0\}$.
In other words, we are just looking at those $K(k_+,k_-)$ for which the difference between $k_+$ and $k_-$ is $\alpha$.

Next we observe that the subsets $\phi([F])$ are disjoint and hence define an equivalence relation $\sim_\phi$ on $\bigoplus_{r \in \mathbb{N}} KhR_2(K(r+\alpha_+,r+\alpha_-))$.
This equivalence relation is generated by the two choice ambiguities described above.

To show this, pick $v = \phi(\tilde{F})$ for $\tilde{F} \in [F]$.
Then there exist $\tilde{k}_{\pm}$ such that $v \in KhR_2(K(\tilde{k}_+, \tilde{k}_-))$.
We define a filling $F_v$ associated to $v$ as follows.
Define the surface $\Sigma_{\tilde{k}_{\pm}}$ by $\tilde{k}_{\pm}$ copies of a $\pm$-oriented core.
We then see that $[F_v] = [F] \in \mathcal{S}^2_0(X_n(K), \alpha)$.
Hence we can recover $[F]$ from any $v \in \phi([F])$.

It follows from the observations until now that $\mathcal{S}_0^2(X_n(K), \alpha)$ is isomorphic to $\underline{KhR}_2(K,\alpha)$, where $\underline{KhR}_2(K,\alpha)$ is defined as follows.

\begin{definition}
    The \emph{cabled Khovanov-Rozansky homology} of $(K,\alpha)$ 
    is
    \[
    \underline{KhR}_2(K,\alpha) := \bigoplus_{r \in \mathbb{N}} KhR_2(K(r+\alpha_+,r+\alpha_-))\{-(2r+|\alpha|)\}/\sim_\phi.
    \]
\end{definition}

So in $\underline{KhR}_2(K,\alpha)$ we don't know the exact knot in the boundary, we just know it is some sort of cable of $K$.

\begin{remark}
The grading shift in the above is the same grading shift we talked about yesterday; we need to shift the quantum grading by the Euler characteristic to make this into a graded theory.
In this way maps in the colimit are of degree zero.    
\end{remark}

%% file: talks/3-2/3-2.tex
\textit{Talk by Livio Ferretti, notes by Max Demirdilek.}
\bigskip

\noindent In this lecture, we prove a vanishing result for skein lasagna modules.
\vspace{-0.4cm}
\section{Thurston--Bennequin numbers}
We need the following notions coming from contact geometry and its intersection with knot theory. For background on contact geometry, see, for instance, \cite[\S 1]{Geiges}.

\begin{definition}
  The \emph{standard contact structure} on $\mathbb{R}^3$ is the two-plane distribution given by the kernel of the one-form $dz - y dx$.
\end{definition}

\begin{definition}
     A \emph{Legendrian link (in standard contact $\mathbb{R}^3$)} is a link in $\mathbb{R}^3$ which is everywhere tangent to the standard contact structure. A \emph{Legendrian isotopy} is a smooth isotopy through Legendrian links.
\end{definition}

\begin{figure}[ht]
\begin{minipage}{0.47\textwidth}
\centering
\includegraphics[scale=0.08]{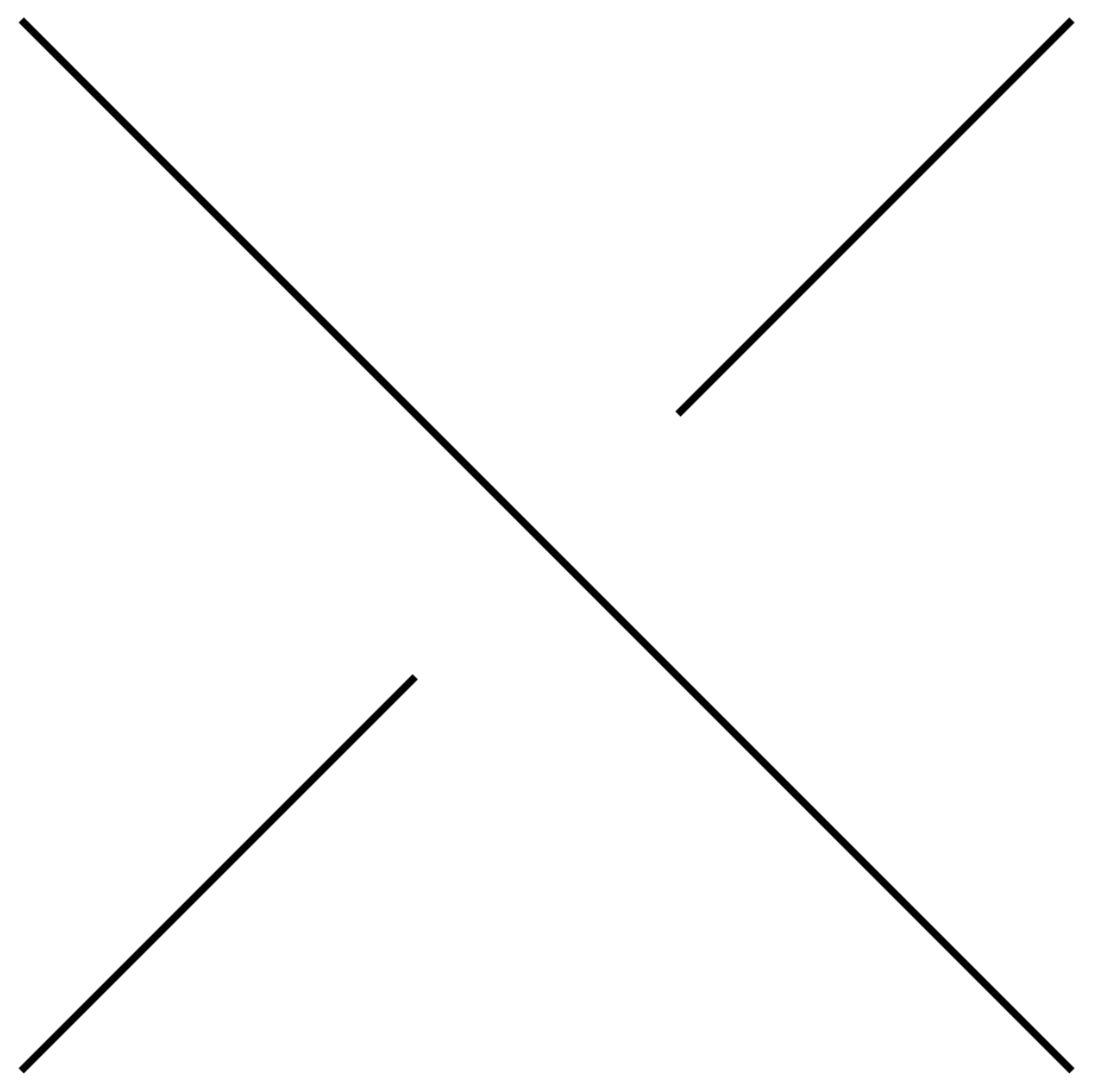}
\caption{Admissible crossing.}
\label{fig:crossing}
\end{minipage}
\hfill
\begin{minipage}{0.47\textwidth}
\centering
\includegraphics[scale=0.101]{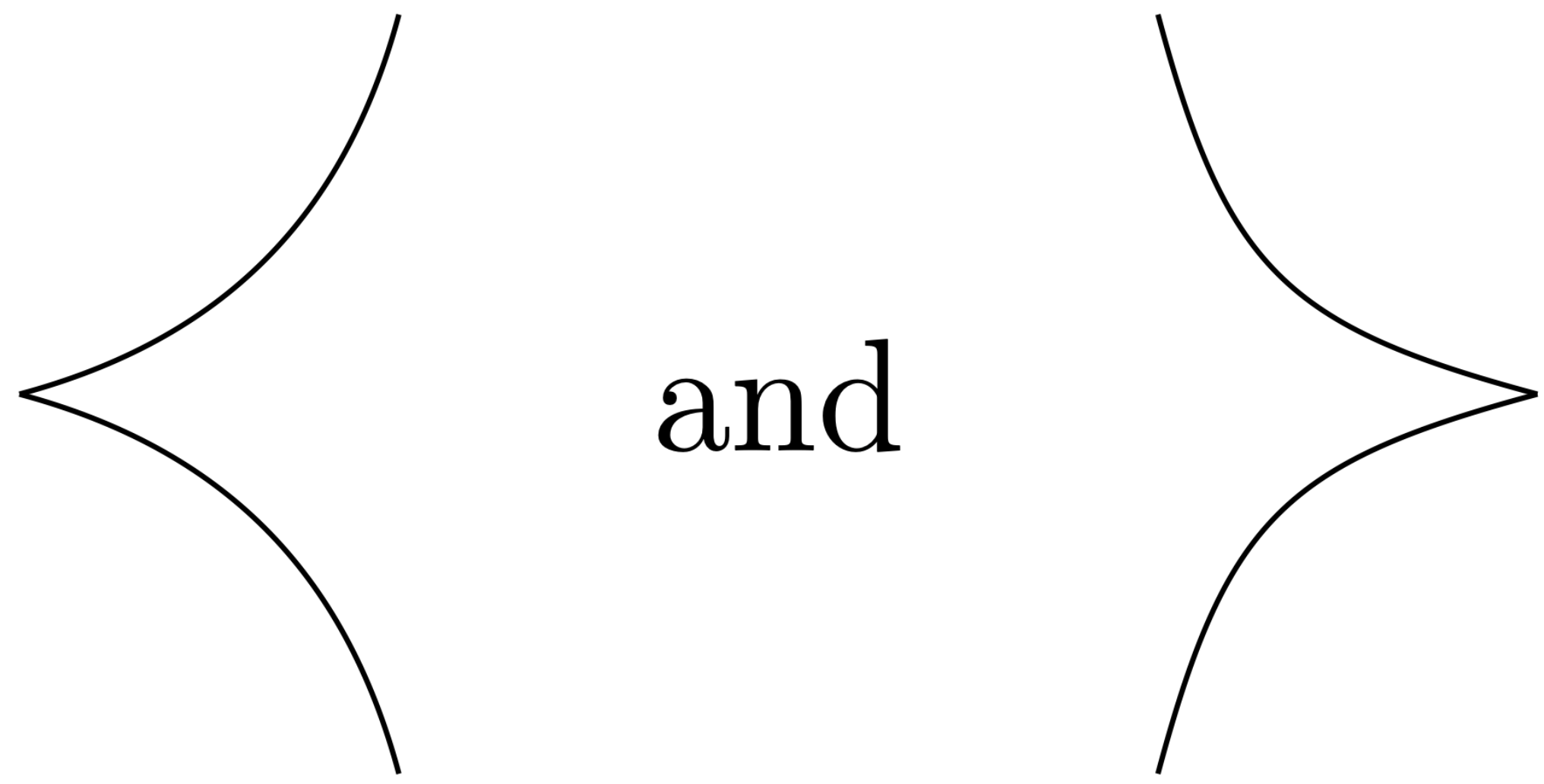}
\caption{Semicubical cusps.}
\label{fig:cusps}
\end{minipage}
\end{figure}

Legendrian links can be studied through their projection onto the $xz$-plane. 
These projections can always be resolved into a link diagram of the following form:
\begin{definition}\label{def: front}
Let $L$ be a Legendrian link. We call a link diagram $F$ of $L$ a \emph{front} if it satisfies the following two assumptions:
\begin{enumerate}
    \item At each crossing, the more negatively sloped strand passes over the other strand (Figure \ref{fig:crossing}).
    \item It has no vertical tangencies, only semicubical cusps (Figure \ref{fig:cusps}).
\end{enumerate}
\end{definition}

\begin{remark}
    For an oriented Legendrian link, the definition of an \emph{oriented front} is analogous. 
\end{remark}

Since every link $L\subset S^3$ can be represented in $S^3\setminus \{p\}\cong \mathbb{R}^3$ for a suitable point $p\notin L$, we can study (oriented) Legendrian representatives of $L$ using the standard contact structure on $\mathbb{R}^3$.

\begin{definition}\label{def:tb-number}
Let $L \subset S^3$ be an oriented Legendrian link, and let $F$ be an oriented front of $L$. The integer
\begin{equation}
    tb(F) \;:=\; w(F) - c(F)
\end{equation}
is called the \emph{Thurston--Bennequin number} of $F$. Here, $w(F)$ denotes the \emph{writhe} of $F$ and $c(F)$ equals half of the number of cusps in $F$.
\end{definition}

\begin{figure}[ht]
\centering
\includegraphics[scale=0.15]{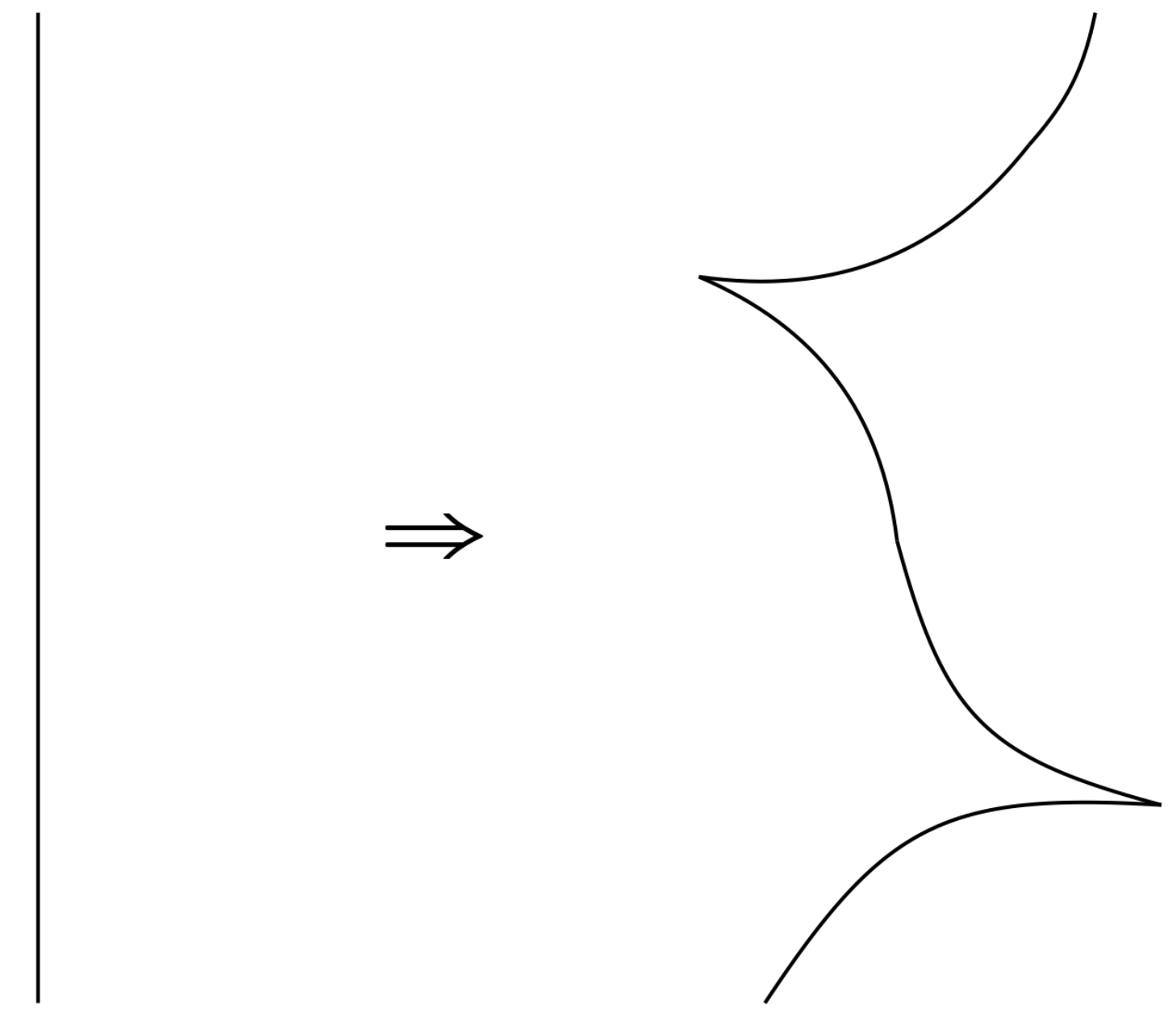}
\caption{Introducing a zig-zag.}
\label{fig:zig-zag}
\end{figure}

Let $L$ be an oriented link, and let $M_L\subset \mathbb{Z}$ be the set of Thurston--Bennequin numbers of fronts representing $L$.
\begin{remark}\label{rem:TB number}
    \begin{enumerate}
        \item The set $M_L$ is unbounded below: Replacing any vertical strand by a zig-zag, as in Figure \ref{fig:zig-zag}
        , decreases the Thurston--Bennequin number by $1$. In particular, the Thurston--Bennequin number is not invariant under ambient isotopy. It is invariant under Legendrian isotopy, however.
        \item The set $M_L$ is bounded above: Let $F$ be a front representing $L$. For any Seifert surface $\Sigma$ of $L$, \emph{Bennequin's inequality} \cite{Ben} states that 
        \begin{equation}\label{eq:Bennequins inequality}
        tb(F)\;\leq\; -\chi(\Sigma),
        \end{equation}
        where $\chi(\Sigma)$ denotes the Euler characteristic of $\Sigma$. See, for example, \cite{Ng2} for an overview and references to various proofs of this inequality.
    \end{enumerate}
\end{remark}

Bennequin’s inequality \eqref{eq:Bennequins inequality} ensures that the following definition is meaningful:

\begin{definition}\label{def:TB-number}
For an oriented Legendrian link $L\subset S^3$, we call the maximum of the set $M_L$ the \emph{maximal Thurston--Bennequin number} of $L$.
\end{definition}

\section{Connection to Khovanov homology}
Thurston--Bennequin numbers are related to Khovanov homology:

\begin{theorem}\label{thm: Ng-Thm}(\cite[Thm. 1]{Ng05}).
    For an oriented link $L\subset S^3$, the Khovanov homology $\operatorname{Kh}^{h,q}(L)$ is supported in the region \[TB(L)\;\leq\; q-h \;\leq\;-TB(-L),\] 
    where $q$ is the quantum grading, $h$ is the homological grading, and $-L$ denotes the mirror link.
\end{theorem}

The proof of Theorem \ref{thm: Ng-Thm} is the focus of this subsection. Every link is ambient isotopic to a Legendrian link, and hence admits a front. To each \emph{oriented} front $F$, we associate the Khovanov complex $\operatorname{CKh(F)}$, whose homology is Khovanov homology. We define a new grading on $\operatorname{CKh(F)}$ by collapsing the bigrading $(h,q)$ to an integer grading $q-h$ via
    \begin{equation}
        (q-h)(v)\;:=\;p(v)+w(F).
    \end{equation}
Here, $w$ is again the writhe, $v$ is a tensor product of vectors $v_{\pm}$, one for each component in a resolution of the front, and $p(v_{\pm})=\pm 1$. With respect to this grading, the homology of $\operatorname{CKh(F)}$ is an invariant of the link. Let $\operatorname{CKh_{sh}(F)}$ be the shifted complex with the grading $\lvert v \rvert=p(v)$.
    Observe that $\operatorname{CKh_{sh}}(F)$ and $\operatorname{HKh_{sh}}(F)$ are independent of the orientation of $F$. Moreover,
    \begin{equation}\label{eq:shift and writhe}
      \operatorname{HKh^{\ast}}(F)\;=\;\operatorname{HKh}^{\ast - w(F)}_{\text{sh}}(F).  
    \end{equation}

The following proposition directly implies Theorem \ref{thm: Ng-Thm}.

\begin{prop}\label{prop: homol vanish}
    The homology $\operatorname{HKh}^{d}_{\text{sh}}(F)$ vanishes for all degrees $d <-c(F)$.   
\end{prop}
    
We prepare the proof of Proposition \ref{prop: homol vanish}. Any unoriented front $F$ and any crossing $p$ of $F$ yields two new fronts $\operatorname{Res}_0(F,p)$ and $\operatorname{Res}_1(F,p)$ obtained by resolving the crossing $p=$
\raisebox{-0.05in}{\includegraphics[width=0.2in]{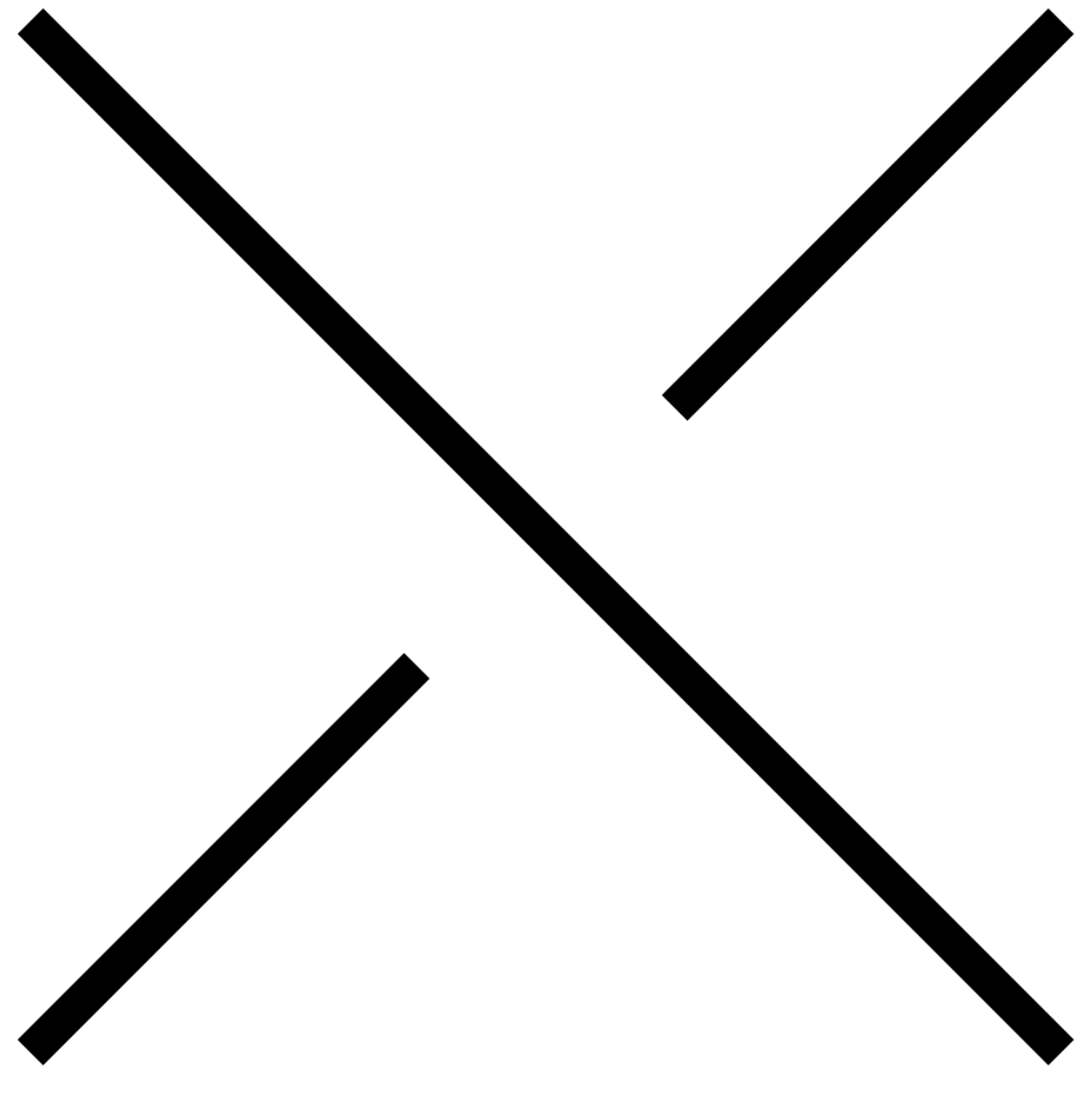}}
by
\raisebox{-0.05in}{\includegraphics[width=0.2in]{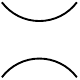}}
and
\raisebox{-0.05in}{\includegraphics[width=0.2in]{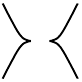}},
respectively. We have $c(F)=c(\operatorname{Res}_0(F,p))=c(\operatorname{Res}_1(F,p))-1$.

\begin{lemma}\label{lem:exact triangle}
There is an exact triangle

\begin{center}
\begin{tikzcd}
\operatorname{HKh_{sh}}(\operatorname{Res}_0(F,p)) \arrow[rr]  &        &\operatorname{HKh_{sh}}(\operatorname{Res}_1(F,p)) \arrow[ld] \\
            & \operatorname{HKh_{sh}}(F), \arrow[lu]             
\end{tikzcd}
\end{center}

\noindent where the top map lowers the degree by $1$ and the other maps preserve the degree.
\end{lemma}
\begin{proof}
This follows immediately from the short exact sequence of chain complexes
\begin{equation}
    0 
    \to \operatorname{CKh_{sh}\big(\operatorname{Res}_1(F,p)\big)} 
    \to \operatorname{CKh_{sh}(F)}
    \to \operatorname{CKh_{sh}(\operatorname{Res}_0(F,p))} 
    \to 0.
\end{equation}
\end{proof}

\begin{figure}[H]
\begin{minipage}{0.47\textwidth}
\centering
\includegraphics[scale=0.24]{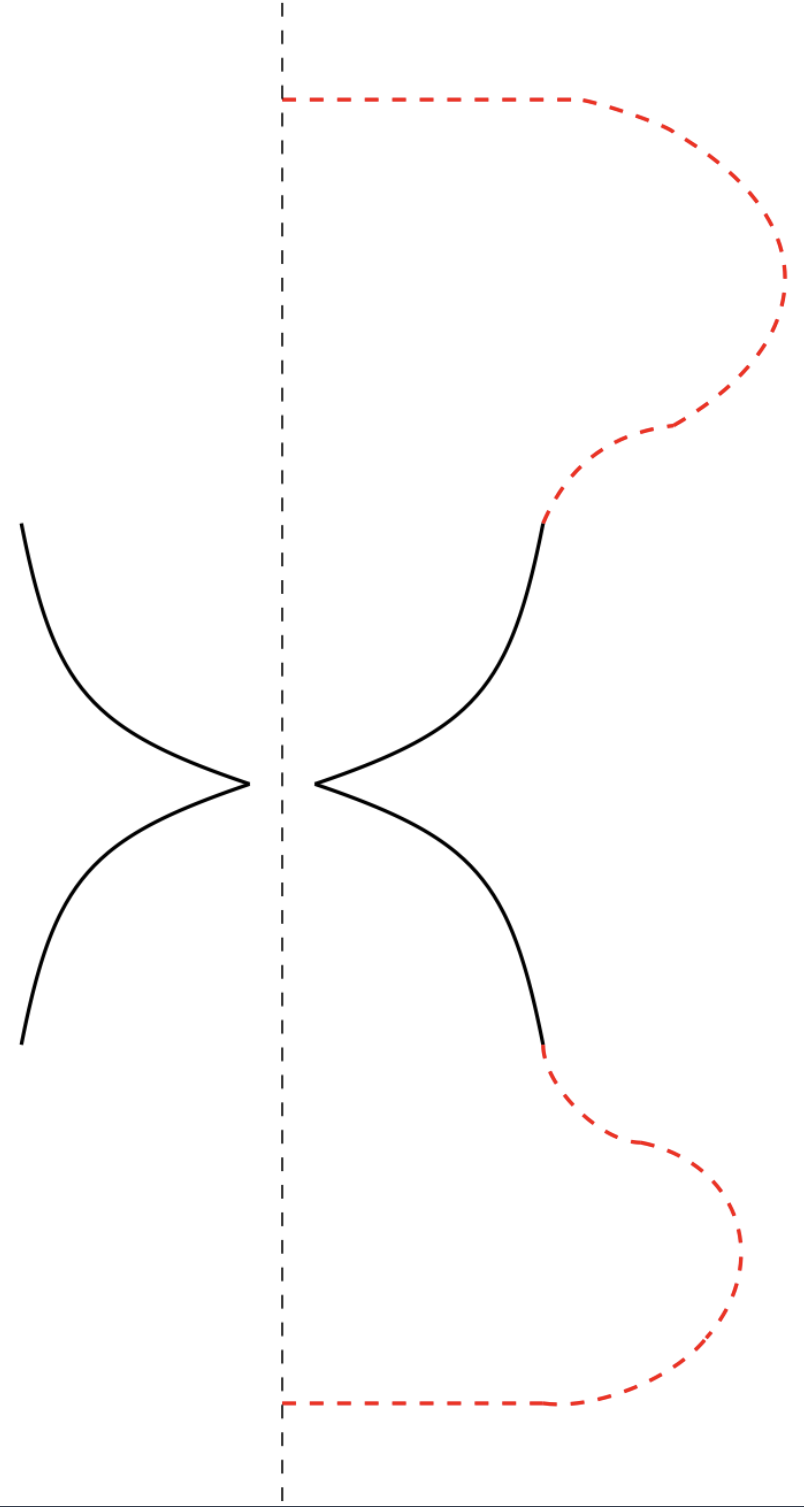}
\caption{Case 2: schematic sketch of $\operatorname{Res}_1(F,p)$, locally to the right of the resolved crossing $p$.}
\label{fig:case2}
\end{minipage}
\hfill
\begin{minipage}{0.47\textwidth}
\centering
\includegraphics[scale=0.6]{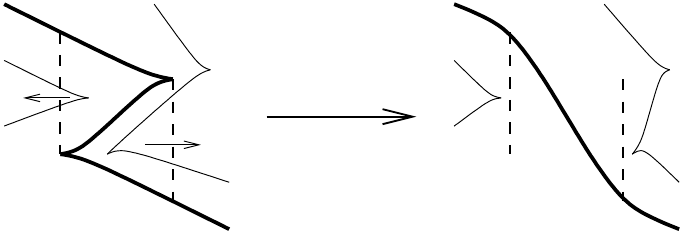}
\caption{Case 2: eliminating a zig-zag. Image taken from \cite{Ng05}.}
\label{fig:case2-elim}
\end{minipage}
\end{figure}

The following result is a direct consequence of Lemma \ref{lem:exact triangle}.
\begin{corollary}\label{cor:HKsh vanishes}
    If $\operatorname{HKh}_{\text{sh}}^{d}(\operatorname{Res}_i(F,p))=0$ for $i=0,1$, then $\operatorname{HKh}_{\text{sh}}^{d}(F)=0$.
\end{corollary}
We can now prove Proposition \ref{prop: homol vanish}:
\begin{proof}
The proof proceeds by induction on the number of crossings of $F$.

\medskip
    
\noindent\textbf{\textit{Base case.}}
If $F$ has no crossings, it is an unlink of $n$ components, where $n\leq c(F)$. The Khovanov homology $\operatorname{HKh}(F)$ is thus supported in degrees between $-n$ and $n$. Since $w(F)=0$, we conclude with Equation \eqref{eq:shift and writhe} that
\begin{equation}
   \operatorname{HKh}_{\text{sh}}^{d}(F)\;\cong\;\operatorname{HKh}^{d}(F)\;\cong\;0,
\end{equation}
for $d < -c(F)\leq -n$.

\medskip

\noindent\textbf{\textit{Induction step.}}
Let $F$ have $1$ or more crossings, and let $p$ be the rightmost crossing in $F$.

\textit{Case 1.} If the two strands emanating from the right of $p$ meet at a cusp (Figure \ref{fig:fish}), then $F$ is obtained from $\operatorname{Res}_0(F,p)$ by a (topological) Reidemeister move (I). Consequently, 
\begin{equation}\label{eq:Res0 vs HKh}
\operatorname{HKh^{\ast}}(F)
\;\cong\; 
\operatorname{HKh^{\ast}}(\operatorname{Res}_0(F,p)),
\end{equation}
for all degrees $\ast$. Choosing any orientation of $F$ and thus inducing one on $\operatorname{Res}_0(F,p)$,
\begin{equation}\label{eq:writhe Res0 vs F}
w(F)\;=\;w(\operatorname{Res}_0(F,p))-1.
\end{equation}
Isomorphism \eqref{eq:Res0 vs HKh} and Equation \eqref{eq:writhe Res0 vs F} now imply
\begin{equation}
\operatorname{HKh}^{d}_{\text{sh}}(F)\;\cong\; \operatorname{HKh}^{d-1}_{\text{sh}}(\operatorname{Res}_0(F,p))\;\cong\;0,
\end{equation}
for $d\leq -c(F)$, where the last equality follows from the induction hypothesis.

\begin{figure}[H]
\centering
\includegraphics[scale=0.13]{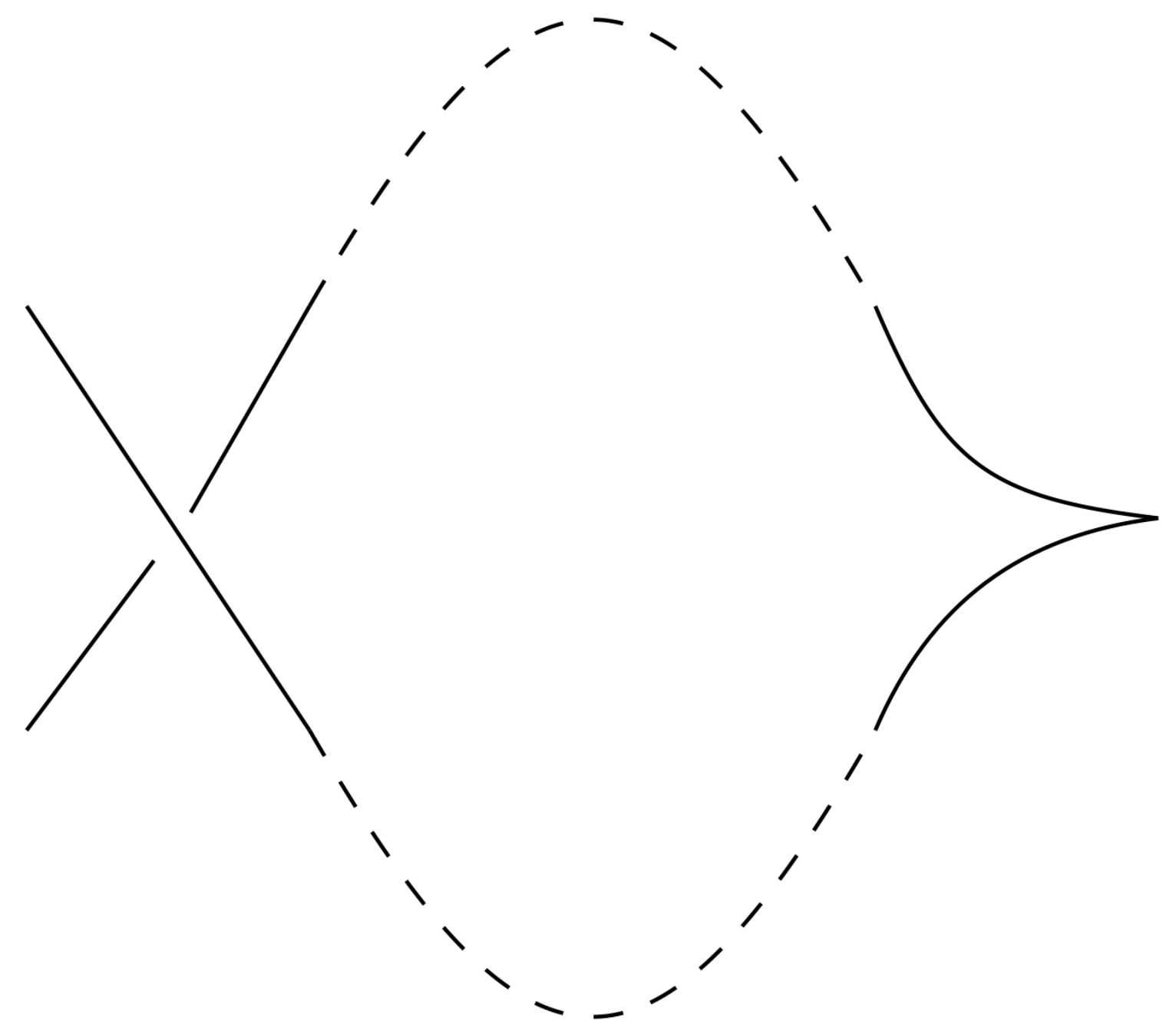}
\caption{Case 1: schematic sketch of the front $F$, locally to the right of the crossing $p$.}
\label{fig:fish}
\end{figure}

\smallskip

\textit{Case 2.} Otherwise, the two strands right of $p$ do not meet at a cusp. Recall that $\operatorname{Res}_1(F,p)$ replaces the crossing $p$ by two cusps. Consider the left cusp at $p$ of $\operatorname{Res}_1(F,p)$ (the one opening to the right) and follow it in either direction until it passes to the left of $p$. This corresponds schematically to either of the red paths in Figure~\ref{fig:case2}. We find two consecutive cusps along a zig-zag that are traversed both upwards or both downwards. By eliminating this zig-zag as in Figure~\ref{fig:case2-elim}, we obtain a front $F'$ which agrees with $\operatorname{Res}_1(F,p)$ outside of these cusps. In particular,
\begin{equation}
c(F') 
\;=\;
c(\operatorname{Res}_1(F,p))-1
\;=\;
c(F).
\end{equation}
Consequently, by the induction hypothesis, we have, for $d < -c(F')=-c(F)$,
\begin{equation}
\operatorname{HKh}^d_{\text{sh}}(\operatorname{Res}_1(F,p))
\;\cong\;
\operatorname{HKh}^{d}_{\text{sh}}(F')
\;\cong\;
0,
\end{equation}
Since the same holds for $\operatorname{Res}_0(F,p)$, the claim now follows from Corollary~\ref{cor:HKsh vanishes}.
\end{proof}

\section{Vanishing result}
While \cite{Ng05} applies Theorem \ref{thm: Ng-Thm} to study Thurston--Bennequin numbers, we take a reverse perspective: we use these numbers to study Khovanov homology. In the remainder of this section, we focus on the proof of the following result:

\begin{theorem}(\cite[Thm. 1.4]{RW25KhovanovHomologyExotic}).\label{thm: vanishing result}
Let $X$ be a smooth, oriented $4$-manifold and let $L\subset \partial X$ be a link in its boundary. If the knot trace $X_n(K)$ for some knot $K\subset S^3$ and framing $n \geq -TB(-K)$ smoothly embeds into $X$, then $\mathcal{S}^2_0(X;L)=0$.
\end{theorem}

    It suffices to prove that $\mathcal{S}^2_0(X_n(K);L)=0$ for any such $n$ and any boundary link $L$. The general result then follows from the gluing formula (Proposition \ref{prop:gluing}) by setting $X_1:=X_n(K)$, $X_2:=X\setminus X_n(K)$, $Y:=\partial X_n(K)$ and letting $Z$ be $\mathfrak{gl}_2$ homology. We therefore assume $X=X_n(K)$.
    
    We give $K$ framing $n$ and any orientation. Let $L\subset S^3$ be a framed oriented link disjoint from $K$, representing a framed oriented link in the boundary $ \partial X_n(K)$. Denote by $K(k^+,k^-)$ the $(k^{+},k^-)$-cable of $K$, where the orientation of $k^-$ strands is reversed. The mirror link $-(K(k^+,k^-) \cup L)$ inherits a framing $-w(K(k^+,k^-) \cup L)$ from the framings of $K$ and $L$.

    \begin{remark}\label{rem:framing change}
        By the framing change formula \cite[Prop. 2.12]{RW25KhovanovHomologyExotic}, the framing of $L$ is irrelevant for the proof of Theorem \ref{thm: vanishing result}, and we can choose it freely.
    \end{remark}

    \begin{lemma}\label{lem:TB and writhe}
        If $n\geq -TB(-K)$, the link $-(K(k^+,k^-)\cup L)$ admits a Legendrian representative with front $F$ whose Thurston--Bennequin number satisfies
        \begin{equation}
            tb(F)\;=\;-w(K(k^+,k^-) \cup L).
        \end{equation}
    \end{lemma}

\begin{figure}[ht]
\begin{minipage}{0.23\textwidth}
\centering
\includegraphics[scale=0.1]{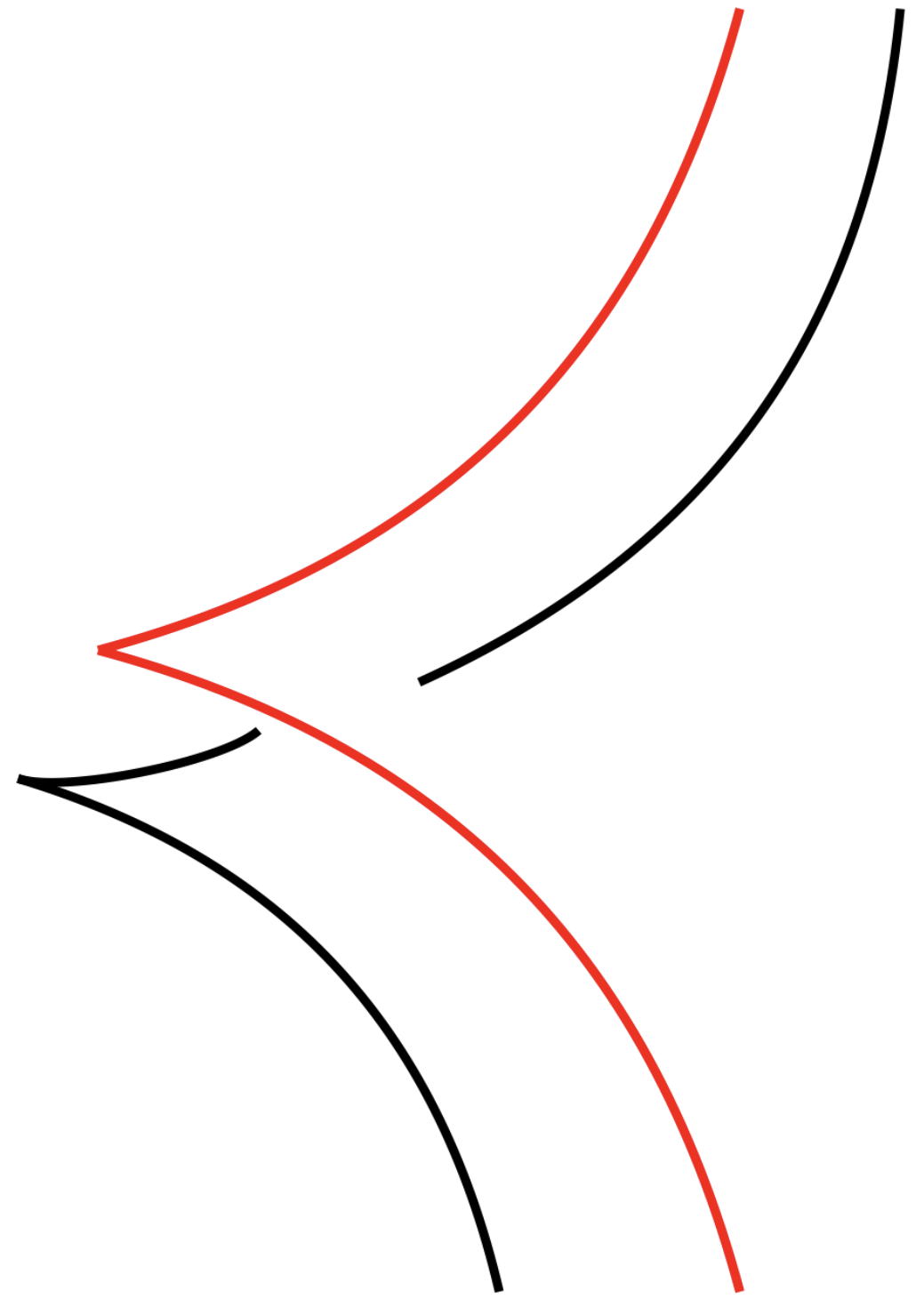}
\end{minipage}
\hfill
\begin{minipage}{0.23\textwidth}
\centering
\includegraphics[scale=0.1]{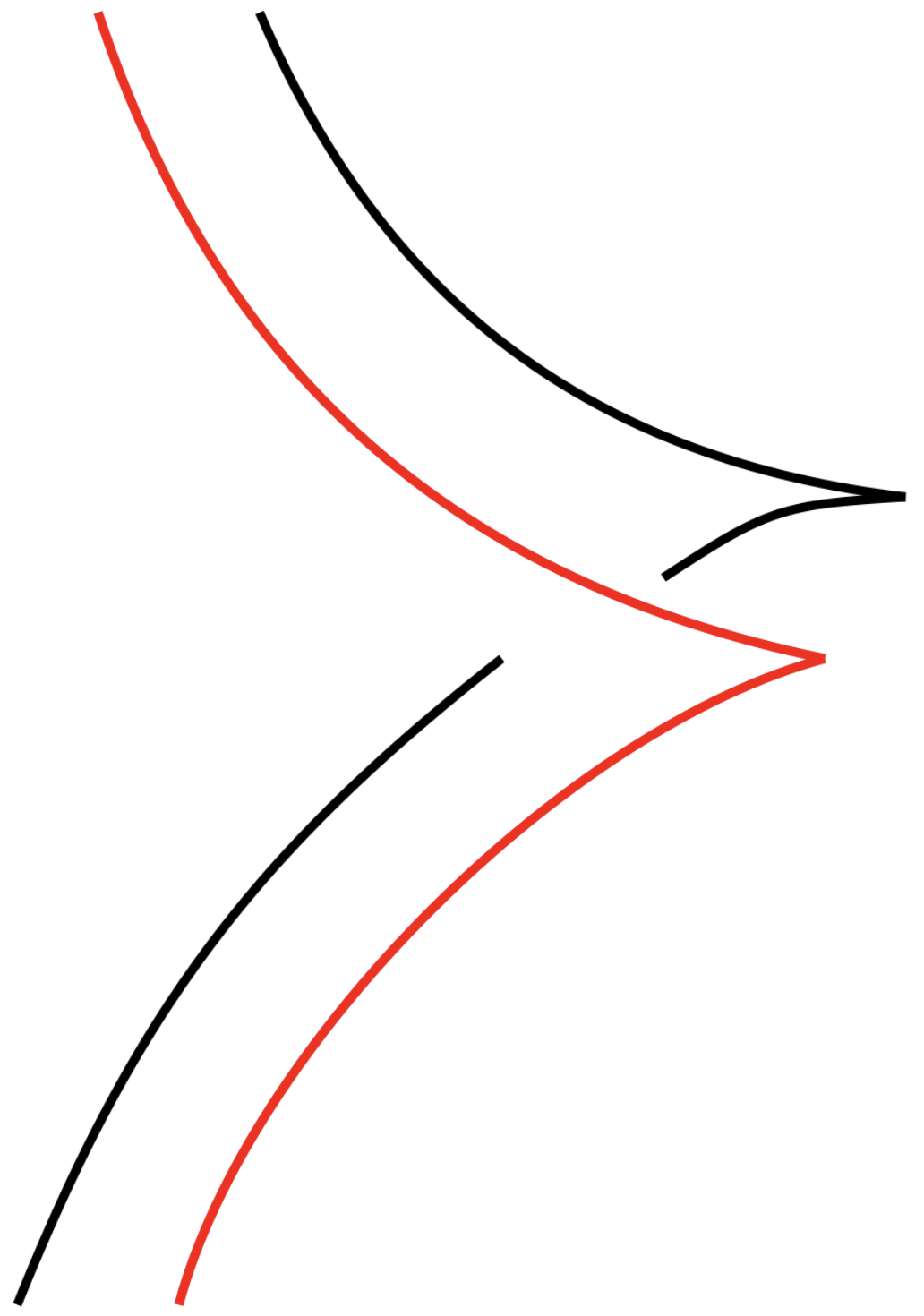}
\end{minipage}
\hfill
\begin{minipage}{0.23\textwidth}
\centering
\includegraphics[scale=0.1]{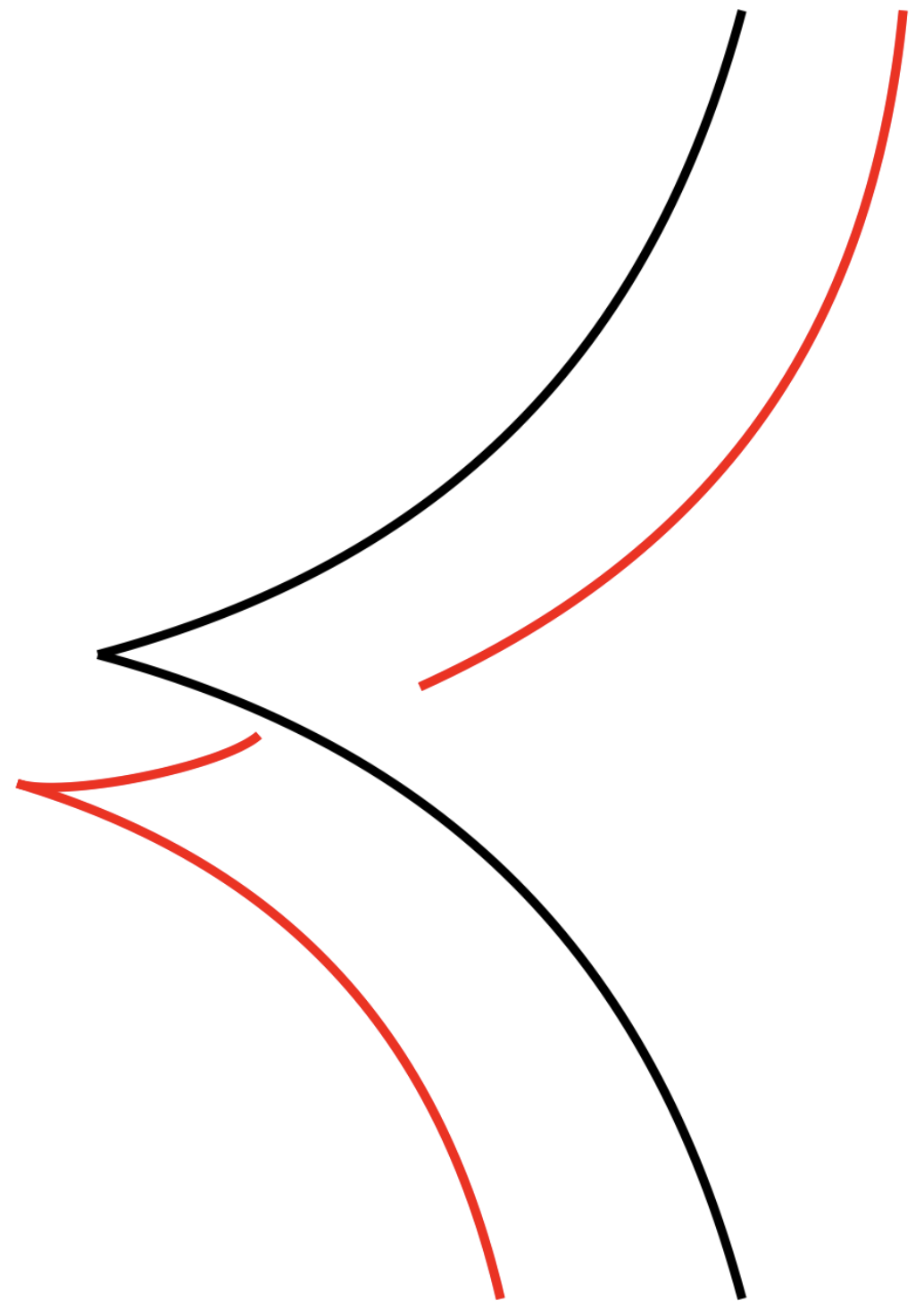}
\end{minipage}
\hfill
\begin{minipage}{0.24\textwidth}
\centering
\includegraphics[scale=0.1]{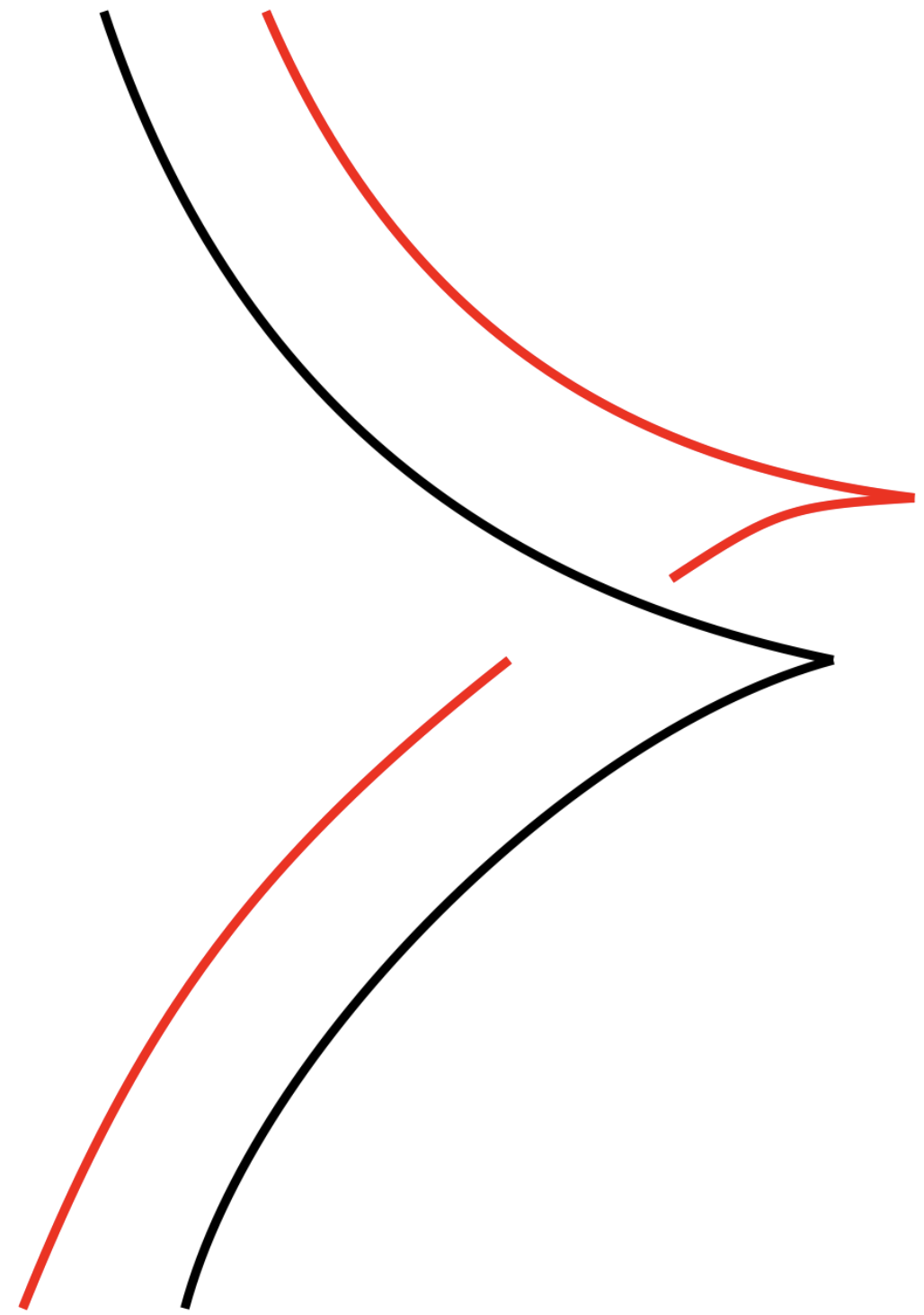}
\end{minipage}
\caption{Construction of a Legendrian cable: Handling cusps.}
\label{fig:handling cusps}
\end{figure}

\begin{proof}
    Since $-n\leq TB(-K)$, we can find a Legendrian representative of $-K \cup -L$ with front $\mathcal{K} \cup \mathcal{L}$ such that $\mathcal{K}$ has Thurston--Bennequin number $tb(\mathcal{K})=-n$. Thus, we can construct the Legendrian cable $\mathcal{K}(k^+,k^-)$ of $\mathcal{K}$ by taking the blackboard framing at crossings and handling the cusps as in Figure \ref{fig:handling cusps}. This construction yields a cable with framing $tb(\mathcal{K})=-n$. Then $F=\mathcal{K}(k^+,k^-)\cup \mathcal{L}$ is a Legendrian representative of $-(K(k^+,k^-)\cup L)$, where $K$ has framing $n$. Each parallel strand $F'$ in $\mathcal{K}(k^+,k^-)$ has Thurston--Bennequin number $tb(F')=tb(\mathcal{K})=-n$ by construction. By Remark \ref{rem:framing change}, we may assume that $L$ has framing equal to $-tb(\mathcal{L})$, so that $tb(F)=-w(K(k^+,k^-)\cup L)$.
\end{proof}

We can now complete the proof of Theorem \ref{thm: vanishing result}. 

\begin{proof}
By Theorem \ref{thm: Ng-Thm}, the Khovanov homology $\operatorname{Kh}^{h,q}(-(K(k^+,k^-)\cup L))$ is supported in 
\begin{equation}
    q-h \;\geq\; TB\big(-(K(k^+,k^-)\cup L)\big) \;\geq\; -w\big(K(k^+,k^-)\cup L\big),
\end{equation}
where the last inequality follows from Definition \ref{def:TB-number} and Lemma \ref{lem:TB and writhe}.

By isomorphism \eqref{gl2 to Kh}, Khovanov-Rozansky $\mathfrak{gl}_2$ homology $\operatorname{KhR}_2(K(k^+,k^-) \cup L)$ is thus supported in
\begin{equation}
    q+h \;\leq\; -TB\big(-(K(k^+,k^-)\cup L)\big)-w\big(K(k^+,k^-)\cup L\big) \;\leq\; 0.
\end{equation}
Consequently, for any class $\alpha \in H^L_2$, the homology $\operatorname{KhR}_2(K(r+\alpha^+,r+\alpha^-) \cup L)\{-\lvert \alpha\rvert-2r\}$ is supported in 
\begin{equation}\label{eq:support KhR}
    q+h \;\leq\; -\lvert \alpha \rvert-2r \;\to\; -\infty
\end{equation}
as $r\to \infty$. Since the map $\phi$ from part (ii) of the $2$-handlebody formula \cite[Prop. 2.10]{RW25KhovanovHomologyExotic} is a bidegree-preserving map, it preserves the sum $q+h$. By \cite[Prop. 2.10]{RW25KhovanovHomologyExotic} and \eqref{eq:support KhR},  we conclude that $\mathcal{S}_0^2(X,L;\alpha)=0$ for any class $\alpha$. 
\end{proof}

%% file: talks/3-3/3-3.tex
\textit{Talk by Soheil Azarpendar, notes by Max-Niklas Steffen.}
\bigskip

\noindent The content of this lecture is to collect some consequences of the vanishing result for skein lasagna modules derived in the last lecture (cf. Lecture \ref{lec8}) and to derive a rank inequality between the \(\mathfrak{gl}_2\) and Lee skein lasagna modules.
\section{Embedded spheres}
In the following, for an oriented 4-manifold \(W^4\), we denote its intersection form by 
\begin{align*}
    H_2(W^4) \times H_2(W^4) \rightarrow \mathbb{Z}, (\alpha, \beta) \mapsto \alpha \cdot \beta.
\end{align*}
The following is a consequence of the vanishing result.
\begin{prop}
    \label{propVan}
    For a smooth embedding \(J: S^2 \hookrightarrow W^4\) into the interior of a 4-manifold \(W^4\) such that \(n := [J] \cdot [J] \geq 1\), we have \(\mathcal{S}_0^2(W;L) = 0\) for any framed oriented link \(L \subset \partial W\).
\end{prop}
\begin{proof}
    We tacitly identify the normal bundle \(\nu(J) \rightarrow J(S^2)\) with its associated \(D^2\)-bundle. Consider the unknot \(U\) with Thurston-Bennequin number \(\mathrm{TB}(U) = -1\), which can be seen from the front projection \(f\) shown below that maximizes the \(\mathrm{tb}\)-number:
    \begin{align*}
         f = \adjincludegraphics[valign=c, scale = 0.3]{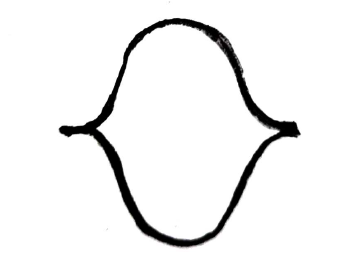}, \, \, \, \, \, \, \mathrm{tb}(f) = -1.
    \end{align*}
    \looseness=-1 From the fact that \(X_n(U) \cong \nu(J)\), where \(n = [J] \cdot [J]\) is the self-intersection and \(\nu(J)\) is identified with a tubular neighborhood of \(J\) in \(W^4\), it then follows directly from the vanishing result that \(\mathcal{S}_0^2(W;L) = 0\). The diffeomorphism follows from the fact that on the one hand, \(\langle e(\nu(J)), [J]\rangle = [J] \cdot [J]\) holds for the Euler class \(e(\nu(J)) \in H^2(S^2, \mathbb{Z}) \cong \mathbb{Z}\). On the other hand, the core of \(h_2\) in \(X_n(U) = D^4 \cup h_2\) together with a standard slice disk (cf. Definition \ref{defSlice}) of \(U\) in \(D^4\) defines an embedded 2-sphere \(\Sigma\). Since \(U\) has framing \(n\), \(\Sigma\) has self-intersection \(n = \langle e(\nu(\Sigma)), [\Sigma]\rangle \). Thus, the Euler classes of \(\nu(J)\) and \(\nu(\Sigma)\) agree under an orientation-preserving identification of the base spheres. Because oriented rank 2 vector bundles \(E \rightarrow B\) are determined up to isomorphism by their Euler class \(e(E) \in H^2(B, \mathbb{Z})\), the bundles are isomorphic. Finally, since \(X_n(U)\) is diffeomorphic to the normal bundle of the sphere \(\Sigma\) by standard results, the diffeomorphism claimed above follows.
\end{proof}
\begin{corollary}
    \label{corVan}
    For the 4-manifold \(S^2 \times S^2\), we have \(\mathcal{S}_0^2(S^2 \times S^2) = 0\).
\end{corollary}
\begin{proof}
    We are going to show that \(S^2 \times S^2\) contains an embedded sphere \(S^2\) with \([S^2] \cdot [S^2] = 2\). Then, Proposition \ref{propVan} implies the claim. For this, we represent \(S^2 \times S^2\) by the Kirby diagram consisting of the Hopf link with framing number 0 on both components. By sliding one of the corresponding 2-handles over the other, the diagram transforms as
    \begin{align*}
        \adjincludegraphics[valign=c, scale = 0.55]{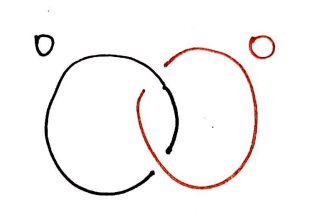} = \adjincludegraphics[valign=c, scale = 0.5]{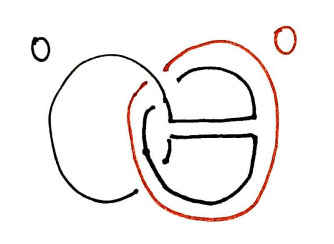} = \adjincludegraphics[valign=c, scale = 0.5]{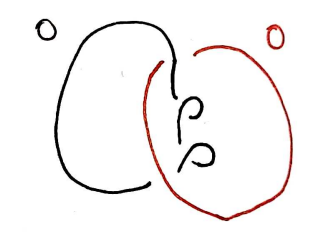} = \adjincludegraphics[valign=c, scale = 0.5]{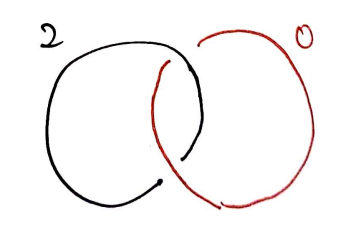}
    \end{align*}
    The component labeled by 2 is an unknot bounding a slice disk and the core disk of the respective 2-handle, and their union defines an embedding \(J \colon S^2 \hookrightarrow S^2 \times S^2\). The framing number 2 of the attaching circle of the core disk agrees with the self-intersection of \(J\).
\end{proof}
The previous result is interesting in light of the following classical theorem by Wall. It states that while homeomorphic smooth 4-manifolds need not be diffeomorphic (exotic smooth structures exist), if they are simply connected, they can be made diffeomorphic by gluing some copies of \(S^2 \times S^2\) to them. In this sense, their exotic behavior is under control. More precisely:
\begin{theorem}[Wall's stabilization theorem, \cite{Wal64}]
    Let \(X_0, X_1\) be smooth, closed, oriented, simply connected 4-manifolds. If \(X_0\) and \(X_1\) are homeomorphic, then there is a \(k \in \mathbb{N}\) such that \(X_0 \# (\#^k(S^2 \times S^2))\) and \(X_1 \# (\#^k(S^2 \times S^2))\) are diffeomorphic.
\end{theorem}
By the connected sum formula over \(\mathbb{Q}\), the vanishing of \(\mathcal{S}_0^2(S^2\times S^2;\mathbb{Q})\) implies 
\begin{align*}
    \mathcal{S}_0^2(W\#(S^2\times S^2);\mathbb{Q})=0
\end{align*}
for any oriented 4-manifold \(W\). Thus, this invariant loses its ability to distinguish manifolds after a single \(S^2\times S^2\) stabilization, consistently with Wall's theorem.

\section{Trace embedding lemma}
We define a special class of knots called \textit{slice knots}.
\begin{definition}
    \label{defSlice}
    A knot \(K \subset S^3 = \partial D^4\) is called \textit{(smoothly) slice} if it bounds a properly embedded smooth disk (the \textit{slice disk}) in the 4-ball \(D^4\).
\end{definition}
We have the following characterization:
\begin{lemma}[Trace embedding lemma]
    A knot \(K\) is slice if and only if \(X_0(K)\) smoothly embeds in \(S^4\).
\end{lemma}
\begin{proof}
    Write \(S^4 = D_-^4 \cup_{S^3} D_+^4\). If \(X_0(K) = D^4 \cup h_2\) embeds smoothly, we can assume by the disk theorem of Palais that \(D^4 \subset X_0(K)\) agrees with \(D_-^4 \subset S^4\) and that \(h_2 \subset D_+^4\). The core of \(h_2\) is then a smooth embedded 2-disk in \(D_+^4\) bounding \(K\).

    Conversely, we now prove that \(K\) being slice implies \(X_0(K) \hookrightarrow S^4\). Embed \(K\) in the equator \(S^3\) of \(S^4\). Since \(K\) is slice, there is a slice disk \(T \subset D_+^4\) bounded by \(K\). We claim that 
    \begin{align*}\nu(T) \cup D_{-}^4 \cong X_0(K),\end{align*}
    where we identify the normal bundle \(\nu(T)\) of \(T\) with its associated disk bundle. For this, we need to show that the framing of \(K\) induced by \(\nu(T)\) is \(0\). Pick a Seifert surface \(\Sigma \subset S^3\) bounding \(K\) and push it into the interior of \(D_-^4\) (see the figure below) and consider \([T \cup \Sigma] \in H_2(T \cup \Sigma, \mathbb{Z})\).
    \begin{align*}
        \adjincludegraphics[valign=c, scale = 0.45]{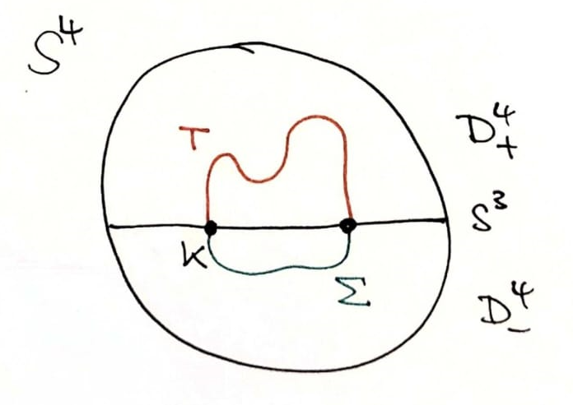}
    \end{align*}
    Because \(H_2(S^4, \mathbb{Z}) = 0\), the intersection form is trivial, and this implies that 
    \begin{align*}\langle e(\nu(T \cup \Sigma)), [T \cup \Sigma]\rangle = 0.\end{align*}
    Hence, the Euler class is trivial and therefore also the normal bundle \(\nu(T \cup \Sigma)\). Since the Euler number measures the difference of the framing numbers induced on \(K\) by the normal bundles of \(T\) and \(\Sigma\), and the latter framing number is 0, so is the former.  
\end{proof}
\begin{definition}
    A knot \(K \subset S^3\) is called \(n\)-\textit{slice} in a 4-manifold \(W^4\) if, for an embedded 4-ball \(D^4 \subset \mathrm{Int}(W^4)\), the knot \(K \subset S^3 = -\partial D^4\) bounds a smoothly and properly embedded framed disk \(T \subset W^4\setminus \mathrm{Int}(D^4)\) such that the induced framing on \(K\) is \(n\).
\end{definition}
Note that the notion of a knot being \(0\)-slice in \(D^4\) coincides with the knot being slice, which follows from excising a small 4-ball from \(D^4\) away from a slice disk and interchanging the boundary components.

\smallskip
We state the following lemma, generalizing the trace embedding lemma, without proof.
\begin{lemma}
    \label{lemKnotTrace}
    \(X_n(K)\) smoothly embeds in \(W^4\) if and only if \(-K\) is \((-n)\)-slice in \(W^4\).
\end{lemma}
\begin{corollary}
    \label{corKnotTrace}
    If \(\mathcal{S}_0^2(W^4, L) \neq 0\) for a link \(L \subset \partial W^4\) and \(K\) is \(n\)-slice in \(W^4\), then \(n > \mathrm{TB}(K)\).
\end{corollary}
\begin{proof}
    Since \(K\) is \(n\)-slice, \(X_{-n}(-K)\) smoothly embeds in \(W^4\) by the previous lemma. Since \(\mathcal{S}_0^2(W^4, L) \neq 0\) by assumption, the vanishing result implies that \(-n < -\mathrm{TB}(K)\), proving the claim.
\end{proof}
\section{Rank Inequality}
The goal of this section is to prove the rank inequality (Theorem \ref{thmRk}), which relates the graded components of \(\mathfrak{gl}_2\)- and Lee skein lasagna modules.

\smallskip
\noindent We take a moment to discuss the various (compatible) gradings and filtrations involved. Let \(Z\) be \(\mathrm{KhR}_2\) or \(\mathrm{KhR}_{\mathrm{Lee}}\) and \(W\) be a 4-manifold with \(L \subset \partial W\) a link. 

\begin{itemize}
    \item First, there is the homology class grading discussed earlier, so that we have a decomposition
        \begin{align*}
            \mathcal{S}_0^Z(W, L) = \bigoplus_{\alpha \in H_2(W, L)}\mathcal{S}_0^Z(W, L, \alpha)
        \end{align*}
    By convention, \(\mathcal{S}_0^Z(W, L, \alpha) = 0\) if \(\alpha \notin H_2^L(W) = \partial^{-1}([L])\).
    \item Second, there is a homological grading taking values in \(\mathbb{Z}\). This is directly inherited from the homological grading of \(Z\): For homogeneous \(v \in Z(K)\) of homological grading \(h(v)\), for \(K\) some link on the boundary of an input ball of a skein \(\Sigma\), one sets \(h([\Sigma, v]) = h(v)\) to obtain a grading on \(\mathcal{S}_0^Z\) (assuming the case of one input ball). We then write 
    \begin{align*}\mathcal{S}_0^Z(W, L) = \oplus_{h \in \mathbb{Z}}\mathcal{S}_{0, h}^Z(W, L).\end{align*} 
    \item Third, there is a quantum grading in the case of \(\mathfrak{gl}_2\)- and a quantum filtration in the case of Lee homology. To make this well-defined, one has to shift by the Euler characteristic: Namely, for a skein \(\Sigma\) in \((W, L)\) we set
    \begin{align*}
        Z(\Sigma) = \bigotimes_{i = 1}^{\ell}Z(K_i)\{-\chi(\Sigma)\}
    \end{align*}
    with \(K_1, \hdots, K_{\ell}\) the input links. Thus, if \(v_i \in Z(K_i)\) homogeneous, we have \(q(v_1 \otimes \hdots, \otimes v_{\ell}) = \sum_{i = 1}^{\ell}q(v_i) - \chi(\Sigma)\), where the \(q\) on the left hand side denotes the shifted quantum (filtration) degree. To lift this to the skein module, one further defines \(q(\Sigma, v) = q(v)\) with the shifted degree for any lasagna filling \((\Sigma, v)\). For \(Z = \mathrm{KhR_2}\), we then define the quantum grading by \(q([\Sigma, v]) = q(\Sigma, v)\). For \(Z = \mathrm{KhR_{\mathrm{Lee}}}\), the filtration is given by 
    \begin{align*}q(x) = \mathrm{inf}\left\{\max_jq(\Sigma_j,v_j)\, \middle|\, x = \sum_j[\Sigma_j, v_j]\right\}.\end{align*}
    Note that this value can be \(-\infty\).

    To see that this is well-defined, consider a morphism \([S] \in \mathcal{C}(W, L)(\Sigma, \Sigma')\) and for simplicity, assume that \(\Sigma'\) has only one input ball. Then, we can view \(S\) as a link cobordism between the union of the input links \(\cup_i^{\ell}K_i\) of \(\Sigma\) and \(K'\), the input link of \(\Sigma'\). Then, for \(v \in Z(\Sigma)\),
    \begin{align*}
        q(\Sigma', Z([S])(v)) = q(v) + \chi(\Sigma) - \chi(S) - \chi(\Sigma').
    \end{align*}
    Because of \(\Sigma' \cup S = \Sigma\), we have \(\chi(\Sigma) = \chi(\Sigma') + \chi(S)\) for the Euler characteristic, so the expression above coincides with \(q(\Sigma, v)\). For Lee homology, the equality is replaced by an inequality \(\leq\).
\end{itemize} 
Summarizing, we have a grading decomposition on the lasagna module for \(\mathfrak{gl}_2\)-homology given by
\begin{align*}
    \mathcal{S}_0^2(W, L) = \bigoplus_{(h, q, \alpha) \in \mathbb{Z}^2 \times H_2(W, L)}\mathcal{S}_{0, h, q}^2(W, L, \alpha).
\end{align*}
For Lee homology, the grading pertains to homological and homology class grading. Additionally, there is a filtration for every graded piece \(\mathcal{S}_{0,h}^{\mathrm{Lee}}(W, L)\) in the quantum degree, that is
\begin{align*}
    \mathcal{S}_{0,h, -{\infty}}^{\mathrm{Lee}}(W, L) \subset \hdots \subset \mathcal{S}_{0,h,\leq q-1 }^{\mathrm{Lee}}(W, L) \subset \mathcal{S}_{0,h,\leq q }^{\mathrm{Lee}}(W, L) \subset \hdots \subset \mathcal{S}_{0,h}^{\mathrm{Lee}}(W, L),
\end{align*}
where for \(x \in \mathcal{S}_{0,h,\leq q }^{\mathrm{Lee}}(W, L)\), we have \(q(x) \leq q\). As for every filtration, we can associate to this a graded module with graded pieces defined by \(\mathrm{gr}_q \left(\mathcal{S}_{0,h}^{\mathrm{Lee}}(W, L)\right) = \mathcal{S}_{0,h,\leq q }^{\mathrm{Lee}}(W, L)/\mathcal{S}_{0,h,\leq q-1 }^{\mathrm{Lee}}(W, L)\). 

We have the following theorem, relating the ranks of graded components of the skein lasagna modules \(\mathcal{S}_0^2\) and \(\mathcal{S}_0^{\mathrm{Lee}}\).
\begin{theorem} [Rank Inequality](\cite[Theorem~1.11]{RW25KhovanovHomologyExotic})
    \label{thmRk}
    Let \(W\) be a 2-handlebody and \((h, q, \alpha) \in \mathbb{Z}^2 \times H_2(W, L)\). Then, the following inequality holds:
    \begin{align*}
        \mathrm{rank} \, \mathcal{S}_{0,h,q}^2(W, L, \alpha) \geq \dim \mathrm{gr}_q \left(\mathcal{S}_{0,h}^{\mathrm{Lee}}(W, L, \alpha) \right).
    \end{align*}
\end{theorem}
We state two consequences of Theorem \ref{thmRk} before giving its proof. In these corollaries, assume that \(W\) is a 2-handlebody, as required to apply the rank inequality.
\begin{corollary}
    If \(X_n(K) \hookrightarrow W^4\) and \(n \geq -\mathrm{TB}(-K)\), then \(\mathcal{S}_{0,h, -\infty}^{\mathrm{Lee}}(W,L) = \mathcal{S}_{0, h}^{\mathrm{Lee}}(W,L)\).
\end{corollary}
\begin{proof}
By Lemma \ref{lemKnotTrace}, the mirror knot \(-K\) is \((-n)\)-slice. Now suppose that \(\mathcal{S}^2_0(W, L) \neq 0\). By Corollary \ref{corKnotTrace}, we then have \(n < -\mathrm{TB}(-K)\), contradicting the assumption. Thus, \(\mathcal{S}_0^2(W, L) = 0\) and therefore, it follows from Theorem \ref{thmRk} that
\begin{align*}
    \dim \mathrm{gr}_q \left(\mathcal{S}_{0,h}^{\mathrm{Lee}}(W, L, \alpha) \right) \leq 0.
\end{align*}
But this implies that \(\mathcal{S}_{0,h,\leq q }^{\mathrm{Lee}} = \mathcal{S}_{0,h,\leq q-1 }^{\mathrm{Lee}}\) for all \(q \in \mathbb{Z}\) and hence the assertion.
\end{proof}
\begin{corollary}
    If some class in \(\mathcal{S}_{0}^{\mathrm{Lee}}(W, L)\) has finite filtration level, then for any knot \(K\) that is \(n\)-slice in \(W\), it holds that \(n > \mathrm{TB}(K)\).
\end{corollary}
\begin{proof}
    By compatibility of the filtration with the gradings, we can restrict ourselves to homogeneous classes. A nonzero homogeneous class of finite filtration degree \(q\) has nonzero image in \(\mathrm{gr}_q\mathcal{S}_{0,h}^{\mathrm{Lee}}(W,L,\alpha)\) for some \(h,\alpha\). Thus, by Theorem \ref{thmRk}, the skein module \(\mathcal{S}_0^2(W,L)\) is nontrivial. The result then follows from Corollary \ref{corKnotTrace}.
\end{proof}
\begin{proof}[Proof of Theorem \ref{thmRk}]
    Throughout the proof, we will be working over \(\mathbb{Q}\). We are going to prove that \(\mathrm{dim} \, \mathcal{S}_{0,h,q}^2(W, L, \alpha, \mathbb{Q}) \geq \dim \mathrm{gr}_q \left(\mathcal{S}_{0,h}^{\mathrm{Lee}}(W, L, \alpha) \right)\). Let \(K = K_1 \cup \hdots \cup K_m\) be the link along the components of which the 2-handles are attached. Let further \(\alpha \in H_2^L(W)\) and abbreviate \(K(r) := K(\alpha^+ + r, \alpha^- + r) \cup L\) and \(S(r) := S_{|\alpha_1| + 2r_1} \times \hdots \times S_{|\alpha_m| + 2r_m}\). 
    
    In a first step, rewrite the 2-handlebody formula for \(\mathcal{S}_0^{\bullet}(W)\) and \(\bullet = \mathrm{Lee}, 2\) as the filtered colimit
    \begin{align}
        \label{eqCol}
        \mathcal{S}_0^{\bullet}(W,L,\alpha) \cong \mathrm{colim}_{r \in \mathbb{Z}_{\geq 0}^m} \mathrm{KhR}_{\bullet}(K(r))^{S(r)}\{\delta_r\}.
    \end{align}
    The isomorphism respects the gradings and, in the Lee case, the quantum filtration.
    Here, \(\delta_r = -|\alpha| - 2|r|\) denotes the grading shift and we have used the standard isomorphism \(V_{S(r)} \rightarrow V^{S(r)}, [x] \mapsto \frac{1}{|S(r)|}\sum_{\sigma \in S(r)}\sigma.x\) between coinvariants and invariants for a representation \(V\) of the finite group \(S(r)\). The maps in the colimit come from applying \(\mathrm{KhR_{\bullet}}\) to dotted annular cobordisms creating two oppositely oriented copies of \(K_i\) (cf. Lecture \ref{lec7}) composed with symmetrization maps.

    Recall that for the chain complexes underlying the two homologies, we have \(\mathrm{CKhR_{\mathrm{Lee}}^h(K)} \cong \mathrm{CKhR}_{2}^h(K;\mathbb{Q})\) on the level of vector spaces by considering \(\mathfrak{gl}_2\)-homology with coefficients in \(\mathbb{Q}\). The differentials are related as \(d_{\mathrm{Lee}} = d_2 + \widetilde{d}\), where \(\widetilde{d}\) lowers the quantum degree. Similarly, every link cobordism \(\Sigma \colon K \rightarrow K'\) induces maps \(\Phi_{\bullet}^{\Sigma} \colon \mathrm{CKhR}_{\bullet}^h(K) \rightarrow \mathrm{CKhR}_{\bullet}^h(K')\) such that \(\Phi_{\mathrm{Lee}}^{\Sigma} = \Phi_2^{\Sigma}+ \widetilde{\Phi}^{\Sigma}\) with \(\widetilde{\Phi}^{\Sigma}\) having strictly lower quantum degree than \(\Phi_2^{\Sigma}\).

    Take now \(y_1, \hdots, y_n \in \mathcal{S}_{0,h,\leq q}^{\mathrm{Lee}}(W, L, \alpha)\) linearly independent for a given \((h, q, \alpha) \in \mathbb{Z}^2 \times H_2(W, L)\) such that they are linearly independent in \(\mathrm{gr}_q \mathcal{S}_{0,h}^{\mathrm{Lee}}(W, L, \alpha)\), too. By the colimit formula, we may represent the elements \(y_i\) by homology classes \([a_i] \in \mathrm{KhR}_{\mathrm{Lee}}^h(K(r))^{S(r)}\{\delta_r\} \) represented by elements \(a_i \in \mathrm{CKhR}_{\mathrm{Lee}}^h(K(r))\{\delta_r\}\) with \(q_{\mathrm{Lee}}(a_i) = q\) on the level of chain complexes. Note here that we have used that the colimit is filtered. We may further decompose the representatives \(a_i\) as \(a_i = c_i + \epsilon_i\) with \(c_i\) homogeneous of degree \(q_{\mathrm{Lee}}(c_i) = q\) and \(q_{\mathrm{Lee}}(\epsilon_i) < q\). We then find
    \begin{align*}
        0 = d_{\mathrm{Lee}}(a_i) = d_2(c_i) + \widetilde{d}(c_i) + d_{\mathrm{Lee}}(\epsilon_i),
    \end{align*}
    and because \(q\left(\widetilde{d}(c_i) + d_{\mathrm{Lee}}(\epsilon_i)\right) < q\), this implies \(d_2(c_i) = 0\) for all \(i\). Hence, every \(c_i\) represents a homology class in \(\mathrm{KhR}_{2}(K(r))\{\delta_r\}\). Via symmetriyation, these classes define elements in the colimit. We will now show that the classes \([c_1], \hdots, [c_n]\) are linearly independent in \(\mathcal{S}_{0, h, q}^2(W, L, \alpha, \mathbb{Q})\), which then finishes the proof.
    
    Let \(c = \sum_{i = 1}^n\lambda_i c_i\) be some nontrivial linear combination with \(\lambda_i \in \mathbb{Q}\). We want to show that \([c] \neq 0\), which we can achieve by showing that \([c]\) survives under any map 
    \begin{align*}
        \mathrm{KhR}_{2}(K(r), \mathbb{Q})^{S(r)}\{\delta_r\} \rightarrow \mathrm{KhR}_{2}(K(r'), \mathbb{Q})^{S(r')}\{\delta_{r'}\}
    \end{align*}
    in the colimit, induced on the chain level by a linear combination \(\Phi_2\) of cobordism maps incorporating the symmetrization at the source and target. Here, \(\Phi_2\) has quantum degree 0, and \(\Phi_{\mathrm{Lee}} = \Phi_2 + \widetilde{\Phi}\), where \(\widetilde{\Phi}\) lowers the quantum degree.
    Assume now that \(\Phi_2(c) = d_2(b)\) for some chain \(b\) homogeneous of quantum degree \(q\) in the target complex. We derive a contradiction. Writing \(a = \sum_i\lambda_ia_i\) and \(\epsilon = \sum_i \lambda_i \epsilon_i\), we have
    \begin{align*}
        \Phi_{\mathrm{Lee}}(a) = d_{\mathrm{Lee}}(b) - \widetilde{d}(b) + \widetilde{\Phi}(c) + \Phi_{\mathrm{Lee}}(\epsilon)
    \end{align*}
    by substituting \(d_{\mathrm{Lee}} = d_2 + \widetilde{d}\), which implies that the quantum filtration degree \(q(\Phi_{\mathrm{Lee}}(a) - d_{\mathrm{Lee}}(b))\) is less than \(q\). So the class \([\Phi_{\mathrm{Lee}}(a)] = [\Phi_{\mathrm{Lee}}(a) - d_{\mathrm{Lee}}(b)] \in \mathrm{KhR}_{\mathrm{Lee}}^h(K(r'))^{S(r')}\{\delta_{r'}\}\) represents \(y = \sum_i \lambda_i y_i\) in \(\mathcal{S}_0^{\mathrm{Lee}}(W, L, \alpha)\) as well, which implies \(q(y) < q\), contradicting the assumption.
\end{proof}

%% file: talks/4-1/4-1.tex
\textit{Talk by Mira Wattal, notes by Benjamin Morris.}
\bigskip

\subsubsection{Lecture Overview}
The goals of this lecture are twofold:
\begin{enumerate}
    \item Describe a basis for the Lee skein Lasagna modules $\mathcal{S}^{\mathrm{Lee}}(X;L)$.
    
    \item Introduce the lasagna s-invariant.
\end{enumerate}

\section{Recap}
Here we collect some formulae used in this lecture

\medskip\noindent\underline{Lee Frobenius Algebra:} Lee homology is a link homology theory specified by the 2D-TQFT (\textit{cf.} \S1.4) which in turn is determined by the Frobenius algebra
\begin{equation}\label{eq:LeeFr}
    \mathcal{A}=\mathbb{Q}[x]/\langle x^2-1\rangle=\langle a \rangle \oplus \langle b \rangle,
\end{equation}    
where $a:=\frac{1}{2}(1+x)$ and $b:=\frac{1}{2}(1-x)$ (see Lecture 3 for further information).

\medskip\noindent\underline{Canonical generators for Lee homology:} For a link $L$, recall that the $\mathbb{Q}$-module assigned to $L$ by Lee homology $\khr_{\text{Lee}}(L)$ has rank $2^{|L|}$, \textit{i.e.} $\khr_{\text{Lee}}(L)\cong \mathbb{Q}^{2^{|L|}}$, where $|L|:=|\pi_0(L)|$ is the number of components of $L$. In particular, there is a bijection between orientations on $L$ and generators of  $\khr_{\text{Lee}}(L)$ which is formulated in $\S 3.1$:
\begin{equation}
\label{eq:CanGens}    (L,O) \text{ orientation } \leftrightarrow X_O \in \khr_{\text{Lee}}(L).
\end{equation}
For each orientation $O$ on $L$ we have a distinguished generator, $X_O \in \khr_{\text{Lee}}(L)$ which we call a canonical generator of $\khr_{\text{Lee}}(L)$. For example, for an unknot $U$ we have $\khr_{\text{Lee}}=\langle X_O, X_{\overline{O}}\rangle =\langle a, b\rangle$.

\medskip\noindent\underline{Cobordisms:} For any link cobordism $S:L_0\to L_1$ the map associated to $S$ by Lee homology, has the following action on canonical generators (\textit{cf.} Prop 3.2.1):
\begin{equation} \khr_{\text{Lee}}(S)(X_O)\propto \sum_{(S,\mathfrak{O})} \pm X_{ \mathfrak{O}|_{L_1} }  \label{eq:Leecob}\end{equation}
where the sum is over orientations $\mathfrak{O}$ on $S$ such that $ \mathfrak{O}|_{L_0} =O$. 

\medskip\noindent\underline{Lee skein lasagna module:} The Lee skein lasagna module is as per \S5.3 where we take $Z$ to be the Lee link homology theory.

\section{A basis for $\mathcal{S}^{\mathrm{Lee}}(X;L)$}
Throughout, $X$ will be a four-manifold and $L\subset \partial X$ a (framed) link. We let $L_i$ denote the components of $L$ and $[L_i]\in H_1(\partial X)$ their fundamental classes. Recall that $\mathcal{C}(X;L)$ is the category of skeins in $X$ relative to $L$, and $\mathcal{S}^{\mathrm{Lee}}(X;L)$ is the Lee skein lasagna module.

The main goal of this lecture is to establish a basis for the skein lasagna module $\mathcal{S}^{\mathrm{Lee}}(X;L)$; explicitly, we construct a basis with elements labelled by so called double classes.

\begin{definition}[Double classes] The set of \textit{double classes} in $X$ rel $L$ is defined to be
\[ H_2^{L,\times 2}(X):= \left\{ (\alpha_+, \alpha_- ) \in H_{2}(X,L)^2 \; : \; \partial \alpha_{\pm} =\sum_{i} \epsilon_{i,\pm} [L_i], \; \epsilon_{i,\pm} \in \{0,1\}, \; \epsilon_{i,+}+  \epsilon_{i,-}=1\right\}.\] 
In particular, for $(\alpha_+,\alpha_-)\in H_2^{L,\times 2}(X)$ we have that $\partial(\alpha_++\alpha_-)=[L]$.
\end{definition}
 
\begin{definition}[Canonical Lee lasagna fillings] Let $\Sigma \in \mathcal{C}(X,L)$ be a skein, with components $\Sigma_k\in \pi_0(\Sigma)$, and input links $K_i= \partial B_i\cap \Sigma$. Let $\mathfrak{O}$ be an orientation on $\Sigma$. The \textit{canonical Lee lasagna filling} (CLLF) of the pair $(\Sigma, \mathfrak{O})$, written as $X(\Sigma,\mathfrak{O})$ (\textit{i.e.} $[X(\Sigma,\mathfrak{O})] \in \mathcal{S}^{\mathrm{Lee}}(X;L)$), is defined as follows:

\begin{enumerate}
\item The underlying skein is obtained from $\Sigma$, by deleting a local ball around a point on each component $\Sigma_k$ which does not intersect any other input balls, \textit{i.e.} we have added $|\pi_0(\Sigma)|$ input balls each with an unknot as an input link, $U_{k}\subset \Sigma_k$.
 
\item To each input link $K_i$ in $\Sigma$, assign the canonical element $X_{\mathfrak{O}|_{K_i} }\in \khr_{\text{Lee}}(K_i)$.

\item To each new input unknot $U_{k}\subset \Sigma_k$, assign the element $a\in \khr_{\text{Lee}}(U)$ if $\mathfrak{O}|_{\Sigma_k}$ agrees with the orientation on $\Sigma_k$, and $b\in \khr_{\text{Lee}}(U)$ if it disagrees.
\end{enumerate}
\end{definition}

Note that a pair $(\Sigma, \mathfrak{O})$ can be equivalently thought of as a \textit{double skein} on $\Sigma$, that is, a decomposition $\Sigma=\Sigma_+\sqcup \Sigma_-$;  for example, one can take $\Sigma_+$ as the union of all components $\Sigma_k$ whose orientation agree with $\mathfrak{O}|_{\Sigma_k}$ and $\Sigma_-$ as the union of all other components. In light of this identification, we sometimes write $X(\Sigma_+, \Sigma_-)$ in place of $X(\Sigma,\mathfrak{O})$. Note that each double skein $\Sigma=\Sigma_+\sqcup \Sigma_-$ defines a double class $([\Sigma_+], [\Sigma_-])\in H_2^{L,\times 2}(X)$.

Consider a pair of pants in $\mathcal{C}(B^4, U)$, for which one boundary component intersects $\partial B^4$ at the unknot $U$, and for which the other two boundaries intersect two distinct input balls at unknots. Labelling all unknots with $a\in \khr_{\text{Lee}}(U)$, gives an example of a CLLF, whereas giving input unknots labels $a$ and $b$ respectively cannot be a CLLF. In fact, this non-example can be shown to be zero (when considered in $\mathcal{S}^{\mathrm{Lee}}(X;L)$) using the multiplication rule from the Lee frobenius algebra.

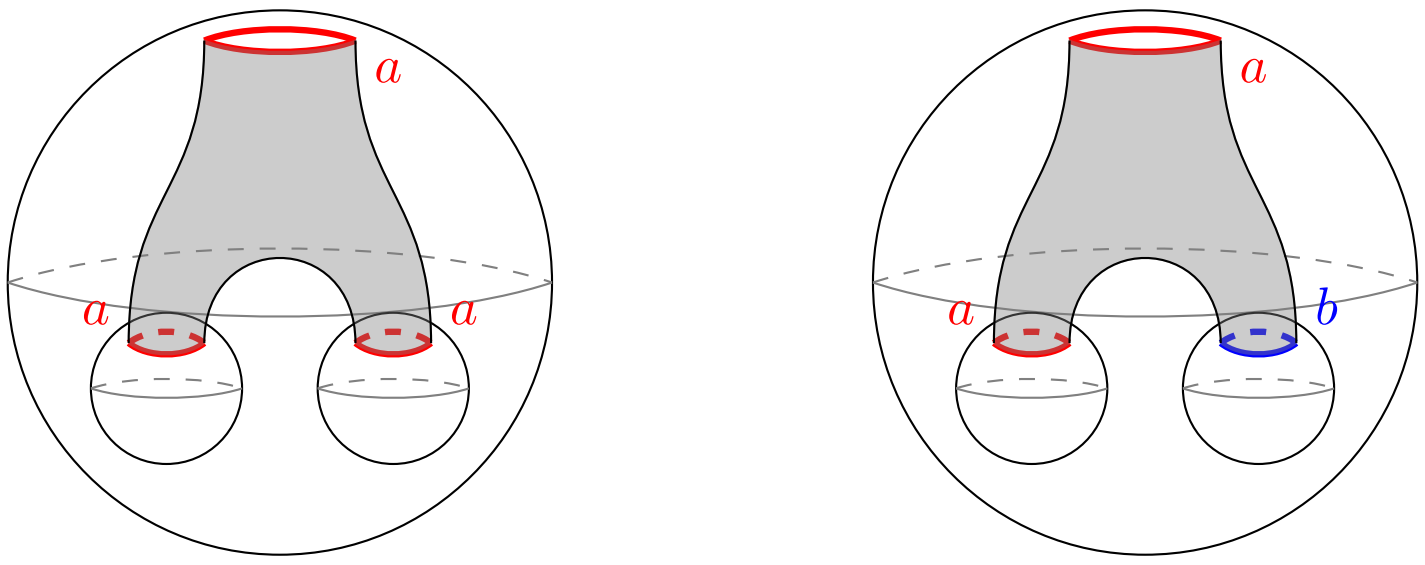
\begin{figure}[htp!]
    \centering
    $\input{talks/4-1/CLLFex} \qquad\qquad\qquad  \input{talks/4-1/CLLFnonex}$
    \caption{Example (left) and non-example (right) of canonical Lee lasagna fillings.}
    \label{fig:placeholder}
\end{figure}

We are now able to state the main theorem of this lecture:

\begin{theorem}[Lee structure theorem]\label{thm:4.1main} There is a map
\[\Phi: \mathcal{S}^{\mathrm{Lee}}(X;L) \to \bigoplus_{(\alpha_+,\alpha_-)\in H_2^{L,\times 2}(X)}\mathbb{Q}\,e_{(\alpha_+,\alpha_-)}, \]
uniquely defined by $[X(\Sigma_+,\Sigma_-)] \mapsto e_{([\Sigma_+],[\Sigma_-])}$. Furthermore, $\Phi$ is an isomorphism. 
\end{theorem}

The proof of this theorem proceeds via two Lemmas:

\begin{lemma}\label{lem:CLLF1} Let $\Sigma\in \mathcal{C}(X;L)$. Any element $[(\Sigma,v)]\in \mathcal{S}^{\mathrm{Lee}}(X;L)$ can be written as a linear combination
\[ [(\Sigma,v)] = \sum_{\mathfrak{O}} \lambda_{\mathfrak{O}} [X(\Sigma, \mathfrak{O})],  \]
where the sum is over all orientations $\mathfrak{O}$ on $\Sigma$.  
\end{lemma}

\begin{proof} Multilinearity in $v$ ensures that $[(\Sigma, v)]$ can be written uniquely as a sum of so called, \textit{pure Lee lasagna fillings} (PLLF), which are those with the same underlying skein as a CLLF with all input links labelled by any canonical element, \textit{i.e.}  we drop the condition that canonical elements labelling an input link are determined by an orientation.  

Suppose that a pair $(\Sigma, v)$ is a PLLF which is not a CLLF - our proof strategy will be to show that $[(\Sigma, v)]=0\in  \mathcal{S}^{\mathrm{Lee}}(X;L)$. Necessarily, $\Sigma$ has a component $\Sigma_k$ which bounds two input knot components $K_{i,j}, K_{i,l}' \subset K_i$, whose labels are canonical elements induced by the standard and reverse orientations respectively. Deleting a local ball around a point on $\Sigma_k$ and labelling the resultant unknot with 1 yields the following equality in $\mathcal{S}^{\mathrm{Lee}}(X;L)$
\[
[(\Sigma, v)]=[(\widetilde{\Sigma}, v\otimes 1)]=[(\widetilde{\Sigma}, v\otimes a)]+[(\widetilde{\Sigma}, v\otimes b)]. 
\]
 A small arc joining the newly introduced unknot in $\partial \widetilde{\Sigma}$ to the knot $K_{i,j}$ determines a local cobordism $P_b: U\sqcup K_{i,j}\to U\# K_{i,j} \simeq K_{i,j}$ (a morphism $\widetilde{\Sigma} \to \Sigma $ in $\mathcal{C}(X,L)$), which is a pair of pants. This gives
\[ [(\widetilde{\Sigma}, v\otimes b)] =[(\Sigma, \khr_{\text{Lee}}(P_b)(v))]=0,\]
since $\khr_{\text{Lee}}(P_b) (b \otimes X|_{K_{i,j}})=0$ as the orientations on the unknot $U$ and on $K_{i,j}$ are incompatible (\textit{cf.} equation \eqref{eq:Leecob}). A similar argument, using an arc joining the unknot to $K_{i,l}'$ shows that $[(\widetilde{\Sigma}, v\otimes a)]$ is 0. Thus $[(\Sigma, v)]=0$ which completes the proof. 
\end{proof}

In the following proof sketch, we suppress nonzero scalar factors. The exact statement uses the normalized canonical fillings of \cite[Definition~4.2]{RW25KhovanovHomologyExotic}; see Lemma~4.4 there for the normalization argument.

\begin{lemma}\label{lem:CLLF2}
    Let $[S]:\Sigma \to \Sigma' \in \mathcal{C}(X,L)$ be a morphism (\textit{i.e.} $\Sigma\subset \Sigma'$) . Suppose that $\mathfrak{O}'$ is an orientation on $\Sigma'$ and let $\mathfrak{O}=\mathfrak{O}'|_{\Sigma}$ be the induced orientation on $\Sigma$. Then 
\[ X(\Sigma, \mathfrak{O})=(\Sigma, \otimes X_{ \mathfrak{O}|_{K_i}} ), \qquad X(\Sigma', \mathfrak{O}')=(\Sigma', \otimes X_{ \mathfrak{O}'|_{K'_i}}).\]
Then in $\mathcal{S}^{\mathrm{Lee}}(X;L)$ we have
\[ [X(\Sigma, \mathfrak{O})]=[(\Sigma',\khr_{\text{Lee}}(S)( \otimes X_{ \mathfrak{O}|_{K_i}} )) ]= [(\Sigma', \otimes X_{ \mathfrak{O}'|_{K'_i}})]=[X(\Sigma', \mathfrak{O}')] \]
\end{lemma}

\begin{proof}[Proof sketch] It suffices, up to the normalization just noted, to show that $\khr_{\text{Lee}}(S)( \otimes X|_{K_i})\propto\otimes X|_{K_i'}+\dots$ where terms in $\dots$ give rise to vanishing terms when considered in $\mathcal{S}^{\mathrm{Lee}}(X;L)$. Without loss of generality, we may assume that $S$ has only one non-trivial component. If $S$ has boundary in both $\Sigma$ and $\Sigma'$ then we have $\khr_{\text{Lee}}(S)( \otimes X|_{K_i})\propto\otimes X|_{K_i'}$ by \eqref{eq:Leecob}. Otherwise, we may assume without loss of generality that $S$ is a cup or cap bounding an unknot.

In the case of a cup when $S:\emptyset \to U$ (\textit{i.e.}, $\Sigma'$ has an extra input unknot when compared with $\Sigma$), we have $\khr_{\text{Lee}}(S)(1)=1=a+b$ and so
\[ [X(\Sigma, \mathfrak{O})]=[(\Sigma',\otimes X|_{K_i}\otimes \khr_{\text{Lee}}(S)(1) ) ]= [(\Sigma',\otimes X|_{K_i}\otimes a) ]+ [(\Sigma',\otimes X|_{K_i}\otimes b) ], \]
where we have written the last expression as a sum of PLLFs. Exactly one of these summands will also be a CLLF with the desired form, whilst the other will vanish as per the previous proof.

 Finally in the case of a cap when $S:U \to \emptyset $ ( \textit{i.e.}, $\Sigma$ has an extra input unknot compared to $\Sigma'$), both $\khr_{\text{Lee}}(S)(a)$ and $\khr_{\text{Lee}}(S)(b)$ are nonzero scalars, and so
 \[ [X(\Sigma, \mathfrak{O})]=[(\Sigma',\otimes X|_{K'_i}\otimes \khr_{\text{Lee}}(S)(a \text{ or } b) ) ]\propto [(\Sigma',\otimes X|_{K'_i}) ].\qedhere \]
\end{proof}

\begin{proof}[Proof of Theorem \ref{thm:4.1main}] Lemmata \ref{lem:CLLF1} and \ref{lem:CLLF2} ensure that the map $\Phi$ is well defined.

To prove surjectivity of $\Phi$, we note that a double class $(\alpha_+, \alpha_-)$ can be represented by a pair of embedded surfaces $\Sigma_+, \Sigma_- \subset X$ which generically intersect transversely and whose boundaries partition $L$ into two links. After deleting balls around $\Sigma_+\cap \Sigma_-$ we may assume that $\Sigma=\Sigma_+\cup \Sigma_-$ is embedded. Then we can delete a local ball on each component of $\Sigma$ to ensure that $\Sigma$ can be compatibly framed with $L$, giving $\Sigma \in \mathcal{C}(X,L)$. Then under $\Phi$ we have $X(\Sigma_+, \Sigma_-)\mapsto e_{(\alpha_+,\alpha_-)}$ proving surjectivity.

To prove injectivity, let $\Sigma=\Sigma_+\cup \Sigma_-$,  $\Sigma'=\Sigma'_+\cup \Sigma'_-$ be two double skeins such that
\[\Phi(X(\Sigma_+,\Sigma_-))=\Phi(X(\Sigma'_+,\Sigma'_-))=e_{(\alpha_+,\alpha_-)}.\]
In \cite[Section~2.5]{RW25KhovanovHomologyExotic}, the argument that $\pi_0(\mathcal{C}(X,L) )\cong H^L_2(X)$, relies on a ``zig-zag" of morphisms in $\mathcal{C}(X,L)$, which in this case must be compatible with the double skein structures
\[\Sigma \to \Sigma_1 \leftarrow \Sigma_2 \to \dots \leftarrow \Sigma_r \to \Sigma'. \]
Tracking labels on each $\Sigma_i$ through this sequence, making use of Lemma \ref{lem:CLLF2} we have that 
\[ [X(\Sigma_+, \Sigma_-)]= [X((\Sigma_1)_+, (\Sigma_1) _-)]=\dots = [X(\Sigma'_+, \Sigma'_-)], \]
which proves injectivity of $\Phi$. 
\end{proof}

\begin{remark} We have neglected grading information during this lecture for brevity, however, we now note the following formulae for the basis elements $x_{\alpha_+,\alpha_-}:= \Phi^{-1}(e_{(\alpha_+,\alpha_-)})$:
\begin{itemize}
\item  $x_{\alpha_+,\alpha_-}$ has homological degree $h(x_{\alpha_+,\alpha_-})=- 2\alpha_+ \cdot \alpha_-$
\item  $x_{\alpha_+,\alpha_-}$ has homology class grading  $[x_{\alpha_+,\alpha_-}]=\alpha_+ + \alpha_-=:\alpha$
\item $x_{\alpha_+,\alpha_-} \pm x_{\alpha_-,\alpha_+}$ have quantum $\mathbb{Z}/ 4 \mathbb{Z}$-degrees
\[ q(x_{\alpha_+,\alpha_-} + x_{\alpha_-,\alpha_+})=\alpha^2 + \# L, \quad \& \quad  q(x_{\alpha_+,\alpha_-} - x_{\alpha_-,\alpha_+})=\alpha^2 + \# L+2, \]
respectively.
\item $x_{\alpha_+,\alpha_-}$ and $x_{\alpha_-,\alpha_+}$ have quantum degrees satisfying
\begin{align*} q(x_{\alpha_+,\alpha_-})=q(x_{\alpha_-,\alpha_+})&=\max_{\pm} q(x_{\alpha_+,\alpha_-} \pm x_{\alpha_-,\alpha_+})\\
&= \min_{\pm} q(x_{\alpha_+,\alpha_-} \pm x_{\alpha_-,\alpha_+})+2, \end{align*} where the last equality is valid only if $\alpha_+\neq \alpha_-$ in $H_2(X,L,\mathbb{Q})$ (in particular if $L\neq \emptyset$).
\end{itemize}    
\end{remark}

\begin{definition}[Lasagna $s$-invariant]
The \textit{lasagna} $\mathit{s}$\textit{-invariant} of $\alpha\in H^L_2(X)$ is:
\[s(X;L;\alpha):= q(x_{\alpha,0} ).\]
    
\end{definition}

%% file: talks/4-1/CLLFex.tex
\begin{tikzpicture}[scale=1]

\draw[] (1.5,0.4) circle (1.8);

\draw[gray, dashed] (1.5-1.8,0.4).. controls (1.5-1.8/2,0.4+1.8/6) and (1.5+1.8/2,0.4+1.8/6).. (1.5+1.8,0.4);
\draw[gray] (1.5-1.8,0.4).. controls (1.5-1.8/2,0.4-1.8/6) and (1.5+1.8/2,0.4-1.8/6).. (1.5+1.8,0.4);



\draw[] (0.75,0-0.3) circle (0.5);
\draw[gray, dashed] (0.75-0.5,-0.3).. controls (0.75-.5/2,-0.3+0.5/6) and (0.75+.5/2,-0.3+.5/6).. (.75+.5,-0.3);
\draw[gray] (0.75-0.5,-0.3).. controls (0.75-.5/2,-0.3-0.5/6) and (0.75+.5/2,-0.3-.5/6).. (.75+.5,-0.3);

\draw[] (2.25,0-0.3) circle (0.5);
\draw[gray, dashed] (0.75+1.5-0.5,-0.3).. controls (0.75+1.5-.5/2,-0.3+0.5/6) and (0.75+1.5+.5/2,-0.3+.5/6).. (.75+1.5+.5,-0.3);
\draw[gray] (0.75+1.5-0.5,-0.3).. controls (0.75+1.5-.5/2,-0.3-0.5/6) and (0.75+1.5+.5/2,-0.3-.5/6).. (.75+1.5+.5,-0.3);


\draw[red, very thick, dashed] (0.5,0).. controls (0.625,0.1) and (0.875,0.1)..(1,0)
;
\draw[red, very thick] (0.5,0).. controls (0.625,-0.1) and (0.875,-0.1)..(1,0)
;

\draw[red, very thick, dashed] (2,0).. controls (2.125,0.1) and (2.375,0.1)..(2.5,0);
\draw[red, very thick] (2+0,0).. controls (2+0.125,-0.1) and (2+0.375,-0.1)..(2+1/2,0)
;

\draw[red, very thick] (1+0,0+2).. controls (1+0.25,0.1+2) and (1+0.75,0.1+2)..(1+1,0+2)
;
\draw[red, very thick] (1+0,0+2).. controls (1+0.25,-0.1+2) and (1+0.75,-0.1+2)..(1+1,0+2)
;

\filldraw[gray,opacity=0.4] (0.5,0).. controls (0.625,-0.1) and (0.875,-0.1)..(1,0)
.. controls (1,+3/4) and (2,+3/4)..(2,0)
.. controls (2+0.125,-0.1) and (2+0.375,-0.1)..(2+1/2,0)
.. controls (2.5,1) and (2,1)..(2,2)
.. controls (1+0.75,-0.1+2) and  (1+0.25,-0.1+2) .. (1+0,0+2)
.. controls (1,1) and (0.5,1) ..(0.5,0)
;

\draw[] (1,0).. controls (1,+3/4) and (2,+3/4)..(2,0);
\draw[] (0.5,0).. controls (0.5,1) and (1,1)..(1,2);
\draw[] (2.5,0).. controls (2.5,1) and (2,1)..(2,2);


\node[anchor= north west] () at (2,2) {\color{red} $a$} ; 
\node[anchor= south east] () at (0.5,0) {\color{red} $a$} ; 
\node[anchor= south west] () at (2.5,0) {\color{red} $a$} ; 

\end{tikzpicture}

%% file: talks/4-1/CLLFnonex.tex
\begin{tikzpicture}[scale=1]

\draw[] (1.5,0.4) circle (1.8);

\draw[gray, dashed] (1.5-1.8,0.4).. controls (1.5-1.8/2,0.4+1.8/6) and (1.5+1.8/2,0.4+1.8/6).. (1.5+1.8,0.4);
\draw[gray] (1.5-1.8,0.4).. controls (1.5-1.8/2,0.4-1.8/6) and (1.5+1.8/2,0.4-1.8/6).. (1.5+1.8,0.4);



\draw[] (0.75,0-0.3) circle (0.5);
\draw[gray, dashed] (0.75-0.5,-0.3).. controls (0.75-.5/2,-0.3+0.5/6) and (0.75+.5/2,-0.3+.5/6).. (.75+.5,-0.3);
\draw[gray] (0.75-0.5,-0.3).. controls (0.75-.5/2,-0.3-0.5/6) and (0.75+.5/2,-0.3-.5/6).. (.75+.5,-0.3);

\draw[] (2.25,0-0.3) circle (0.5);
\draw[gray, dashed] (0.75+1.5-0.5,-0.3).. controls (0.75+1.5-.5/2,-0.3+0.5/6) and (0.75+1.5+.5/2,-0.3+.5/6).. (.75+1.5+.5,-0.3);
\draw[gray] (0.75+1.5-0.5,-0.3).. controls (0.75+1.5-.5/2,-0.3-0.5/6) and (0.75+1.5+.5/2,-0.3-.5/6).. (.75+1.5+.5,-0.3);


\draw[red, very thick, dashed] (0.5,0).. controls (0.625,0.1) and (0.875,0.1)..(1,0)
;
\draw[red, very thick] (0.5,0).. controls (0.625,-0.1) and (0.875,-0.1)..(1,0)
;

\draw[blue, very thick, dashed] (2,0).. controls (2.125,0.1) and (2.375,0.1)..(2.5,0);
\draw[blue, very thick] (2+0,0).. controls (2+0.125,-0.1) and (2+0.375,-0.1)..(2+1/2,0)
;

\draw[red, very thick] (1+0,0+2).. controls (1+0.25,0.1+2) and (1+0.75,0.1+2)..(1+1,0+2)
;
\draw[red, very thick] (1+0,0+2).. controls (1+0.25,-0.1+2) and (1+0.75,-0.1+2)..(1+1,0+2)
;

\filldraw[gray,opacity=0.4] (0.5,0).. controls (0.625,-0.1) and (0.875,-0.1)..(1,0)
.. controls (1,+3/4) and (2,+3/4)..(2,0)
.. controls (2+0.125,-0.1) and (2+0.375,-0.1)..(2+1/2,0)
.. controls (2.5,1) and (2,1)..(2,2)
.. controls (1+0.75,-0.1+2) and  (1+0.25,-0.1+2) .. (1+0,0+2)
.. controls (1,1) and (0.5,1) ..(0.5,0)
;

\draw[] (1,0).. controls (1,+3/4) and (2,+3/4)..(2,0);
\draw[] (0.5,0).. controls (0.5,1) and (1,1)..(1,2);
\draw[] (2.5,0).. controls (2.5,1) and (2,1)..(2,2);


\node[anchor= north west] () at (2,2) {\color{red} $a$} ; 
\node[anchor= south east] () at (0.5,0) {\color{red} $a$} ; 
\node[anchor= south west] () at (2.5,0) {\color{blue} $b$} ; 

\end{tikzpicture}

%% file: talks/4-2/4-2.tex
\textit{Talk by Tudor-Ioan Caba, notes by Yicheng Yang.}
\bigskip

\noindent \textbf{Goal}. Parallel to the $s$-invariant of links, we want to understand the $q$-filtration on $\mathcal{S}_0^{Lee}(X,L)$ better.

This is crucial to:
\begin{enumerate}
    \item Establishing non-vanishing results for $\SkLa(X,L)$, in the light of
    \begin{theorem}
        If $X$ is a 2-handlebody, then
        \[ \operatorname{rank} \mathcal{S}_{0,h,q}^2(X,L,\alpha)\ge \dim \text{gr}_q \mathcal{S}_{0,h}^{Lee}(X,L,\alpha); \]
    \end{theorem}
    \item Setting up genus bounds and extracting topological information.
\end{enumerate}

\section{The Lasagna $s$-invariant}

Recall that $\mathcal{S}_0^{Lee}(X,L)$ is isomorphic to the vector space $\bigoplus_{(\alpha_+,\alpha_-)\in H_2^{L,\times 2}(X)}\mathbb{Q}\,x_{\alpha_+,\alpha_-}$.

\begin{definition}[Lasagna $s$-invariant]
The lasagna $s$-invariant of the pair $(X, L)$ at the class $(\alpha_+,\alpha_-) \in H_2^{L,\times 2}(X)$ is defined via the normalization of the Lee lasagna generator $x_{\alpha_+, \alpha_-}$:
\begin{equation}
    s(X, L; \alpha_+, \alpha_-) = q(x_{\alpha_+, \alpha_-}) - 2\alpha_+ \cdot \alpha_- \in \mathbb{Z}\cup\{-\infty\}.
\end{equation}
In particular, the lasagna $s$-invariant of $(X, L)$ at $\alpha \in H_2^{L}(X)$ is defined as
\begin{equation}
    s(X, L; \alpha) = s(X, L; \alpha, 0) = q(x_{\alpha,0}) \in \mathbb{Z}\cup\{-\infty\}.
\end{equation}
\end{definition}

The two definitions are related via:
\begin{theorem}
    Let $X$ be a 2-handlebody, then
    \[ s(X,L;\alpha_+,\alpha_-) = s(X,(L,\partial(\alpha_+-\alpha_-)); \alpha_+-\alpha_-), \]
    where $(L,\partial(\alpha_+-\alpha_-))$ denotes the link $L$ with the given orientation.
\end{theorem}

We will prove the following basic properties.
\begin{theorem}
\begin{enumerate}
    \item \textbf{Normalization}: For the standard ball, $s(\mathbb{B}^4, L; *) = s_{\mathfrak{gl}_2}(L)+1 = -s(-L)-w(L)+1$, where $*$ denotes the unique class in $H_2^L(\mathbb{B}^4)$, $-L$ is the mirror of $L$, and $s$ is the classical Rasmussen invariant with its link generalization.
    \item \textbf{Additivity}: For $X=X_1\square X_2$, where $\square \in \{\#,\natural,\sqcup\}$, 
    \begin{equation}
        s(X_1 \square X_2, L_1 \sqcup L_2; \alpha_1 + \alpha_2) = s(X_1, L_1; \alpha_1) + s(X_2, L_2; \alpha_2).
    \end{equation}
    \item \textbf{Genus bound}: Let $S \subset X$ be an orientable surface with $\partial S = L$ representing the class $\alpha \in H_2(X, L)$. Then:
    \begin{equation}
        g(S) \ge \frac{s(X; L; \alpha) + \alpha^2-\#L}{2}.
    \end{equation}
    \item \textbf{Monotonicity}: For an embedding $i\colon X\hookrightarrow X'$, $s(X'; i_*\alpha) \le s(X; \alpha)$.
\end{enumerate}
\end{theorem}

\begin{proof}
\begin{enumerate}
    \item It follows from the isomorphism $\mathcal{S}^{Lee}_{0}(\mathbb{B}^4,L)\cong \khr^{Lee}(L)$.
    \item The proposition hinges on the fact that $\khr^{Lee}$ is strictly monoidal, thus
    \[ \mathcal{S}^{Lee}_{0}(X_1\square X_2,L_1\sqcup L_2)\cong \mathcal{S}^{Lee}_{0}(X_1,L_1)\otimes \mathcal{S}^{Lee}_{0}(X_2,L_2). \]
\end{enumerate}
The proofs of 3 and 4 will be deferred.
\end{proof}

\section{Gluing Formula and Genus Bounds}

\paragraph{Setup.}
Let $\partial X_1=Y_1\sqcup Y_3$, $\partial X_2=Y_2\sqcup (-Y_3)$, $X = X_1 \cup_{Y_3} X_2$. Fix framed oriented links $L_1\subset Y_1$, $L_0\subset Y_3$, and $L_2\subset Y_2$, and a properly embedded oriented surface $S\subset X_2$ with $\partial S=(-L_0)\sqcup L_2$. We obtain a morphism between lasagna modules:
\begin{equation}
    \Phi: \mathcal{S}_0^{Lee}(X_1, L_1\sqcup L_0) \rightarrow \mathcal{S}_0^{Lee}(X, L_1 \sqcup L_2),
\end{equation}
which sends $[(\Sigma,v)]$ to $[(\Sigma\cup S, v)]$ when $S$ is framed. We add more input balls if $S$ is unframed.

Recall \cite[Theorem~4.9]{RW25KhovanovHomologyExotic}, which gives an explicit formula for $\Phi$.
\begin{theorem}
    Assume that every component of $S$ intersects with $L_0$. Then
    \[ \Phi(x_{\alpha,0})=2^{n(S)}x_{\alpha\cup [S],0}, \]
    where $n(S)=\frac{1}{2}\left( -\chi(S)+\#\partial_+ S-\#\partial_- S \right)$.
\end{theorem}
The condition ensures that there is a unique double skein structure on $S$ compatible with $\alpha$.

Since $\Phi$ is of quantum filtration degree $-\chi(S)-[S]^2$, we conclude that:
\begin{theorem}[Gluing Inequality]
Assume that every component of $S$ meets $L_0$. For every class $\alpha\in H_2^{L_1\sqcup L_0}(X_1)$,
\begin{equation}
    s(X; L_1 \sqcup L_2; \alpha \cup [S]) \le s(X_1; L_1 \sqcup L_0; \alpha) - \chi(S) - [S]^2.
\end{equation}
\end{theorem}

\paragraph{Specialization 1.}
When $\partial X_1=Y_3$, $s(X_1\cup_{Y_3} X_2,L_2,\alpha\cup [S])\le s(X_1,L_0,\alpha)-\chi(S)-[S]^2$.

\paragraph{Specialization 2.}
We return to the classical case of links in $\mathbb{S}^3$. Set $Y_2=Y_3=\mathbb{S}^3$, $X_1=\mathbb{B}^4$, $X_2=\mathbb{S}^3\times I$. Then $S$ is a cobordism between links $L_0,L_2$. The inequality reads:
\begin{equation}
    s(\mathbb{B}^4,L_2;*)\le s(\mathbb{B}^4,L_0;*)-\chi(S)-\underbrace{[S]^2}_{=0}.
\end{equation}
For a genus-$g$ cobordism from a knot $L_0$ to the unknot, apply this inequality to the mirror cobordism with zero boundary framings. The normalization above gives the classical inequality:
\begin{equation}
    s(L_0) \le 2g.
\end{equation}

Let $S$ be a connected properly embedded oriented surface in $X$ with boundary $L$. Remove a small ball meeting $S$ in a disk. We may view $(X\setminus \mathbb{B}^4, S^\circ)$ as a cobordism from $(\mathbb{S}^3,U)$ to $(\partial X,L)$. Applying the inequality yields:
\begin{equation}
    s(X,L;[S])\le \underbrace{s(\mathbb{B}^4,U;*)}_{=1}-\chi(S^\circ)-[S^\circ]^2.
\end{equation}
Since $\chi(S^\circ)=1-2g(S)-\#L$, this gives the stated genus bound. For disconnected $S$, remove one disk from each component and use additivity. When $L=\emptyset$, the boundary correction vanishes.

\paragraph{Specialization 3.}
Let $i\colon X\hookrightarrow X'$ be an embedding. We may view $(X'\setminus \text{int } X,\varnothing)$ as a cobordism from $(\partial X,\varnothing)$ to $(\partial X',\varnothing)$. Then
\begin{equation}
    s(X';i_*\alpha) \le s(X; \alpha).
\end{equation}

We finally focus on the special case of concordances. Recall that a concordance between knots $K,K'$ is an embedded surface $C\subset \mathbb{S}^3\times I$ relative to $K,K'$, and diffeomorphic to $\mathbb{S}^1\times I$.
Fix an integer framing $n$ on both knots, and write $X_K=X_n(K)$ and $X_{K'}=X_n(K')$. The framed concordance $C$ induces an embedding $i\colon X_K \hookrightarrow X_{K'}$. The induced map $i_*$ on $H_2$ is an isomorphism.

\begin{theorem}
\begin{enumerate}
    \item $i$ induces an isomorphism $\mathcal{S}_0^{Lee}(X_K) \cong \mathcal{S}_0^{Lee}(X_{K'})$ between tri-graded, quantum-filtered vector spaces;
    \item $s(X_K, \alpha) = s(X_{K'}, i_*\alpha)$.
\end{enumerate}
\end{theorem}
\begin{proof}
    Apply Specialization 3 twice, with the roles of $K,K'$ exchanged.
\end{proof}
Note that this does not hold for $\mathcal{S}_0^2$.

%% file: talks/4-3/4-3.tex
\textit{Talk by Mateusz Kujawski, notes by Maartje Wisse.}
\bigskip

\noindent Our aim is to prove the following:
\begin{theorem}[\cite{RW25KhovanovHomologyExotic}, Proposition 5.4] \label{maintheorem4-3}
    Let $X= B^4 \cup_K \{\text{some 2-handles}\}$ where $K$ is some link. Let $L$ be some other link in $\partial X$ and fix $\alpha \in H_2^L(X) \simeq \mathbb Z^m$. Then 
    \begin{displaymath}
        s(X;L;\alpha) = \lim_{r \to \infty^m}\left(s_{\mathfrak{gl}_2}(K(\alpha^+ + r, \alpha^- +r) \cup L)-2|r|\right)-|\alpha| +1
    \end{displaymath}
    which, by the definition of the $s$-invariant and letting $K(r)=K(\alpha^+ + r, \alpha^- +r) \cup L$, can be expressed as
    \begin{displaymath}
         s(X;L;\alpha) = -\lim_{r \to \infty^m}\left(s(-K(r))+2|r|\right)- w(K(\alpha^+, \alpha^-)\cup L)-|\alpha| +1
    \end{displaymath}
    where $r \in \mathbb Z_{\geq 0}^m$ and $|r|= \sum_i |r_i|$.
\end{theorem}
\textbf{N.B.}: The isomorphism  $H_2^L(X) \simeq \mathbb Z^m$ is not canonical!
\section{Definitions}
\begin{figure}[h]
    \centering
    \includegraphics[width=0.5\linewidth]{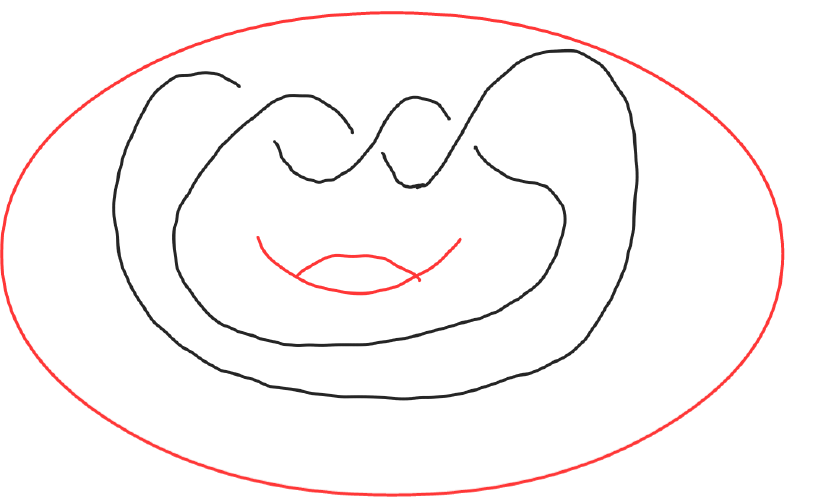}
    \caption{The torus knot $T(2,-3)$}
    \label{torusknot}
\end{figure}

\begin{figure}[h]
    \centering
    \includegraphics[width=0.5\linewidth]{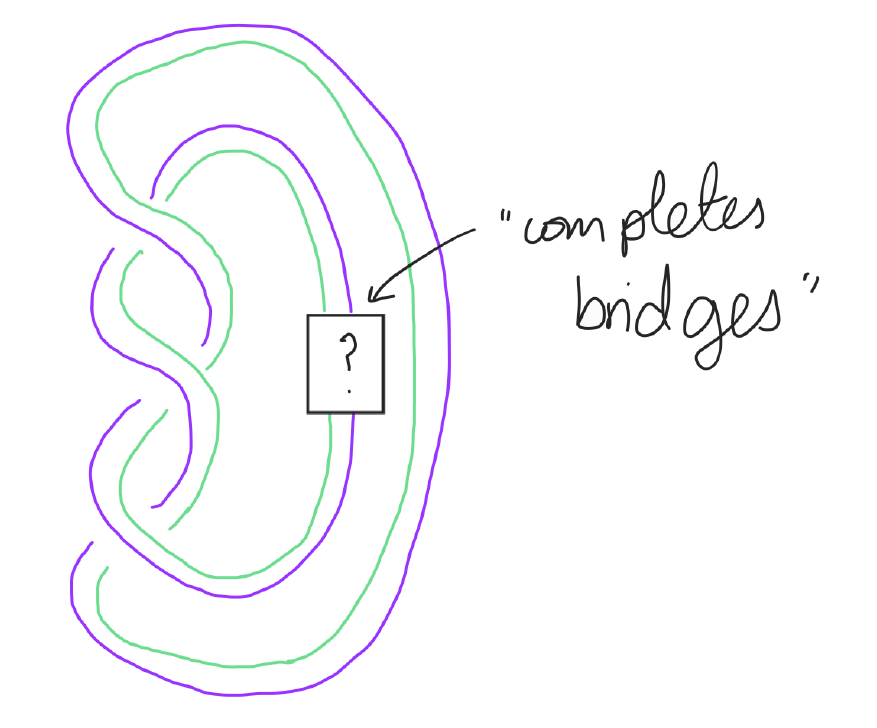}
    \caption{The torus link $T(4,-6)= 2T(2,-3)$, where the ``?" section represents the completion of the bridges}
    \label{toruslink}
\end{figure}

\begin{figure}[h]
    \centering
    \includegraphics[width=0.5\linewidth]{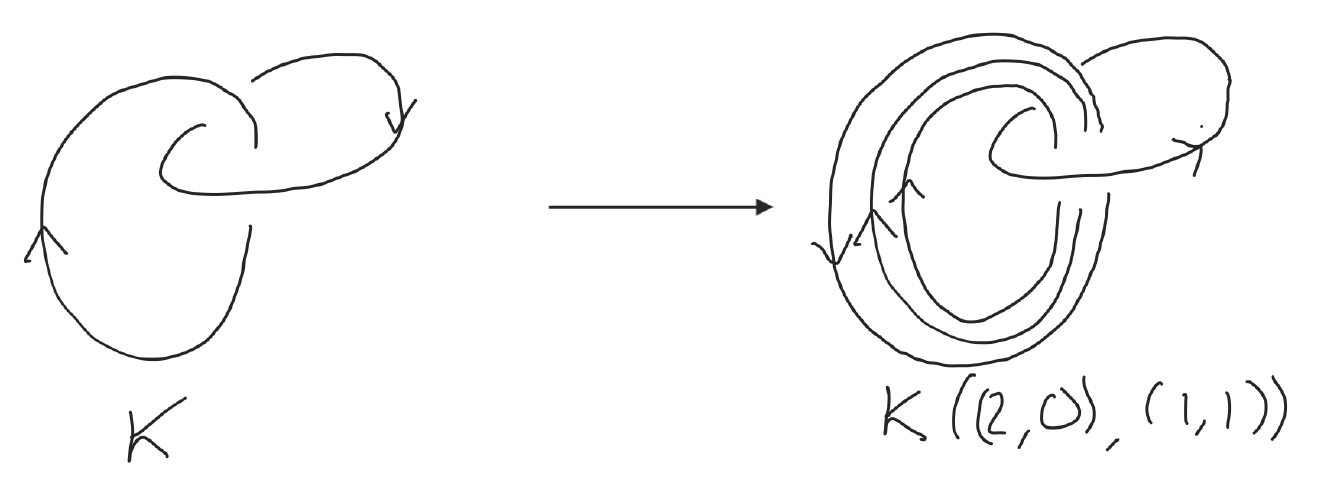}
    \caption{A cable of the Hopf link, with $k^+=(2,0)$ and $k^-= (1,1)$}
    \label{cables}
\end{figure}

We state some useful definitions:
The \textit{torus knot} $T(p,q)$, where $p,q$ are coprime integers, is given by taking a curve in $S^1 \times S^1$ that goes along the longitude $S^1 \times \{1\}$ $p$-times and the meridian $\{1\} \times S^1$ $q$-times. An example is given in Figure \ref{torusknot}. 
\textbf{Engineer's definition:} We take p strands and make q bridges.
This generalises to links $T(n,m)$, where we don't require $n,m$ to be coprime and let $d=\gcd(n,m)$, $n_1=n/d$ and $m_1=m/d$. Then $T(n,m)= d\text{-copies of } T(n_1, m_1)$, as illustrated in Figure \ref{toruslink}. 
We can also define the \textit{$(k^+, k^-)$-cable} of a link $K$ to be the link obtained by replacing each component $K_i$ with $k_i^++ k_i^-$ parallel copies, where $k_i^+$ copies are  positively oriented and $k_i^-$ copies are negatively oriented. An example is given in Figure \ref{cables}.
\section{Useful preliminaries}
Here we state some useful lemmas. 
\begin{lemma}[\cite{Lee05}, Proposition 4.3 and \cite{Ren24}, Section 4]
    We fix $p,q$ such that $p+q=d$, $p\geq q$, then we have:
    \begin{displaymath}
        \textit{Kh}^{2n_1m_1pq}_{\text{Lee}}(T(n,m))= \mathbb Q \langle X \subseteq \{1,\ldots,d\}|\#X = p \text{ or } \# X = q\rangle\\
    \end{displaymath}
    and the Lee homology vanishes in homological degrees outside $\{2n_1m_1pq\mid p,q\in\mathbb{Z}_{\geq 0},\ p+q=d\}$.
\end{lemma}
We also have the following:
\begin{lemma}[``Halve the dimensions"]
    If we again fix $p,q$ such that $p+q=d$, $p\geq q$, then we additionally have:
    \begin{displaymath}
        \textit{Kh}^{2n_1m_1pq}_{\text{Lee},0}(T(n,m))\simeq \mathbb Q \langle X \subseteq \{1,\ldots,d\}| \# X = q\rangle
    \end{displaymath}
    and 
    \begin{displaymath}
        \text{gr}(\textit{Kh}^{2n_1m_1pq}_{\text{Lee}}(T(n,m)))\simeq \textit{Kh}^{2n_1m_1pq}_{\text{Lee},0}(T(n,m)) \otimes \{\mathbb Q \oplus \mathbb Q\{2\}\}\\
    \end{displaymath}
\end{lemma}
\section{$S_d$ symmetry}
The symmetric group acts on cables by isotopies. This action has two important properties:
\begin{enumerate}
    \item This action preserves
    \begin{itemize}
        \item Homological grading
        \item $q$-filtration
    \end{itemize}
    \item Rasmussen's canonical generators can be chosen such that this action interchanges them
\end{enumerate}

\begin{lemma}[\cite{Ren24}, Proposition 4.2]
    As representations, we have:
    \begin{displaymath}
        \textit{Kh}^{2n_1m_1pq}_{\text{Lee},0}(T(n,m))\simeq \bigoplus_{r=0}^q (d-r,r)
    \end{displaymath}
    where $(a,b)$ is the irreducible $S_{a+b}$-representation over $\mathbb Q$ coming from the Young diagram 
    (see \cite[Section~4.1]{FH91} for the hook-length formula):
    \begin{center}
        \begin{tikzpicture}
            \draw (0,0) -- (2.5,0)--(2.5,0.5) --(0,0.5) -- cycle;
            \draw (0,0) -- (1.9, 0) -- (1.9, -0.5) -- (0,-0.5) -- cycle;
            \node at (1.25,0.25) [] {$a$};
            \node at (0.95,-0.25) [] {$b$};
        \end{tikzpicture}
    \end{center}
    (the Young diagram has only two rows as we work over $\mathfrak{gl}_2$ - in $\mathfrak{gl}_n$, we would expect to have more rows!)
    Moreover, we can compute the q-structure of these explicitly; as $S_d$ respects the filtration structure, all non-zero elements in a given irreducible summand $V$ will have the same filtration degree, denoted $q(V)$.
\end{lemma}
\section{Proof of Theorem \ref{maintheorem4-3}}
We provide a brief sketch of the ideas used (N.B. We can consider the terms we work with up to terms that are non-increasing/independent of r):
\begin{itemize}
    \item We can pass from the classical $s$-invariant to $s_{\mathfrak{gl}_2}$ by the definition of $s_{\mathfrak{gl}_2}$
    \item Letting $(e_t)_i=\begin{cases}
        0 \text{ if } i\neq t
        \\ 1 \text{ if } i= t
    \end{cases}$
    we consider a perturbation of $K(\alpha^+ + r, \alpha^-+r)$ to $K(\alpha^+ + r +e_t, \alpha^-+r+e_t)$. 
    \item $\mathcal S^{\text{Lee}}_0(X;L;\alpha) \simeq \text{colim}_{r \in \mathbb Z_{\geq 0}^m} \textit{KhR}_{\text{Lee}}(K(r))^{S_r}\{\}$ (from here we omit the grading shift we have denoted by $\{\}$), where we can write $S_r= S_{|\alpha_1|+2r_1} \times S_{|\alpha_2|+2r_2} \times \cdots$
    \item The orientations of $K(r)$ correspond to tuples $(X_1, \ldots, X_m)$, with each $X_i \subset \{1, \ldots, |\alpha_i|+2r_i\}$
    \item The orientations that agree with the $H_2^L$-grading $\alpha$ are $X_i$ such that \begin{equation}\label{*}
        \#X_i= \alpha_i^+ + r_i
    \end{equation}
    \item The canonical Lee lasagna generator $x_{\alpha,0}$ is represented in the colimit by an invariant element $x^{\text{inv}}(r)=c_r\sum x_{(X_1,\ldots,X_m)}$, where $c_r\in\mathbb{Q}^{\times}$ and the sum runs over tuples satisfying \eqref{*}.
    \item $s(X;L;\alpha) = \lim_{r \to \infty^m}\left(q(x^{\text{inv}}(r))-|\alpha|-2|r|\right)$. The goal is to show that this limit is unchanged when $q(x^{\text{inv}}(r))$ is replaced by $s_{\mathfrak{gl}_2}(K(r))+1=q(x_{X_1 \cdots X_m})$.
    \item The filtration gives $q(x^{\text{inv}}(r)) \leq q(x_{X_1 \cdots X_m})$.
    \item Passing to the limit formula:
    \begin{displaymath}
        \lim_{r \to \infty^m}\left(q(x^{\text{inv}}(r))-|\alpha|-2|r|\right) \leq \lim_{r \to \infty^m}\left(s_{\mathfrak{gl}_2}(K(r))+1-|\alpha|-2|r|\right).
    \end{displaymath}
    The reverse inequality requires additional control of the symmetric-group representations and their filtrations. We refer to the proof of \cite[Proposition~5.4]{RW25KhovanovHomologyExotic} for this step.
\end{itemize}

%% file: talks/5-1/5-1.tex
\newcounter{casenum}
\newenvironment{caseof}{\setcounter{casenum}{1}}{\vskip.5\baselineskip}
\newcommand{\case}[1]{\vskip.5\baselineskip\par\noindent {\bfseries Case \arabic{casenum}:} #1\addtocounter{casenum}{1}}

\textit{Talk by Amey Joshi, notes by Dominik Gdesz.}
\bigskip

\section{Introduction}We have already seen a method to prove the triviality of skein lasagna modules in Lecture \ref{lec8}. Now it is time to have a tool for calculating skein lasagna modules and lasagna s-invariants in more non-trivial cases:
\begin{theorem}[\cite{RW25KhovanovHomologyExotic}, Theorem 1.13] \label{RWtheorem1.13}
    Let $X= X_n(K)$ for some knot $K$, and let $n_-(K)$ be the minimum number of negative crossings among diagrams of $K$. Then:

        \begin{enumerate}[(1)]
\item If $n<-2n_-(K)$, then $s(X;0)=0$ and $\mathcal S_{0,0,q}^2(X;0)\otimes\mathbb{Q}=gr_q(\mathcal S_{0,0}^{Lee}(X;0))=\begin{cases}\mathbb{Q},&q=0\\0,&q\ne0.\end{cases}$
\item If $K$ is positive, then for $n\le0$, $s(X;0)=0$, $s(X;1)=s(K)-n$. For $n<0$,
\begin{displaymath}\mathcal S_{0,0,q}^2(X;1)\otimes\mathbb{Q}=gr_q(\mathcal S_{0,0}^{Lee}(X;1))=\begin{cases}\mathbb{Q},&q=s(X;1),s(X;1)-2\\0,&\text{otherwise}.\end{cases}\end{displaymath}
\end{enumerate}
\end{theorem}

\begin{example}
    Take $K$ to be the unknot $U$. Theorem \ref{RWtheorem1.13} gives $s(X_n(U);0)=0$ for $n\leqslant0$. By the rank inequality, this implies:
    \begin{displaymath}\mathcal S_{0}^2(X_n(U))\neq0.\end{displaymath}
    On the other hand using Theorem \ref{thm: vanishing result} we get that for $n\geqslant -TB(-U)=1$:
    \begin{displaymath}\mathcal S_{0}^2(X_n(U))=0.\end{displaymath}
     
\end{example}

\section{Sketch of the proof of Theorem \ref{RWtheorem1.13}}
First, we have to deal with notational issues. In order to use the same notation as in the proof of Theorem 5.5 in \cite{RW25KhovanovHomologyExotic} (from which \ref{RWtheorem1.13} follows) we will use $p$ to denote our framing of $K$ and $\alpha$ as the homology class that is of interest to us. While working with $KhR_2$ and $S_0^2$ we will always implicitly use rational coefficients. Throughout the proof we will assume that the conditions from Theorem \ref{RWtheorem1.13} hold, i.e. that we work in one of the following cases:
\begin{caseof}
  \case{$p<-2n_-(K)$ and $\alpha=0$.} 
  \case{$K$ is positive, $p<-2n_-(K)$ and $\alpha=1$.} 
  \case{$K$ is positive, $p=0$ and $\alpha=0$ or $1$.}
\end{caseof}
Choose a diagram $D$ realizing $n_-(K)$ (a positive diagram when $K$ is positive), and write $n_-=n_-(D)$ and $w=w(D)$. Adding positive kinks if needed, assume $w\geq p$. In the remainder of the proof, $n$ denotes the number of cable strands. Recall that:
\begin{displaymath}
    \mathcal S_{0}^\bullet(X_p(K),\alpha)\simeq\text{colim}_{r\in\mathbb{Z}_{\geq 0}} \textit{KhR}_{\bullet}(K^p(\alpha+r,r))^{S_{\alpha+2r}}\{-|\alpha|-2|r|\},
\end{displaymath}
where maps in the colimit are induced by dotted annular creation. We will be therefore able to conclude about $S_0^\bullet(X_p(K),\alpha)$ by working with $KhR_\bullet$.
Our proof will be organized as follows:

\begin{enumerate}[Step 1:]
\item Show that $KhR_2(K^p(\alpha+r,r))\cong gr(KhR_{Lee}(K^p(\alpha+r,r)))$ in homological degree $0$.
\item Show that the dotted annular creation map $KhR_2^0(K^p(\alpha+r,r))\to KhR_2(K^p(\alpha+r+1,r+1))$ is injective in homological degree $0$.
\item Conclude that $S_{0,0}^2(X;\alpha)\otimes \mathbb{Q}=gr(S^{Lee}_{0,0}(X;\alpha))$.
\item Compute $s(X,\alpha)$ by looking at $KhR_{Lee}^0(K^p(\alpha+r,r))$ as filtered $S_{\alpha+2r}$ representation and passing to the limit with $r$.
\end{enumerate}

\textbf{Steps 1 and 2:}
    We define the renormalized Khovanov-Rozansky homology as:
    \begin{displaymath}
        \widetilde{KhR}_2(L)\coloneq KhR_2(L)[\frac{1}{2}w(L)]\{-\frac{1}{2}w(L)\}.
    \end{displaymath}
    and denote the corresponding Poincaré polynomial by $\widetilde{P}(L)(t,q)$. We say that two (Laurent) polynomials $P_1,P_2$ satisfy $P_1\leq P_2$ if this inequality holds for corresponding coefficients in every degree. Our main tool will be the following comparison lemma:
\begin{lemma}[\cite{RW25KhovanovHomologyExotic}, Lemma 5.8] \label{RWlemma5.8}
    Let $K$ be a knot and $p\leq w$, then:
    \begin{displaymath}
        \widetilde{P}(K^p(n))\le \sum_{\substack{0\le n'\le n\\2|n-n'}}R_{n,n',w-p}\tilde P(K^w(n'))
    \end{displaymath}
    for some polynomials $R_{n,n',w-p}$ independent of $K$ of the form:
    \begin{displaymath}
        R_{n,n',w-p}=t^\frac{-(w-p){n'}^2}{2}q^\frac{(w-p)({n'}^2+2n')}{2} \sum_{r=0}^{\frac{n-n'}{2}}\dim\left(\frac{n+n'}{2}+r,\frac{n-n'}{2}-r\right)q^{2r}+\text{lower $t$-degree terms}
    \end{displaymath}Here $(a,b)$ denotes the irreducible $S_{a+b}$ representation given by the Young diagram $(a,b)$. Moreover, if this inequality is sharp in the highest $t$-degree of the left hand side and $n\ge2$, then the dotted annular creation map $KhR_2(K^p(n-2))\to KhR_2(K^p(n))$ is injective in this degree.
\end{lemma}
\begin{proof}
    Can be found in Appendix A of \cite{RW25KhovanovHomologyExotic}.
\end{proof}
It will later turn out that the highest non-trivial $t$-degree is equal to $0$ after unrenormalization. We will now use $\widetilde{P}_{Lee}(t,q)$ to denote the Poincare polynomial of $gr(KhR_{Lee})$. Since there is a spectral sequence from $KhR_2$ to $KhR_{Lee}$, we also have:
\begin{displaymath}
    \widetilde{P}_{Lee}(K^p(n))\leq \widetilde{P}(K^p(n)).
\end{displaymath}
Therefore we have bounded $ \widetilde{P}(K^p(n))$ both from above and below. We would like to show that if $n\equiv \alpha \mod 2$, then in the highest $t$-degree we have also:
\begin{displaymath}
    \sum_{\substack{0\le n'\le n\\2|n-n'}}R_{n,n',w-p}\tilde P(K^w(n'))\leq\widetilde{P}_{Lee}(K^p(n)),\tag{$\star$}
\end{displaymath}
so the following sequence of inequalities collapses:
\begin{displaymath}
    \widetilde{P}_{Lee}(K^p(n))\le \widetilde{P}_{}(K^p(n))\le\sum_{\substack{0\le n' \le n\\2|n-n'}}R_{n,n',w-p}\tilde P(K^w(n'))\le \widetilde{P}_{Lee}(K^p(n)).
\end{displaymath}
From this we will at the same time conclude that the spectral sequence degenerates (hence accomplishing step $1$) and that the last part of the statement of Lemma \ref{RWlemma5.8} holds (hence, by composing with the orientation reversing isomorphism $KhR_2(K^p(n))\to KhR_2(K^p(n-r,r))$, accomplishing step $2$). \\
\indent Take a look at the left-hand side of $(\star)$. Taking into account the highest $t$-degree of $R_{n,n',w-p}$, the renormalization and estimating the highest non-trivial $t$-degree of $\widetilde{P}(K^w(n'))$ by its number of negative crossings we get that the highest non-trivial $t$-degree of the left hand side of $(\star)$ is bounded above by:
\begin{displaymath}
    \max_{\substack{0\le n'\le n\\2|n-n'}}\{-\frac{1}{2}(w-p){n'}^2+\frac{1}{2}w(K^w(n'))+ n_-(K^w(n'))\}=\max_{\substack{0\le n'\le n\\2|n-n'}}\{\frac{p+2n_-}{2}{n'}^2\}.
\end{displaymath}
Since in any case $\alpha\in \{0,1\},\ \alpha\equiv n\mod 2$ and $p+2n_-\le 0$, we have that:
\begin{displaymath}
    \frac{p+2n_-}{2}{n'}^2\le\frac{p+2n_-}{2}\alpha^2.
\end{displaymath}
In case $1$ equality is achieved only for $n'=0$, in case $2$ for $n'=1$ and in case $3$ it is achieved for all $n'$. In all of these cases $K^w(n')$ are positive links and we can use the Proposition 6.1 from \cite{khovanov2002patternsknotcohomologyi} (adapted to the setting of Khovanov-Rozansky homology) to compute its highest $t$-degree parts. On the other hand the rank of $\widetilde{P}_{Lee}(K^p(n))$ at $\frac{p+2n_-}{2}\alpha^2$ is equal to the number of orientations of $K^p(n)$ with writhe equal to $(p+2n_-)\alpha^2$, which again can be computed without much trouble. Comparing the results of these computations we get the inequality $(\star)$ and after unrenormalization we can see that our highest $t$-degree is equal to $0$. \\
\\
\indent \textbf{Step 3:} From step $1$ we know that $KhR_2(K^p(\alpha+r,r))\cong gr(KhR_{Lee}(K^p(\alpha+r,r)))$ in homological degree $0$. Now it suffices to use the functoriality of Lee spectral sequence and pass to the limit in the $2$-handlebody formula. Note that although the dotted annular creation map is injective, we do not know whether the same holds for its symmetrized analogue, which is needed in order to compute $S_{0,0}^{Lee}(X,\alpha)$. Therefore it may happen that there are non-trivial elements of filtration degree $-\infty$ in $S_{0,0}^{Lee}(X,\alpha)$ and in general we only have the inequality:
\begin{displaymath}
    \dim(S_{0,0}^{Lee}(X,\alpha))\geq \dim(S_{0,0}^{2}(X,\alpha)) 
\end{displaymath}
instead of an actual equality.\\
\\
\indent \textbf{Step 4:}
The dotted annular creation map on Lee homology is a filtered degree $2$ map and its associated graded morphism is injective in homological degree $0$ (which we know from step 2). We can conclude, that in this homological degree the dotted annular creation map raises degree of every element by exactly two. Now it suffices to use the formula:
\begin{displaymath}
    s(X;\alpha) = \lim_{r\to\infty}\left(s^{inv}_{\mathfrak{gl}_2}(K^p(\alpha+r,r)) - |\alpha| - 2|r|\right)=\lim_{r\to\infty}\left(s_{\mathfrak{gl}_2}(K^p(\alpha))+1+2|r| - |\alpha| - 2|r|\right).
\end{displaymath}
\indent

%% file: talks/5-2/5-2.tex
\renewcommand{\CP}{\overline{\mathbb{CP}^2}}
\renewcommand{\S}{\mathcal{S}}
\newcommand{\Q}{\mathbb{Q}}
\newcommand{\gr}{\operatorname{gr}}
\newcommand{\Lee}{\mathrm{Lee}}
\newcommand{\Z}{\mathbb{Z}}

\textit{Talk by Filippos Ilarion Sytilidis, notes by John Huerta.}
\bigskip

\noindent
Our dream manifold invariant is both \emph{strong} and \emph{computable}. For skein
lasagna, its strength can be seen in its ability to distinguish Akbulut's exotic pair
of 4-manifolds; its computability can be seen for unknot traces, such as
$S^2 \times D^2 = X_0(U)$ and $X_{-1}(U)$, which becomes $\CP$ upon attaching a
4-handle. We will discuss these in turn.

\section{Akbulut's example}

For what follows, recall that the $n$-trace of a knot $K$, denoted $X_n(K)$, is the
4-manifold obtained from attaching an $n$-framed 2-handle to a knot
$K \subset S^3 = \partial B^4$. Akbulut's exotic pair is constructed as the
($-1$)-trace of two different knots, namely the mirror of the knot $5_2$ and the
pretzel knot $\Sigma(3, -3, -8)$:
\[ X_1 = X_{-1}(-5_2), \quad X_2 = X_{-1}(\Sigma(3, -3, -8)) . \]

\begin{figure}[h]
  \begin{center}
    \includegraphics[scale=0.5]{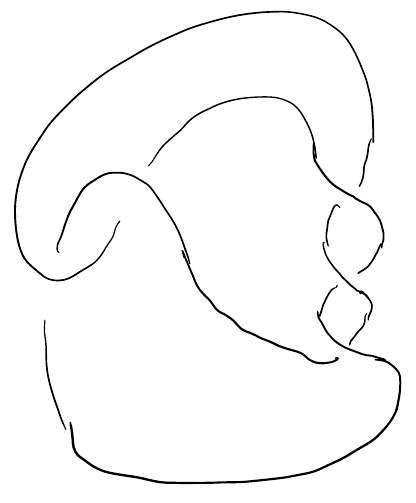}
    \hskip 2em
    \includegraphics[scale=0.5]{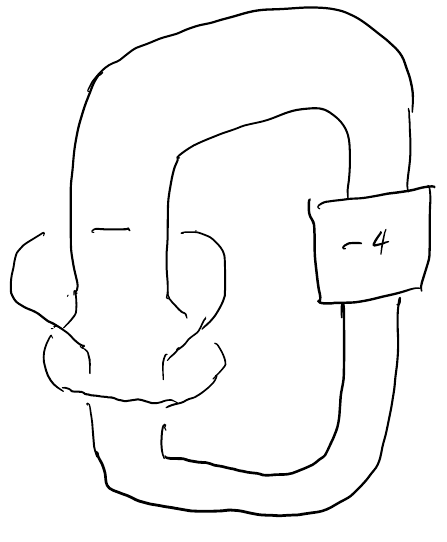}
  \end{center}
  \caption{The knots $-5_2$ (left) and $\Sigma(3,-3,-8)$ (right).}
\end{figure}

\subsection{The origin of Akbulut's pair}

Akbulut's pair did not come out of thin air. He was studying the following Mazur
manifold, $M$, constructed by gluing a 1-handle and a 2-handle to $B^4$
\cite{Akbulut1}. The manifold $M$ is an example of a ``fake 4-ball'': it is compact
and contractible with boundary a homology 3-sphere.

\begin{center}
\includegraphics[scale=0.6]{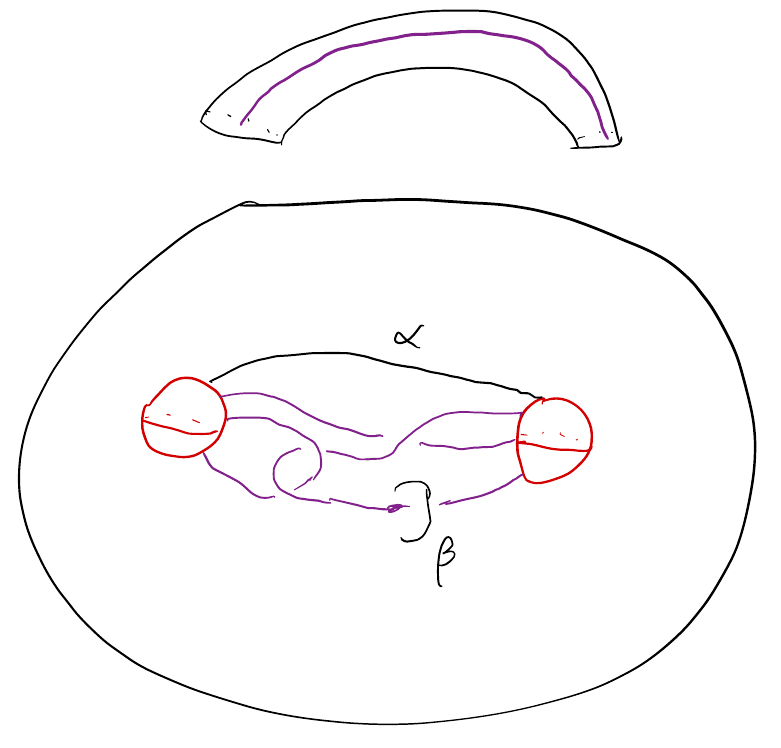}
\end{center}

\noindent
In this picture, we attach a 1-handle to two points in $B^4$, to obtain an
$S^1 \times B^3$. We then attach a 2-handle to the 0-framed knot illustrated in
purple to obtain $M$. Besides the knot in purple, we have illustrated two additional
curves, $\alpha$ and $\beta$. Note that strands ending on either of the two balls in
red are to be understood as continuing through the 1-handle, without any knotting
inside the 1-handle.

The Mazur manifold $M$ has the following Kirby diagram, $D$. Here, the dotted circle
is the linking circle of the 1-handle, and the 2-handle is attached to the 0-framed
knot passing through the dotted circle. Two extra curves, $\alpha$ and $\beta$, are
illustrated. They sit in $M$ and are not part of the diagram.

\begin{center}
\includegraphics[scale=0.6]{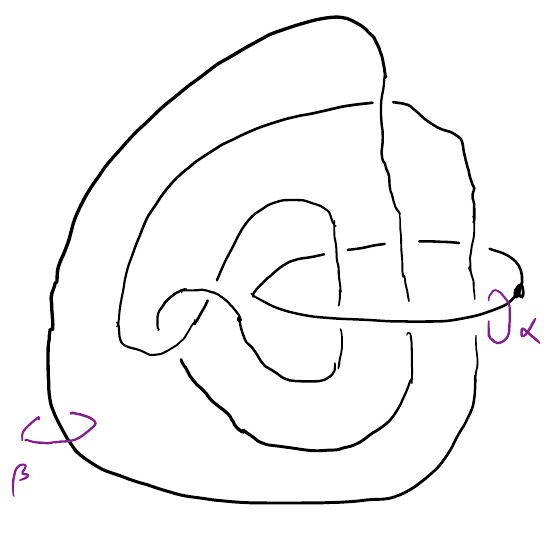}
\end{center}

Akbulut showed that there is a diffeomorphism $\partial M \to \partial M$ that
exchanges $\alpha$ and $\beta$. Now construct new manifolds, $M^\alpha$ and
$M^\beta$, by attaching a $(-1)$-framed 2-handle along $\alpha$ and $\beta$,
respectively. We have a diffeomorphism $\partial M^\alpha \to \partial M^\beta$. By
Boyer, we have a homeomorphism $M^\alpha \to M^\beta$.

Using the Kirby calculus, it is straightforward to check that $D \cup \alpha$ is
equivalent to $-5_2$, while $D \cup \beta$ is equivalent to $\Sigma(3, -3, -8)$. This
is where these particular knots come from. By the previous observations, this also
proves that $\partial X_1 \cong_{C^\infty} \partial X_2$ and $X_1 \cong_{C^0} X_2$,
setting up the possibility that we have an exotic pair.

\subsection{Akbulut's pair is exotic}

Ren and Willis give two proofs that Akbulut's example is exotic. Both make essential
use of the fact that $\Sigma(3,-3,-8)$ is slice, which is easy to see: there is a knot
cobordism with the unknot constructed by adding a handle on the upper right two
strands.

\begin{proof}[First proof.]
  We use the fact that $-5_2$ is a positive knot, and $s(-5_2) = 2$. Since the
  framing is negative, it follows from the main result of Lecture \ref{lec13} that
  \[ \S^2_{0,0,q} (X_1, 1) \otimes \Q \cong \gr_q \S^\Lee_{0,0}(X_1, 1) \cong \left\{ \begin{matrix} \Q \mbox{
          if } q = 1, 3, \\ 0 \mbox{ otherwise. }\end{matrix} \right.
  \]
  The support in degrees $q = 1, 3$ is fixed by the lasagna $s$-invariant,
  $s(X_1, 1) = s(-5_2) - (-1) = 3$.

  On the other hand, thanks to the rank inequality from Lecture \ref{lec9}, we have:
  \[ \dim(\S^{2}_{0,0,q}(X_2, 1) \otimes \Q) \geq \dim(\gr_q \S^{\Lee}_{0,0}(X_2, 1)) . \]
  From Lecture \ref{lec11}, we know that the Lee skein lasagna module is concordance
  invariant. Since $\Sigma(3,-3,-8)$ is slice, this implies
  $\S^{\Lee}_{0,0}(X_2, 1) \cong \S^{\Lee}_{0,0}(X_{-1}(U), 1)$, where as usual $U$
  denotes the unknot. The latter group is known:
  \[ \gr_q\S^\Lee_{0,0}(X_{-1}(U), 1) \cong \left\{
      \begin{matrix}
        \Q \mbox{ if } q = \pm 1, \\
        0 \mbox{ otherwise. }
      \end{matrix}
    \right.
  \]
  Hence, the Khovanov skein lasagna modules of $X_1$ and $X_2$ differ at $q = -1$.
\end{proof}

\begin{proof}[Second proof.]
  The second homology of both $X_1$ and $X_2$ has rank one:
  \[ H_2(X_1) \cong H_2(X_2) \cong \Z . \] Consider the generator $1$ of each group.
  \begin{enumerate}
  \item For $X_2$, the generator $1 \in H_2(X_2)$ is represented by an embedded
        sphere, $S^2 \hookrightarrow X_2$.
  \item For $X_1$, this is impossible.
  \end{enumerate}
  This is really about sliceness, and involves no skein lasagna apart from the
  $s$-invariant. In fact, point 2 follows from the following calculation:
  \begin{eqnarray*}
    g(X_1, 1) & \geq & \frac{s(X_1, 1) + 1^2}{2} \\
              & = & \frac{3 - 1}{2} \\
              & = & 1 ,
  \end{eqnarray*}
  where we have used the fact that $s(X_1,1) = 3$ and the self-intersection of
  $1 \in H_2(X_1)$ is $-1$.

  To see point 1, consider attaching a 2-handle to a slice knot, $K$:
  \begin{center}
    \includegraphics[scale=0.6]{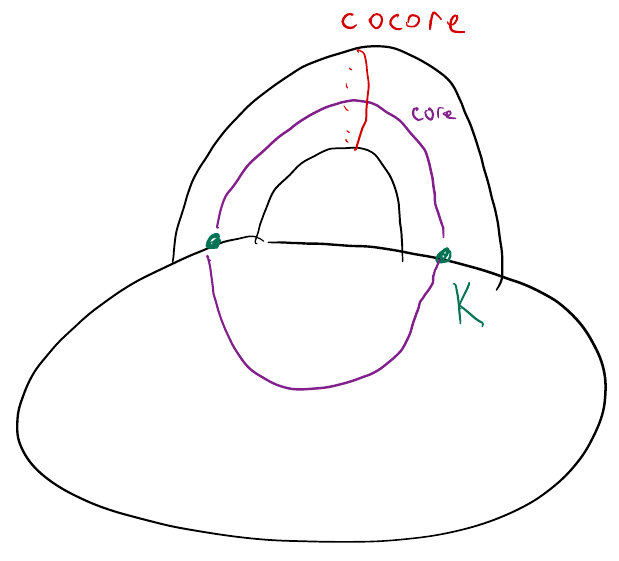}
  \end{center}
  Because $K$ is slice, it bounds a $D^2$ in $B^4$, as shown in purple. Attaching the
  core of the handle, which is also a $D^2$, yields the embedded sphere
  $S^2 \hookrightarrow X_2$ that represents the generator of $H_2(X_2)$.
\end{proof}

\subsection{Further examples of exotic pairs}

\begin{corollary}[{\cite[Cor 1.2]{RW25KhovanovHomologyExotic}}]
  Define $W \coloneq X_1^{\#a} \# X_2^{\#b}$ and
  $W' \coloneq X_1^{\#a'} \# X_2^{\#b'}$. If $a + b = a' + b'$, but
  $(a,b) \neq (a', b')$, then $W$ and $W'$ form an exotic pair. Moreover, if we
  connect sum with $S^2 \times D^2$, $S^1 \times S^3$, $\CP$ or the negative $E8$
  manifold, this pair remains exotic. Finally, the interiors of all such exotic pairs
  are exotic.
\end{corollary}

\noindent
The first part of the corollary is proved by computing the lasagna $s$-invariants of
$W$ and $W'$ using the connected sum formula to obtain $s(W, \alpha) = 3a + b$ for
$\alpha = (\pm 1, \ldots, \pm 1)$. This differs by hypothesis from
$s(W', \alpha) = 3a' + b'$.

\section{Unknot traces}

The Khovanov skein lasagna modules for traces of the unknot are computed in terms of
cabled Khovanov--Rozansky homology using the formula of
Manolescu--Neithalath~\cite{MN22}, as described in Lecture \ref{lec7}. For instance,
consider the $0$-trace of the unknot, $U$: $X_0(U) \cong S^2 \times D^2$. We can
compute that as tri-graded groups:
\[
  \S^2_0(S^2 \times D^2) \cong \Z[A_0^{\pm 1}, A_1],
\]
where $\deg(A_0) = (0,0,1)$ and $\deg(A_1) = (0, -2, 1)$. A similar computation shows
that $s(S^2 \times D^2, \alpha) = 0$ for all $\alpha$. 

More interesting is the $(-1)$-trace, $X_{-1}(U)$, which becomes $\CP$ upon attaching
a 4-handle. Since skein lasagna is invariant under the attaching of 4-handles, we can
just work with $X_{-1}(U)$. We have $s(\CP, 1) = 1$, so
\[ \gr_q(\S^\Lee_{0,0}(\CP, 1)) \cong \left\{
    \begin{matrix}
      \Q \mbox{ if } q = \pm 1, \\
      0 \mbox{ otherwise. }
    \end{matrix}
  \right.
\]

More generally, $s(\CP, \alpha) = |\alpha|$. This follows from the lasagna
$s$-invariant for negative traces of torus knots:
\[
  s(X_{-k}(-T_{p,q}), \alpha) = (k - pq + p + q - 1) |\alpha|
\]
for coprime $p, q > 0$ and $k \geq pq$. Now set $p = q = k = 1$, and we get the
$s$-invariant of $\CP$. In fact, by pushing on the same combinatorial techniques, we
can fully determine the structure of the Lee skein lasagna modules for $\CP$. For
$\alpha, \beta \in H_2(\CP) \cong \Z$, we have
\[
  \gr_q(\S^{\Lee}_{0,(\beta^2 - \alpha^2)/2}(\CP, \alpha)) \cong \Q
\]
where
\[
  \alpha \equiv \beta \mbox{ (mod 2)}, \quad
  q = \left\{
    \begin{matrix}
      \frac{\alpha^2 - \beta^2}{2} + |\beta| - 1 \pm 1,  & \beta \neq 0 \\
      \frac{\alpha^2}{2}, & \beta = 0, 
    \end{matrix}
    \right.
\]
and we have vanishing in other tri-degrees.

\renewcommand{\CP}{\EuScript{P}}


%% file: talks/5-3/5-3.tex
\textit{Talk by Hanming Liu, notes by Mateusz Kujawski.}
\bigskip

\section{Basic knots}

In this lecture we use the theory to compute some explicit examples. Namely, we examine knot traces of the unknot, trefoil and its mirror image and the figure-eight knot for framings in $[-4,6]$ and answer if their Khovanov skein lasagna modules vanish. The results are presented in the following table.\\

\noindent\begin{tabular}{c|c|c|c|c|c|c|c|c|c|c|c}
  \diagbox[dir=SE]{Knot}{Framing}
      &-4 &-3 &-2 &-1 & 0 & 1 & 2 & 3 & 4 & 5 & 6 \\ \hline
   U  & N & N & N & N & N & V & V & V & V & V & V \\ \hline
 $3_1$& N & ? & ? & V & V & V & V & V & V & V & V \\ \hline
$-3_1$& N & N & N & N & N & ? & ? & ? & ? &?V & V \\ \hline
 $4_1$& N & N & N & N & N &?V &?V & V & V & V & V 
\end{tabular}\quad\hfill
\begin{tabular}{|l}
  N = non-vanishing\\
  V = vanishing\\
  ? = do not know\\ 
  ?V = do not know,\\
  \ but $s(-,-)=-\infty$
\end{tabular}\\

\noindent Note that the entry ?V means vanishing of the associated graded of the Lee skein lasagna module: its nonzero elements have quantum filtration degree $-\infty$. The underlying Lee module does not vanish.

In the next paragraphs we justify these results.

\begin{example}[$3_1$]
  The left-handed trefoil $3_1$\footnote{We avoid the term \emph{positive trefoil} because $-3_1$ is positive.} is $(-4)$-slice in $\cp^2$. This can be seen using Kirby calculus, as in the following figure.
\[
  \includegraphics[width=.3\linewidth,valign=c]{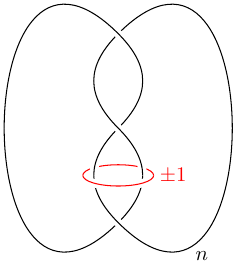}
  \quad \longrightarrow \quad
  \includegraphics[width=.3\linewidth, valign=c]{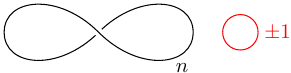}
\]
  
  Moreover, for all $n\le -4$ there is a $k$ such that $3_1$ is $n$-slice in $k\cp^2$. In other words, $X_n(3_1)$ embeds into $k\overline\cp^2$ for $n\le -4$. By a result that has not been mentioned this week, but is a corollary to the previous lecture we conclude that $X_n(3_1)$ has non-vanishing $\mathcal S_0^2$ for all $n \le -4$.

  On the other hand, $\mathrm{TB}(-3_1) = 1$ so $\mathcal S_0^2(X_n(3_1) ) = 0$ for all $n \ge -1$.
\end{example}

\begin{example}[$-3_1$]
  The right-handed trefoil $-3_1$ is positive thus $\mathcal S_0^2(X_n)$ is non-vanishing for all $n \le 0$. On the other hand, $\mathrm{TB}(3_1) = -6$ therefore $\mathcal S_0^2$ vanishes for $n \ge 6$. Other entries of the table for $-3_1$ are handled in \cite[Proposition 6.8]{RW25KhovanovHomologyExotic}, we skip that here.
\end{example}

\begin{example}[$4_1$]
\label{exa:$4_1$}
 First, note that $4_1$ is isotopic to its mirror $-4_1$.
\[
  \includegraphics[width=.3\linewidth,valign=c]{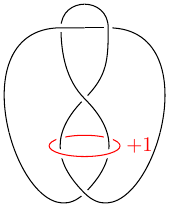}
  \quad \longrightarrow \quad
  \includegraphics[width=.3\linewidth, valign=c]{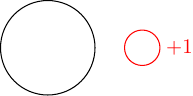}
\]
 Again by Kirby calculus, $4_1$ is 0-slice in $\cp^2$ thus $\mathcal S_0^2(X_n)$ is non-vanishing for $n \le 0$. On the other hand, $\mathrm{TB}(-4_1)=-3 \implies \mathcal S_0^2$ vanishes for $n \ge 3$. Again, we skip other entries.
\end{example}

We are now finished with the table and proceed to further examples.

\section{$P_{0,m}$ and $Q_{0,m}$}
\begin{figure}[H]
    \begin{minipage}{0.48\textwidth}
        \centering
        \includegraphics[width=\linewidth]{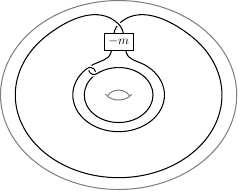}
        \caption{$P_{0,m}$}
        \label{fig:P-pattern}
    \end{minipage}
\hfill
    \begin{minipage}{0.48\textwidth}
        \centering
        \includegraphics[width=\linewidth]{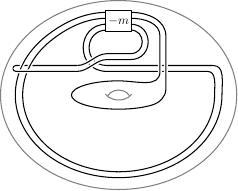}
        \caption{$Q_{0,m}$}
        \label{fig:Q-pattern}
    \end{minipage}
\end{figure}

  $P_{0,m}$ and $Q_{0,m}$ are knots in the solid torus, we consider their companions. Let $J(K)$ denote the $J$ satellite on $K$. It is a result of Yasui, that $X_n (P_{0,m}(K,n))$ and $X_n(Q_{0,m}(K,n))$ are homeomorphic for any $K,n$ . We will prove that for some family of $(K,n,m)$ these manifolds are not diffeomorphic. It is worth noting that Yasui constructed more examples of exotic pairs with a more general method.

\begin{theorem}[\cite{RW25KhovanovHomologyExotic}, Theorem 1.3]
Let $n,m\in\mathbb{Z}$ with $m\geq 0$. Suppose that $K$ bounds a smooth disk $\Sigma$ in $k\cp^2\setminus\operatorname{int}(B^4)$ such that:
\begin{itemize}
  \item $s(K) = |[\Sigma]| - [\Sigma]^2$
  \item $n<-[\Sigma]^2$
\end{itemize}
$X_n(P_{0,m}(K,n) )$ and $X_n(Q_{0,m}(K,n) )$ are not diffeomorphic.
\end{theorem}

\begin{proof}
  We will construct three concordances and use them to compute and compare the $s$-invariants.
  First, we observe that $Q_{0,m}$ is concordant to a longitudinal unknot. We do it by applying the pair of pants cobordism as in the figure below.
  \begin{figure}[H]
      \centering
      \includegraphics[width=0.5\linewidth]{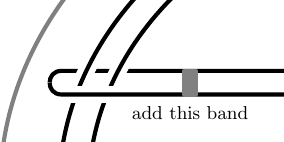}
      \caption{The pair of pants cobordism applied to $Q_{0,m}$}
      \label{fig:Q-band}
  \end{figure}

  Since $s$ of a knot trace is concordance-invariant we have:
  \begin{align*}
    s\left(X_n(Q_{0,m}(K,n));1\right) &= s(X_n(K);1)\\
				      &= -\lim_{r \to \infty} \left(s(-K(r+1,r) ) +2r\right) -n -1 +1\\
				      &\le -s(-K(1,0) ) -n \\
				      &= s(K) -n
  \end{align*}

On the other hand, the existence of the slice disk $\Sigma$ of $K$ in $k\cp^2$ is by definition equivalent to the existence of the framed concordance:
\[
  -\Sigma^\circ\colon (K,n) \to (U, n+[\Sigma]^2) \quad \text{in } k\cpb^2
\] 
Apply the $P_{0,m}$ pattern to both sides to obtain the framed concordance:
\[
  c_1\colon \left(P_{0,m}(K,n),n\right) \to \left(P_{0,m}(U,n+[\Sigma]^2), n+[\Sigma]^2\right) \quad\text{in } k\cpb^2
\] 
We construct the next framed concordance
\[
  c_2\colon \left(P_{0,m}(U,n+[\Sigma]^2), n+[\Sigma]^2\right) \to
  \left(P_{0,m}(U,-1), -1\right) \quad\text{in } k_1\cpb^2
\]
by introducing a number ($k_1\coloneqq -1-n-[\Sigma]^2)$ of positive full twists along the meridian: see figure below.
\begin{figure}[H]
    \centering
    \includegraphics[width=0.5\linewidth]{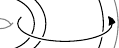}
    \caption{A single twist applied to $P_{0,m}$.}
    \label{fig:P-twist}
\end{figure}
The positive twists are made into a concordance by blowing up, or in other words, adding copies of $\cpb^2$. Note that the twists are positive because of the assumption $n < -[\Sigma]^2$. By general blowup theory, the homology class of $c_2$ is
\[
  (1,\dots,1) \in \Zb^{k_1} \simeq H_2(k_1\cpb^2)
\]
We now introduce the last framed concordance:
\[
  c_3\colon \left(P_{0,m}(U,-1), -1\right) \to \left(P_{0,0}(U,-1), -1\right) = (-5_2,-1) \quad\text{in } k_2\cpb^2
\]
where $k_2 \coloneqq m$. This one is obtained in a manner similar to the last one; we perform twists and blow them up. However, since the strands that we twist are oppositely oriented, $[c_3]=0 \in H_2(k_2\cpb^2)$.

We have thus obtained the concordance:
\[
  c_1\cup c_2 \cup c_3 \colon  \left(P_{0,m}(K,n),n\right) \to (-5_2, -1)
\]
or, in other words an embedding:
\[
  X_n\left(P_{0,m}(K,n)\right) \hookrightarrow X_{-1}(-5_2)\#(k+k_1+k_2) \cpb^2
\]
Write $i$ for this embedding. Since inclusions induce monotone maps on $s$-invariants
\begin{align*}
  s\big(X_n(P_{0,m}(K,n));1\big) &\ge
  s\big( X_{-1}(-5_2)\# (k+k_1+k_2)\cpb^2 ;i_*1\big)\\
  &= s\big(X_{-1}(-5_2);1\big) + s\big( k\cpb^2; [\Sigma] \big) + k_1s\big(\cpb^2;1\big) + ms\big( \cpb^2;0 \big)\\
  &= 3 + \sum_{i=1}^k s\big(\cpb^2; [\Sigma]_i\big) + k_1 + 0\\
  &= 3 +|[\Sigma]| -1-n-[\Sigma]^2\\
  &= s(K) - n +2
\end{align*}
We have obtained the inequality:
\[
  s\left(X_n(Q_{0,m}(K,n));1\right) \le s(K)-n < s(K)-n+2 \le s\big(X_n(P_{0,m}(K,n));1\big)
\]
Since the $s$ invariants differ, the manifolds cannot be diffeomorphic.
\end{proof}